\documentclass[11pt, reqno]{amsart}

\usepackage{amssymb,latexsym,amsmath,amsfonts,amsthm}
\usepackage{mathrsfs}
\usepackage{enumitem}
\usepackage[usenames]{color}
\usepackage{bbm}

\usepackage{hyperref}
\usepackage{silence}
\usepackage{comment}

\numberwithin{equation}{section}

\definecolor{DPurple}{rgb}{0.46,0.2,0.69}
\definecolor{Wine}{rgb}{0.7,0,0.2}

\theoremstyle{definition}
\newtheorem{definition}{Definition}[section]

\theoremstyle{remark}
\newtheorem{remark}[definition]{Remark}

\theoremstyle{plain}
\newtheorem{theorem}[definition]{Theorem}
\newtheorem{result}[definition]{Result}
\newtheorem{lemma}[definition]{Lemma}
\newtheorem{proposition}[definition]{Proposition}

\newtheorem{meta}[definition]{Meta-principle}

\newcommand{\eps}{\varepsilon}
\newcommand{\zt}{\zeta}
\newcommand{\zbar}{\overline{z}}
\newcommand{\wbar}{\overline{w}}

\newcommand{\V}{\mathcal{V}}
\newcommand{\ssol}{\boldsymbol{{\sf v}}}

\newcommand\pd[3]{\frac{\partial^{{#3}}{#1}}{{#2}}}
\newcommand{\laplc}{\triangle}
\newcommand{\cHess}{\mathfrak{H}_{\raisebox{-2pt}{$\scriptstyle {\mathbb{C}}$}}}
\newcommand\spd[2]{\partial^{{#2}}_{{#1}}}
\newcommand{\dbar}{\overline\partial}

\newcommand{\bdy}{\partial}
\newcommand{\OM}{\Omega}
\newcommand{\D}{\mathbb{D}}
\newcommand{\B}{\mathbb{B}}
\newcommand{\open}{\mathscr{O}}

\newcommand{\smoo}{\mathcal{C}}
\newcommand{\hol}{\mathcal{O}}
\newcommand\leb[1]{{\overline{}\mathbb{L}}^{{#1}}}

\newcommand{\psh}{{\sf psh}(\Omega)}

\newcommand{\bcdot}{\boldsymbol{\cdot}}
\newcommand{\lrarw}{\longrightarrow}

\newcommand{\btl}{\blacktriangleleft}
\newcommand{\dff}{\widehat{S}}

\newcommand{\nrml}{\boldsymbol{{\sf n}}}
\newcommand\eqtag[2]{(*)_{\raisebox{-2pt}{$\scriptstyle {#1},\,{#2}$}}}
\newcommand{\modl}{\mathscr{C}_{\!\raisebox{-1pt}{$\scriptstyle \infty$}}(\Omega)}
\newcommand{\comega}{\overline{\omega}}
\newcommand{\hphi}{\widehat{\varphi}}
\newcommand{\osc}{\boldsymbol{\mathcal{O}}}
\newcommand\leif[1]{{\boldsymbol{\lceil}}{#1}{\boldsymbol{\rceil}}}
\newcommand{\Omegabar}{\overline{\Omega}}
\newcommand{\cont}{\mathcal{C}(\overline{\Omega})}
\newcommand{\unv}{\boldsymbol{\eta}}

\newcommand{\Z}{\mathbb{Z}}
\newcommand{\N}{\mathbb{N}}

\newcommand{\Cn}{\mathbb{C}^n}

\newcommand{\C}{\mathbb{C}} 
\newcommand{\R}{\mathbb{R}}

\newcommand{\re}{{\sf Re}}
\newcommand{\im}{{\sf Im}}
\newcommand{\wht}{\widehat}
\newcommand{\wt}{\widetilde}

\begin{document}

\title[Regularity of the Dirichlet problem for complex Monge--Amp{\`e}re]{Geometric conditions
for regularity of the \\ Dirichlet problem for the complex Monge--Amp{\`e}re \\ equation, and
applications}

\author{Annapurna Banik}
\address{Tata Institute of Fundamental Research,
Centre for Applicable Mathematics, Bangalore 560065, India}
\email{banikannapurna01@gmail.com, annapurna25@tifrbng.res.in}

\author{Gautam Bharali}
\address{Department of Mathematics, Indian Institute of Science, Bangalore 560012, India}
\email{bharali@iisc.ac.in}

\begin{abstract}
In this paper, we provide straightforward, purely geometric conditions on $\bdy\Omega$ for
bounded domains $\Omega\varsubsetneq \Cn$, $n\geq 2$, to admit a unique H{\"o}lder-continuous
solution to the Dirichlet problem for the complex Monge--Amp{\`e}re equation on $\Omega$. These
are the consequence of three regularity theorems that consider a much larger family of
domains and subsume existing results corresponding to the data considered. We also provide
geometric applications.
\end{abstract}


\maketitle

\vspace{-0.75cm}
\section{Introduction and statement of main results}\label{sec:intro}
In what follows, $\Omega$ will denote a bounded domain in $\Cn$, $n\geq 2$.
The goal of this paper
is to provide straightforward, and manifestly non-technical, geometric conditions on
$\bdy\Omega$ for H{\"o}lder continuity of the solution to the Dirichlet problem (a discussion that
we will widen to study rougher conditions) associated with the
the complex Monge--Amp{\`e}re equation of the form:
\[
  \left.
  \begin{array}{r l}
  \underbrace{dd^cu\wedge\dots \wedge dd^cu}_\text{$n$ factors} =:
    (dd^c{u})^n &\mkern-9mu{= f\V_n, \; 
    \text{ $u\in \smoo(\overline{\Omega})\cap {\sf psh}(\Omega)$},} \\
    u|_{\bdy\Omega} &\mkern-9mu{= \phi,}
    \end{array} \right\} \quad \eqtag{\mathcal{A}}{\mathscr{S}(\bdy\Omega)}
\]
where $\phi\in \mathscr{S}(\bdy\Omega)$ and $f$ is a non-negative function in $\mathcal{A}$.
The label $\eqtag{\mathcal{A}}{\mathscr{S}(\bdy\Omega)}$ is meant to denote various classes
of the complex Monge--Amp{\`e}re equation (which differ greatly in their solution techniques)
that we will consider. In what follows, $\mathscr{S}(\bdy\Omega)$ will denote an $\R$-linear
subspace of $\smoo(\bdy\Omega; \R)$: we shall denote the latter, for brevity, as $\smoo(\bdy\Omega)$.
As for $\mathcal{A}$, we will focus on two
cases: $(i)$~$\mathcal{A} = \smoo(\overline{\Omega})$ and, $(ii)$~$\mathcal{A} = \leb{p}(\Omega)$
for $p>1$.
Here, $d = (\bdy + \dbar)$ is the exterior derivative, $d^c := i(\bdy - \dbar)$, and
$\V_n$ is defined as
\[
  \V_n := (i/2)^n(dz_1\wedge d\zbar_1)\wedge\dots
  \wedge (dz_n\wedge d\zbar_n).
\]
With $u$ as above, if $u|_{\Omega}\in \smoo(\Omega)\setminus \smoo^2(\Omega)$, then $(dd^c{u})^n$
would need to be defined in some weak sense. We will not elaborate upon this at the moment
except to say that $(dd^c{u})^n$, for $u$ as above, can be defined as an $(n,n)$-current and, as
$u|_{\Omega}\in {\rm psh}(\Omega)$, this (positive) current is also identified with a measure. We will
elaborate upon these matters in Section~\ref{ssec:CMA_op}. The two cases for $\mathcal{A}$ that
interest us are motivated by geometric applications of the Dirichlet problem
$\eqtag{\mathcal{A}}{\mathscr{S}(\bdy\Omega)}$. We will introduce these in
Section~\ref{sec:appl}.
\smallskip

Complex Monge--Amp{\`e}re equations (of a specific form) were first introduced in connection with
the Calabi conjecture and Yau's proof thereof \cite{yau:RccKmcMAeI78}. However, the PDE solved in
\cite{yau:RccKmcMAeI78} is on \emph{compact} K{\"a}hler manifolds and, thus, is \textbf{not} a
Dirichlet problem. For the Dirichlet problem, the geometry of the boundary of $\Omega\varsubsetneq
\Cn$, $n\geq 2$, and the roughness of the boundary data necessitate the study of weak solutions. The
existence and uniqueness of weak solutions to the Dirichlet problem
$\eqtag{\mathcal{A}}{\smoo(\bdy\Omega)}$ is addressed, for a vast family of domains, by
\cite{bedford-taylor:dpcmae76, blocki:cmaohd96} for $\mathcal{A} = \smoo(\overline{\Omega})$ and
by \cite{kolodziej:cMAe98} for $\mathcal{A} = \leb{p}(\Omega)$, $p>1$. The earliest results on the
regularity of weak solutions were given by Bedford--Taylor \cite{bedford-taylor:dpcmae76}. In
\cite{bedford-taylor:dpcmae76}, H{\"o}lder continuity of solutions to the
Dirichlet problem $\eqtag{\smoo(\overline{\Omega})}{\smoo^{s,\,\alpha}(\bdy\Omega)}$\,---\,where
$s=0,1$, and $\alpha\in (0,1]$\,---\,was established for $\Omega = \B^n$ (the unit ball in $\Cn$)
and tacitly for all bounded strongly pseudoconvex domains. H{\"o}lder continuity of solutions to
the Dirichlet problem $\eqtag{\leb{p}(\Omega)}{\mathscr{S}(\bdy\Omega)}$ on strongly pseudoconvex
domains has been established for increasingly general boundary data over several works
\cite{guedjKolodziejZeriahi:HcsMAe08, charabati:hrscmae15, baraccoKhanhPintonZampieri:HrscMAeLpd16,
hongThuy:HcscMAenspd18, huZhou:HrDpcMAe26}.
\smallskip

The regularity theory, for the same data as discussed above, for domains that are not strongly
pseudoconvex has been much more nuanced; see \cite{coman:dftHcPBf97, guan:DpcMAerpGf98,
li:erDpcMAewpd04}. Yet, there is a fast
growing body of work in this context; for this reason, we will refer readers to the more
prominent works (and to the references therein) on the latter theme. The strategy of the vast
majority of the results, when $\Omega$ is not strongly pseudoconvex, is to restrict attention to
those $\Omega\Subset \Cn$, $n\geq 2$, that admit a negative exhaustion function $\rho\in
\smoo(\overline{\Omega})\cap {\rm psh}(\Omega)$ such that $\rho$ satisfies $dd^{c}\rho\geq \omega_n$
(in the sense of currents)\,---\,where $\omega_n$ denotes the standard K{\"a}hler current on
$\Cn$\,---\,and belongs to a specified H{\"o}lder class. In this approach, the H{\"o}lder exponent of
$\rho$ serves to impose a form of finiteness-of-type constraint on $\Omega$. This approach for the 
Dirichlet problem $\eqtag{\smoo(\overline{\Omega})}{\smoo^{s,\,\alpha}(\bdy\Omega)}$, $s=0,1$, and
$\alpha\in (0,1]$, was pioneered by Li \cite{li:erDpcMAewpd04}. This strategy, with $\rho$ serving as
a proxy for a finiteness-of-type constraint, has been used widely in determining the regularity of
solutions to all forms of the Dirichlet problem $\eqtag{\mathcal{A}}{\mathscr{S}(\bdy\Omega)}$
discussed above\,---\,see \cite{charabati:hrscmae15, haKhanh:brscMAepdit15, hongThuy:HcscMAenspd18,
nguyen:HcspcMAe18}, for instance. In \cite{li:erDpcMAewpd04}, 
referring to an auxiliary argument by Fornaess--Sibony in
\cite[Section~5]{fornaessSibony:cpshfwpd89}, Li announced H{\"o}lder continuity of solutions to
the Dirichlet problem $\eqtag{\smoo(\overline{\Omega})}{\smoo^{0,\,\alpha}(\bdy\Omega)}$
on: $(i)$~smoothly bounded pseudoconvex domains in $\C^2$ of finite D'Angelo $1$-type, and
$(ii)$~smoothly bounded convex domains in $\Cn$ of finite D'Angelo $1$-type. Yet, ideas
that could make the above method applicable to a broader classes of domains \emph{identified by
their geometry alone} have been elusive.
\smallskip

We should mention that when $\Omega$ is pseudoconvex and smoothly bounded, it is possible to make
estimates towards determining a modulus of continuity of the solution to the Dirichlet problems of
our interest by imposing a bound on the D'Angelo $1$-type of points in $\bdy\Omega$\,---\,which is
very natural\,---\,\emph{provided there is some constraint on the geometry} of the
set $w(\bdy\Omega) := \{\xi\in \bdy\Omega: \bdy\Omega \ \text{is weakly pseudoconvex at $\xi$}\}$.
This, in fact, is the approach to the problem $\eqtag{\leb{p}(\Omega)}{\smoo(\bdy\Omega)}$, $p>1$, in
\cite{baraccoKhanhPintonZampieri:HrscMAeLpd16} by Baracco \emph{et al.}
But given the intricacy of $w(\bdy\Omega)$ (even under finiteness of $1$-type)
when $\Omega\Subset \Cn$ and $n\geq 3$, the constraints alluded to are either draconian or not easy to
verify at a glance. In contrast, we show (in what constitutes the chief novelty of this work):
\begin{enumerate}[leftmargin=25pt]
  \item[(A)] that much weaker estimates than those alluded to, arising solely from the
  geometry of $\bdy\Omega$, suffice to determine a modulus of continuity of the solution to
  $\eqtag{\smoo(\overline{\Omega})}{\smoo^{1,\,1}(\bdy\Omega)}$. \vspace{0.66mm}
  
  \item[(B)] that understanding the regularity of the Dirichlet problem $\eqtag{\smoo(\overline{\Omega})}
  {\smoo^{1,\,1}(\bdy\Omega)}$ suffices for understanding the regularity of the more general problems.
\end{enumerate}

To the best of our knowledge, there have been extremely few applications (see 
\cite[Section~4]{li:erDpcMAewpd04}, \cite[Section~1.2]{bharali-masanta:scbKgpt26}) of the
\emph{Dirichlet} problem for the complex Monge--Amp{\`e}re equation outside the realm of PDEs for
domains in $\Cn$ that are not Euclidean balls. It can be argued that this is due to the lack of
information on moduli of continuity of solutions to the Dirichlet problem on weakly pseudoconvex
domains identified by geometric, as opposed to function-theoretic, conditions. This is the motivation
for the theorems in the following section. We will present a couple of applications in 
Section~\ref{sec:appl} (with more applications deferred to a forthcoming project).%

\subsection{H{\"o}lder continuous solutions}\label{ssec:fin_type}
We now present some theorems with the attributes alluded to above: i.e., theorems
on the regularity of solutions to the Dirichlet problem $\eqtag{\mathcal{A}}
{\smoo(\bdy\Omega)}$, for $\mathcal{A}$ as discussed above, on domains identified by straightforward
geometric conditions. In all the results in this section, the conditions on the data yield solutions
that are H{\"o}lder continuous.

\begin{theorem}\label{th:real-ana_H-reg}
Let $\Omega$ be a bounded pseudoconvex domain in $\Cn$, $n\geq 2$, with real-analytic boundary.
Let $\phi: \bdy\Omega\to \R$ be of class $\smoo^{0,\alpha}(\bdy\Omega)$ for some
$\alpha\in (0, 1]$ and let $f$ be a non-negative continuous function on $\overline{\Omega}$. 
Assume that $f^{1/n}\in \smoo^{0,\,\beta}(\overline{\Omega}; [0,\infty))$ for some
$\beta\in (0, 1]$. Then, the
Dirichlet problem $\eqtag{\smoo(\overline{\Omega})}{\smoo(\bdy\Omega)}$ with the above data
has a unique solution, and this solution is H{\"o}lder continuous.
\end{theorem}

The issue of existence having been addressed by \cite{blocki:cmaohd96}, the above result was expected
to soon be a settled fact in the mid-1990s. It was hoped that, using results due to
Diederich--Forn{\ae}ss in \cite{diederichFornaess:phmpdrab79}, one should be able to construct, for
each $\xi\in \bdy\Omega$, with $\Omega$ as in Theorem~\ref{th:real-ana_H-reg}, a function
$\varphi_{\xi}\in \smoo(\overline{\Omega})\cap {\rm psh}(\Omega)$ satisfying:
\begin{enumerate}[leftmargin=25pt]
  \item[(I)] $\varphi_{\xi}(z)\leq -\|z-\xi\|^N$ for all $z\in \Omega$, and
  \vspace{0.66mm}
  
  \item[(II)] $|\varphi_{\xi}(z)-\varphi_{\xi}(w)|\leq C\|z-w\|^{\eta}$ for all $z,w\in 
  \overline{\Omega}$,
\end{enumerate}
where $C>0$, $\eta\in (0,1)$, and $N\geq 2$ are constants independent of $\xi$. (We refer the reader
to a discussion in Section~\ref{ssec:discussion} on the connection of (I) and (II) to
Theorem~\ref{th:real-ana_H-reg}.) However, deriving
the estimate (II) from the estimates in \cite{diederichFornaess:phmpdrab79} alone is now
acknowledged to be quite
non-obvious \cite{fornaess:2026}. In fact, a careful reading of Section~3 (resp., Section~4) of
\cite{fornaessSibony:cpshfwpd89}, where (II) is established for smoothly bounded
pseudoconvex domains of finite type in $\C^2$ (resp., for smoothly bounded convex domains of finite
type), indicates just how challenging it would be to establish (II) for classes of
pseudoconvex domains other than those discussed in \cite{fornaessSibony:cpshfwpd89}.
\smallskip

All the theorems in this section rely on our recognition that, instead of (II), it suffices (for a
family $\{\varphi_{\xi}: \xi\in \bdy\Omega\}$ as above) to establish the much weaker estimate:
\begin{enumerate}
  \item[(II${}^*$)] $\varphi_{\xi}(z)\geq -C\|z-\xi\|^{\eta}$ for all $z\in \overline{\Omega}$
  \smallskip
\end{enumerate}
(where $C$ and $\eta$ are as described above). The unavailability of (II) marks a departure from the
existing techniques in the regularity theory for the problem $\eqtag{\smoo(\overline{\Omega})}
{\smoo(\bdy\Omega)}$, and is the novelty of this work referred to by Item~(A) above. We defer the
discussion on such matters to Section~\ref{ssec:discussion}. That discussion is of direct
relevance to
Theorems~\ref{th:real-ana_H-reg} and~\ref{th:lincvx_H-est}. We also direct the reader to
Section~\ref{sec:good_psh_peak} for a construction of families $\{\varphi_{\xi}:\xi \in \bdy\Omega\}$
that satisfy (I) and (II${}^*$). Theorems~\ref{th:real-ana_H-reg} and~\ref{th:lincvx_H-est} are
the consequence of
Theorems~\ref{th:abstract} and~\ref{th:gen_cont-density} (presented in the next section). In any
event, the following result, in contrast to Theorem~\ref{th:real-ana_H-reg}, was unanticipated.

\begin{theorem}\label{th:real-ana_H-reg-2}
Let $\Omega$ be a bounded pseudoconvex domain in $\Cn$, $n\geq 2$, with real-analytic boundary.
Let $\phi: \bdy\Omega\to \R$ be of class $\smoo^{0,\alpha}(\bdy\Omega)$ for some $\alpha\in
(0, 1]$ and let $f$ be a non-negative function of class $\leb{p}(\Omega)$ for some $p>1$. Then, the
Dirichlet problem $\eqtag{\leb{p}(\Omega)}{\smoo(\bdy\Omega)}$ with the above data has a
unique solution, and this solution is H{\"o}lder continuous.     
\end{theorem}

For our next two theorems, we need to make the following

\begin{definition}
Let $\Omega\varsubsetneq \Cn$, $n\geq 2$, be a domain with $\smoo^1$-smooth boundary. For each
$\xi\in \bdy\Omega$, viewing $T_{\xi}\bdy\Omega$ as being contained in $T_{\xi}\Cn$, let 
$H_{\xi}\bdy\Omega$ denote the maximal complex vector space in $T_{\xi}\bdy\Omega$:
i.e., $H_{\xi}\bdy\Omega = T_{\xi}\bdy\Omega\cap iT_{\xi}\bdy\Omega$. Then, $\Omega$ is
said to be \emph{lineally convex} if $(\xi + H_{\xi}\bdy\Omega)\cap \overline{\Omega} = \{\xi\}$
for every $\xi\in \bdy\Omega$.
\end{definition}

The domains defined above are called \emph{weakly linearly convex} domains in many
articles and monographs. This, presumably, is a consequence of translation into English. We will
not use the latter expression as it is lengthy and contains the potentially misleading
word ``linearly.''
\smallskip

We are now in a position to state our next two theorems. Observe that any bounded convex domain
with $\smoo^\infty$-smooth boundary of finite type is a bounded lineally convex domain in $\Cn$
with $\smoo^\infty$-smooth boundary of finite type. Thus, the following theorem greatly generalizes
Li's conclusions in \cite{li:erDpcMAewpd04} on bounded convex domains with $\smoo^\infty$-smooth
boundary of finite type.

\begin{theorem}\label{th:lincvx_H-est}
Let $\Omega$ be a bounded lineally convex domain in $\Cn$, $n\geq 2$, with $\smoo^\infty$-smooth
boundary of finite type. Let $M\in \Z_+$ be such that the D'Angelo $1$-type 
$\tau_1(p)\leq M$ for all $p\in \bdy\Omega$. Let $\phi: \bdy\Omega\to \R$ be of class
$\smoo^{0,\alpha}(\bdy\Omega)$ for some $\alpha\in (0, 1]$, and let $f$ be a non-negative
continuous function on $\overline{\Omega}$. 
Assume that $f^{1/n}\in \smoo^{0,\,\alpha/M}(\overline{\Omega}; [0,\infty))$. Then, the
Dirichlet problem$\eqtag{\smoo(\overline{\Omega})}{\smoo(\bdy\Omega)}$ with the above data
has a unique solution, and this solution belongs to $\smoo^{0,\,\alpha/M}(\overline{\Omega})$.
\end{theorem}

\begin{theorem}\label{th:lincvx_H-est-2}
Let $\Omega$ be a bounded lineally convex domain in $\Cn$, $n\geq 2$, with $\smoo^\infty$-smooth
boundary of finite type. Let $M\in \Z_+$ be such that the D'Angelo $1$-type 
$\tau_1(\xi)\leq M$ for all $\xi\in \bdy\Omega$. Let $\phi: \bdy\Omega\to \R$ be of class
$\smoo^{0,\alpha}(\bdy\Omega)$ for some $\alpha\in (0, 1]$ and let $f$ be a non-negative function
of class $\leb{p}(\Omega)$ for some $p>1$. Let $q$ denote the conjugate exponent of $p$
and write $\nu(p) := 1/(nq+1)$. Then, the Dirichlet problem $\eqtag{\leb{p}(\Omega)}
{\smoo(\bdy\Omega)}$ with the above data has a
unique solution, and this solution belongs to $\smoo^{0,\,t}(\overline{\Omega})$ for every
$t$ satisfying
\[
  0 < t < \min\{\alpha\,\nu(p)/M,\,2\nu(p)^2/M\}.
\]
\end{theorem}

Analogous to the assertion above about the proofs of Theorems~\ref{th:real-ana_H-reg}
and~\ref{th:lincvx_H-est}, Theorems~\ref{th:real-ana_H-reg-2} and~\ref{th:lincvx_H-est-2}
are consequences of Theorems~\ref{th:abstract} and~\ref{th:gen_Lp-density}.

\begin{remark}
Theorem~\ref{th:gen_Lp-density} is stated for domains $\Omega\Subset \Cn$, $n\geq 2$, with no
assumptions on the smoothness of $\bdy\Omega$. Indeed, examples of $\Omega$ that satisfy the
hypothesis of Theorem~\ref{th:gen_Lp-density} (or of Theorem~\ref{th:gen_cont-density}) and
have rough boundaries are abundant. The lack of assumptions on the smoothness of $\bdy\Omega$
takes its toll on the H{\"o}lder exponent provided by Theorem~\ref{th:lincvx_H-est-2}. There
is a paradigm parallel to that of Theorem~\ref{th:gen_Lp-density} for domains with $\smoo^2$-smooth
boundary (and satisfying the hypothesis of Theorem~\ref{th:gen_Lp-density}) that would provide
better H{\"o}lder exponents than what Theorem~\ref{th:lincvx_H-est-2} does (due to its
reliance on Theorem~\ref{th:gen_Lp-density}).
\end{remark}

\subsection{General hypotheses for regular solutions}\label{ssec:meta}
This section takes an approach that will seem to have attributes opposite to the attributes
by which Section~\ref{ssec:fin_type} was introduced. We will discuss domains identified
by function-theoretic, as opposed to geometric, conditions. Yet, as we shall see,
the conditions on $\Omega$ in Theorem~\ref{th:abstract} are a statement about the \emph{geometry}
of $\bdy\Omega$. Theorem~\ref{th:abstract} is stated and proved to highlight the conceptual
features of the proof hinted at by the discussion following Theorem~\ref{th:real-ana_H-reg}.
But before we can discuss this, we need some definitions.

\begin{definition}\label{defn:concave_mod}
A function $\omega: [0,\infty)\to [0,\infty)$ is called a \emph{concave modulus of
continuity} if it is a continuous, strictly-increasing concave function satisfying
$\omega(0) = 0$. A concave modulus of continuity is called a \emph{power-like modulus
of continuity} if, for each $r\in (0,1)$, there exists an $A = A(r)>0$ such that
\begin{equation}\label{eqn:power-like}
  \limsup_{x\to 0^+}\frac{\omega(Ax)}{A\omega(x)} < r.
\end{equation}
\end{definition}

\begin{remark}
It is easy to see that any strictly concave power\,---\,i.e., $\omega = (\bcdot)^{\alpha}$,
$\alpha\in (0,1)$\,---\,satisfies \eqref{eqn:power-like} for arbitrarily
small $r>0$. It is from this that the term ``power-like modulus of continuity'' is derived.
We will discuss the need for such moduli of continuity after Theorem~\ref{th:gen_Lp-density}. 
\end{remark}

Let $S$ be a non-empty subset of $\Cn$. For any concave modulus of continuity $\omega$, we
define
\begin{equation}\label{eqn:omega-class}
  \smoo_{\omega}(S):= \{g\in \smoo(S; \R) : \exists C>0
  \text{ such that }
  |g(z)- g(w)|\leq C\omega(\|z-w\|) \ \forall z, w \in S\}.
\end{equation}

Finally, we make the following clarification, which is needed because \emph{$\bdy\Omega$, in the
three theorems below, is not assumed to be a smooth submanifold of $\Cn$}: the class
$\smoo^{1,\,1}(\bdy\Omega)$ denotes the class of all functions $g: U_{g}\to \R$, where
$U_{g}$ is some neighbourhood of $\bdy\Omega$ (depending on $g$), such that
$g\in \smoo^{1,\,1}(U_g)$.
\smallskip

Before we proceed any further, we make the following blanket statement about the theorems in
this section:
\begin{itemize}
  \item[$(\bullet)$] Each of the Dirichlet problems in the theorems of this section has a unique
  solution.
\end{itemize}
This statement would be familiar to experts (but we will justify it at the beginning of each of
our proofs). For this reason, and to avoid writing the words ``the problem has a unique solution''
repeatedly in the three theorems below, we record $(\bullet)$ here.

\begin{theorem}\label{th:abstract}
Let $\Omega$ be a bounded domain in $\Cn$, $n\geq 2$.
Assume that for each $\xi\in \bdy\Omega$ there exists a
function $\varphi_{\xi}\in \smoo(\overline\Omega)\cap {\sf psh}(\Omega)$ such that
\begin{enumerate}[leftmargin=25pt]
  \item[$(1)$] $\varphi_{\xi}(z)\leq -\varkappa(\|z-\xi\|)$ for all $z\in \Omega$,
  \item[$(2)$] $\varphi_{\xi}(z) \geq -\omega(\|z-\xi\|)$ for all $z\in \overline{\Omega}$,
\end{enumerate}
where $\varkappa: [0,\infty)\to [0,\infty)$ is a convex strictly increasing function with 
$\varkappa(0)=0$ and $\omega: [0,\infty)\to [0,\infty)$ is a concave strictly increasing function with
$\omega(0)=0$. Define
\[
  \mathscr{I}_{\Omega} = \{t\in [1,2]: (\varkappa^{-1})^t \text{ is concave}\}.
\]
Let $\phi: \bdy\Omega\to \R$ be of class $\smoo^{1,1}(\bdy\Omega)$ and let $f$ be a non-negative
continuous function on $\overline{\Omega}$. Suppose there exists $t_0\in 
\mathscr{I}_{\Omega}$ such that $f^{1/n}\in \smoo_{{}^{t_0}{\Gamma}}(\overline{\Omega}; [0,
\infty))$, where ${}^{t_0}{\Gamma}(x) := (\varkappa^{-1}\!\circ\omega(x))^{t_0}$.
Then, the unique solution to the Dirichlet problem 
$\eqtag{\smoo(\overline{\Omega})}{\smoo^{1,1}(\bdy\Omega)}$ with the above data
belongs to $\smoo_{{}^{t_0}{\Gamma}}(\overline{\Omega})$.
\end{theorem}

A few words about the hypothesis of the above theorem are in order. Firstly, observe that
the conditions $(1)$ and $(2)$ are generalizations of the conditions (I) and (II${}^*$),
respectively, which were discussed in Section~\ref{ssec:fin_type}. Functionally, they encode
information about the geometry of $\bdy\Omega$. We refer the reader to
Section~\ref{sec:good_psh_peak} to see how, for the classes of domains featured in
Section~\ref{ssec:fin_type}, it is literally the geometry of $\bdy\Omega$ that is the reason
for the existence of the family $\{\varphi_{\xi}: \xi\in \bdy\Omega\}\subset 
\smoo(\overline{\Omega})\cap {\rm psh}(\Omega)$ with the properties stated in
Theorem~\ref{th:abstract}.
The hypothesis of the latter theorem
is formulated the way it is so that its conditions are relevant to domains with rough boundary or
with boundaries containing points of infinite $1$-type as well, and not just to
$\smoo^\infty$-smoothly bounded domains of finite type. So, to reiterate: the conditions on 
$\Omega$ in Theorem~\ref{th:abstract} are a statement about the geometry of $\bdy\Omega$.
\smallskip

The hypothesis of Theorem~\ref{th:abstract} does not \emph{directly} allow us to handle boundary
data rougher than $\smoo^{1,\,1}(\bdy\Omega)$ or even the Dirichlet problem
$\eqtag{\leb{p}(\Omega)}{\smoo^{1,\,1}(\bdy\Omega)}$. However, our next two theorems allow us
to do so, and illustrate the following

\begin{meta}\label{meta:meta}
Let $\Omega$ be a bounded domain in $\Cn$, $n\geq 2$. It suffices for the Dirichlet problem
$\eqtag{\smoo(\overline{\Omega})}{\smoo^{1,1}(\bdy\Omega)}$ to admit a unique solution, for all
admissible data, for any Dirichlet problem on $\Omega$ involving boundary data in 
$\smoo(\bdy\Omega)$, and inhomogeneous term that is a reasonable positive measure, to admit a
unique solution. Moreover, a modulus of continuity of this solution can be explicitly derived
from the modulus of continuity of solutions to a
$\eqtag{\smoo(\overline{\Omega})}{\smoo^{1,\,1}(\bdy\Omega)}$ problem.
\end{meta}

Of course, like any meta-principle, the above will acquire meaning once an interpretation of the
terms in it are fixed. Firstly: from the viewpoint of applications (especially those
outside the realm of PDEs), the phrase ``reasonable positive measures'' will refer to measures
drawn from the following \emph{increasing} families of measures:
\begin{itemize}
  \item Measures of the form $f\V_n$, where $f\in \smoo(\overline{\Omega})$.
  \item Measures of the form $f\V_n$, where $f$ is of class $\leb{p}(\Omega)$, $p>1$.
  \item Hausdorff--Riesz measures.
\end{itemize}
The proof of Theorem~\ref{th:gen_Lp-density} strongly suggests that the proof of
Meta-principle~\ref{meta:meta} for a given class of measures relies upon its proof for the class of
measures immediately smaller than it in the above hierarchy. Thus, to keep the length of this work
manageable, and due to the applications that
interest us, we will not focus on Hausdorff--Riesz measures. (For the same reasons,
we will not define Hausdorff--Riesz measures: loosely speaking, they are Riesz measures
associated with functions in ${\rm psh}(\Omega)$ with stipulated moduli of continuity.) We will
consider them in forthcoming work. Next, we fix some notation that helps to clarify the above
meta-principle.
\smallskip

Given a domain $\Omega\Subset \Cn$, $n\geq 2$, we define
\[
  \modl := \{g\in \smoo^{\infty}(\overline{\Omega}): f>0\}\cap \{0\}. 
\]
Then, a \emph{model Monge--Amp{\`e}re equation} refers to the Dirichlet problem of the form
\[
  \left.
  \begin{array}{r l}
    (dd^c{u})^n &\mkern-9mu{= g\V_n, \; 
    \text{ $u\in \smoo(\overline{\Omega})\cap {\sf psh}(\Omega)$},} \\
    u|_{\bdy\Omega} &\mkern-9mu{= -\|\bcdot\|^2,}
    \end{array} \right\} \quad {\rm (M)}
\]
where $g\in \modl$.
\smallskip

For the next two theorems, we make the following clarification: the phrase \emph{admissible
data} refers to \textbf{any} pair of functions in
$\smoo(\overline{\Omega})\times \smoo^{1,\,1}(\bdy\Omega)$ that constitutes the data of a
Dirichlet problem of the form $\eqtag{\smoo(\overline{\Omega})}{\smoo^{1,1}(\bdy\Omega)}$.
Note that, given the above clarifications, these theorems are special cases of the above
meta-principle. They also represent a novelty of this work referred to by Item~(B) earlier in
this section.

\begin{theorem}\label{th:gen_cont-density}
Let $\Omega$ be a bounded domain in $\Cn$, $n\geq 2$, and assume that $\Omega$ admits a
unique solution to the Dirichlet problem $\eqtag{\smoo(\overline{\Omega})}{\smoo^{1,1}(\bdy\Omega)}$
for all admissible data. We are given a concave modulus of continuity, say $\comega$,
of the solution to the model complex Monge--Amp{\`e}re equation ${\rm (M)}$ with $g=F_0$
for some $F_0\in \modl$. Let $\phi: \bdy\Omega\to \R$ be a continuous function and let $f$ be 
a non-negative continuous function on $\overline{\Omega}$. Suppose:
\begin{itemize}
    \item $\phi\in \smoo_{\eta}(\bdy\Omega)$, where $\eta$ is a concave modulus of continuity, and
    \item $f^{1/n}\in \smoo_{\kappa\circ \comega}(\overline{\Omega}; [0,\infty))$,
    where $\kappa := \eta\circ \sqrt{\bcdot}$\,.
\end{itemize}
Then, the unique solution to the Dirichlet problem 
$\eqtag{\smoo(\overline{\Omega})}{\smoo(\bdy\Omega)}$ with the above data belongs to
$\smoo_{\kappa\circ \comega}(\overline{\Omega})$. 
\end{theorem}

\begin{theorem}\label{th:gen_Lp-density}
Let $\Omega$ be a bounded domain in $\Cn$, $n\geq 2$, and assume that $\Omega$ admits a
unique solution to the Dirichlet problem $\eqtag{\smoo(\overline{\Omega})}{\smoo^{1,1}(\bdy\Omega)}$
for all admissible data. We are given a concave modulus of continuity, say $\comega$,
of the solution to the model complex Monge--Amp{\`e}re equation ${\rm (M)}$ with $g=F_0$
for some $F_0\in \modl$. Let $\phi: \bdy\Omega\to \R$ be a continuous function. Suppose
\begin{itemize}
  \item $\phi\in \smoo_{\eta}(\bdy\Omega)$, where $\eta$ is a concave modulus of continuity, and
  \item $f$ is a non-negative function of class $\leb{p}(\Omega)$ for some $p>1$.
\end{itemize}
Let $q$ denote the conjugate exponent of $p$ and write $\nu(p) := 1/(nq+1)$.
For each $s\in (0, \nu(p))$, let $\omega^{(s)}$
be a power-like modulus of continuity such that
\[
  \omega^{(s)} \geq \max\{\eta\circ (\comega^{1/2}),\,\comega^{s},\,(\bcdot)^{2s}\}.
\]
Then, the unique solution to the Dirichlet problem 
$\eqtag{\leb{p}(\Omega)}{\smoo(\bdy\Omega)}$ with the above data belongs to
$\smoo_{\kappa^{(\eps,s)}}(\overline{\Omega})$ for each $s\in (0, 1/(nq+1))$ and each $\eps\in (0,1)$, where $\kappa^{(\eps,\,s)} := (\omega^{(s)}(\bcdot))^{(1-\eps)\nu(p)}$.
\end{theorem}

Before further discussion, three remarks are in order.

\begin{remark}\label{rem:concave_mod}
That a modulus of continuity of the solution to the model equation
${\rm (M)}$
with the properties
stated in Definition~\ref{defn:concave_mod} exists follows from the discussion on the ``least
concave majorant'' in \cite[Chapter~2, Section~6]{devoreLorentz:ca93}. As most of that
discussion focuses on a more general observation, we also direct the reader to the
\emph{proof} of \cite[Theorem~1.7]{banik:nscHcsCMe25} for the existence of a modulus of continuity,
say $\omega$, with the properties stated in Definition~\ref{defn:concave_mod} \emph{except},
perhaps, being strictly increasing. It is now easy, given that $\Omega$ is bounded, to produce
a modulus of continuity $\comega\geq \omega$ that has all the properties stated in
Definition~\ref{defn:concave_mod} 
\end{remark}

\begin{remark}\label{rem:indep}
The conclusions of the last two theorems are insensitive to the choice of $F_0\in \modl$. That is
because, having fixed an $F_0$ and with $\comega$ as in these theorems, $\comega$ is, up to a positive scaling, also a modulus of continuity of the solution to the model equation
${\rm (M)}$ corresponding to \emph{any other} $g\in \modl$; see
Proposition~\ref{prpn:indep}. 
\end{remark}

\begin{remark}
Theorem~\ref{th:gen_Lp-density} presupposes that a power-like modulus of continuity
$\omega^{(s)}$, with the additional property stated in this theorem, exists. This requires
a proof; see Lemma~\ref{l:power-like}.
\end{remark}

Meta-principle~\ref{meta:meta} and the clarifications that follow it hopefully answer the
question: \emph{Why do Theorems~\ref{th:gen_cont-density}
and~\ref{th:gen_Lp-density} not impose the same conditions on $\Omega$ as
Theorem~\ref{th:abstract}?} The answer to it is that Theorem~\ref{th:abstract} plays the
special role of identifying a class of domains $\Omega\Subset \Cn$\,---\,in terms of geometric
conditions on $\bdy\Omega$\,---\,on which explicit regularity statements for the
Dirichlet problems under consideration can be made. This is because, by the conclusions
of Theorem~\ref{th:abstract}, Theorems~\ref{th:gen_cont-density}
and~\ref{th:gen_Lp-density} are applicable to the domains identified. Moreover, a modulus
of continuity for the solution to the Dirichlet problems addressed by the latter theorems
can be read off from the data and the $\comega$ that Theorem~\ref{th:abstract} supplies.
This is \emph{precisely} the strategy that will be used to prove the theorems in
Section~\ref{ssec:fin_type}.
\smallskip

In terms of its hypothesis, Theorem~\ref{th:gen_Lp-density} subsumes all existing results on
the regularity of the Dirichlet problem $\eqtag{\leb{p}(\Omega)}{\smoo(\bdy\Omega)}$. Our proof,
in its philosophy, relies on a strategy in \cite{guedjKolodziejZeriahi:HcsMAe08} by
Guedj--Ko{\l}odziej--Zeriahi. However \emph{significant} adaptations of this strategy to our
context\,---\,wherein $\Omega$ is not necessarily strongly pseudoconvex, nor is $\bdy\Omega$
necessarily $\smoo^2$-smooth\,---\,are required. Additionally, experts will be aware of a
small gap in the argument of \cite[Lemma~4.2]{guedjKolodziejZeriahi:HcsMAe08}. This gap proved to
be innocuous: it is fixed by the arguments in the notes \cite{zeriahi:rmocsf20} by Zeriahi
(however, see Section~\ref{sec:loc-avg_subh} and our discussion and
counterexample preceding 
Result~\ref{r:zeriahi-technical}). It is this fix, supplemented by
Proposition~\ref{prpn:oscilation-estm}, that\,---\,for domains and data of the generality
admitted by Theorem~\ref{th:gen_Lp-density}\,---\,leads to the need for power-like moduli
of continuity in the statement of Theorem~\ref{th:gen_Lp-density}. Due to the subtleties and
hazards hinted at,
and as Theorems~\ref{th:abstract}, \ref{th:gen_cont-density} and~\ref{th:gen_Lp-density}
have been formulated to highlight a conceptual framework for the determination of moduli
of continuity, we shall be occasionally discursive in our proofs. Our proofs of
Theorems~\ref{th:abstract}, \ref{th:gen_cont-density} and~\ref{th:gen_Lp-density} are presented
in Sections~\ref{sec:abs_proof}, \ref{sec:gen_cont_proof}, and~\ref{sec:gen_Lp_proof},
respectively.
\medskip

\section{Applications of the main results}\label{sec:appl}

As alluded to in Section~\ref{sec:intro}, substantive geometric applications of the
\emph{Dirichlet} problem for the complex Monge--Amp{\`e}re equation for domains in $\Cn$
(except in the special cases mentioned above) require quantitative information about the
solutions to it. This is the theme uniting the applications presented in this paper.

\subsection{Visibility with respect to the Kobayashi distance}
Let $\Omega\varsubsetneq \Cn$ be a domain whose Kobayashi
pseudodistance is a distance (in which case we say that it is \emph{Kobayashi
hyperbolic}). The visibility property for such a domain, heuristically, is that geodesics
with end-points close to two distinct points in $\bdy\Omega$ must bend uniformly, in a
specific sense, into $\Omega$. In what follows, $K_{\Omega}$ will denote the Kobayashi
pseudodistance on $\Omega$. For $\Omega$ Kobayashi hyperbolic, a geodesic is a
path $\sigma: I\to \Omega$ ($I$ being an interval of positive length) such that
$K_{\Omega}(\sigma(s), \sigma(t)) = |s-t|$ for all $s,t\in I$. This is reminiscent
of the notion of visibility introduced by Eberlein--O'Neill in \cite{eberleinONeill:vm73}
in the context of Riemannian manifolds having non-positive sectional curvature, where the
role of $\bdy\Omega$ is played by an abstract boundary. This notion appears in and underlies
many results in a metric-geometric setting: in the setting of complete
CAT$(0)$ metric spaces, for instance; see \cite[Chapter~II]{bridsonHaefliger:msnpc99}. 
Given these antecedents, the visibility property
can be seen as a synthetic notion of non-positive curvature for the metric
space $(\Omega, K_{\Omega})$, and therein lies its utility.
\smallskip

In the next few paragraphs, \emph{$\Omega$ will refer to a Kobayashi hyperbolic domain.}
It is in general hard to determine when $(\Omega, K_{\Omega})$ is Cauchy-complete when
$\Omega\varsubsetneq \Cn$, $n\geq 3$. This, in view of the Hopf--Rinow theorem, makes it in general
hard to determine whether $(\Omega, K_{\Omega})$ is a geodesic space. Thus, in the
above-mentioned heuristic, geodesics must be substituted by $(\lambda,\kappa)$-almost-geodesics
(\emph{$(\lambda,\kappa)$-almost-geodesics} are essentially $(\lambda,\kappa)$-quasi-geodesics for
the distance $K_{\Omega}$ that are absolutely continuous; see \cite[Section~4]{bharali-zimmer:gdwnva17} for details). This is because, given any $\kappa>0$, any two distinct points
$z,w\in \Omega$ can be joined by a $(1,\kappa)$-almost-geodesic (hence a $(\lambda,\kappa)$-almost
geodesic for any $\lambda\geq 1$) in $\Omega$; see
\cite{bharali-zimmer:gdwnva17, bharali-zimmer:uvdeca23}. We now formally define the property
being discussed:

\begin{definition}\label{defn:visi}
Let $\Omega\varsubsetneq \Cn$ be a Kobayashi hyperbolic domain.
\begin{enumerate}[leftmargin=25pt]
  \item[$(1)$] Let $p$ and $q$ be two distinct points in $\bdy\Omega$. We say
  that the pair $\{p,q\}$ has the \emph{visibility property with respect to
  $K_\Omega$} if there exist neighbourhoods $U_p$ of $p$ and $U_q$ of $q$ in $\Cn$
  satisfying $\overline{U}_p\cap\overline{U}_q=\emptyset$ such that for each
  $\lambda\geq 1$ and each $\kappa\geq 0$, there exists a compact set
  $K\subset \Omega$ such that the image of each
  $(\lambda,\kappa)$-almost-geodesic $\sigma:[0,T]\to \Omega$ with
  $\sigma(0)\in U_p$ and $\sigma(T)\in U_q$ intersects $K$.
  \item[$(2)$] We say that \emph{$\bdy\Omega$ is visible with respect to $K_{\Omega}$} if every
  pair of distinct points $\{p,q\}\subset \bdy\Omega$ has the visibility property with respect
  to $K_\Omega$.
\end{enumerate}
\end{definition}

Visibility of $\bdy\Omega$ has proven to be very effective in deducing properties of holomorphic
mappings into $\Omega$. This has led to such diverse applications as the continuous extendability
of such maps, Picard-type theorems for such maps, Wolff--Denjoy-type theorems for domains
$\Omega$ (for which, recall, $\bdy\Omega$ is visible) that are far from being convex (and not
biholomorphic to any convex domain), etc. These are too numerous to cite here: instead, we refer
readers to \cite{bharali-zimmer:gdwnva17, braccinikolovthomas:vkgcdrp22,
bharali-zimmer:uvdeca23, chandelMaitraSarkar:nvwrkdca24, liuTaoWang:bribifcd24,
banikBharali:uvdmea25} and to the references therein. Recently, the notion of visibility and some
of the results hinted at were extended to domains in arbitrary complex manifolds
\cite{masanta:vdrKdcm26}. As visibility is defined in somewhat abstract terms, it is
valuable to exhibit classes of domains $\Omega\varsubsetneq \Cn$ defined in
Euclidean-geometric terms for which $\bdy\Omega$ is visible. This is our motivation for the following:

\begin{theorem}\label{th:lincvx_visi}
Let $\Omega$ be a bounded lineally convex domain in $\Cn$, $n\geq 2$, with $\smoo^\infty$-smooth
boundary of finite type. Then, $\bdy\Omega$ is visible with respect to $K_{\Omega}$.  
\end{theorem}

The relationship between the above theorem and the discussion in Section~\ref{sec:intro}
is a somewhat underexplored connection between estimates for the Kobayashi pseudometric
and the regularity of solutions to the complex Monge--Amp{\`e}re equation. The main aspect
of this connection is discussed in Section~\ref{ssec:kobayashi}. Also see
Remark~\ref{rem:Bh-Zi-Cat}.
\smallskip

\subsection{Continuous extension of proper holomorphic maps}
Our second application of the results in Section~\ref{ssec:fin_type} is a
condition on triples $(D,\Omega,F)$\,---\,where $F: D\to \Omega$ is a proper holomorphic map, 
and $D$ and $\Omega$ are bounded domains in complex Euclidean spaces of \textbf{differing}
dimension\,---\,for $F$ to extend to continuous map on $\overline{D}$. (In this situation,
we must consider $\dim_{\C}(D) < \dim_{\C}(\Omega)$ because if $\dim_{\C}(D) > \dim_{\C}(\Omega)$, then a holomorphic map $F: D\lrarw \Omega$ is never proper.) At first sight, this might appear intractable in view of the
following result:

\begin{result}[paraphrasing {\cite[Corollary~1.5]{forstneric:espdb86}} by Forstneri{\v c}]
\label{R:Frostneric}
For each integer $m\in \Z_+$, there is a proper holomorphic embedding
$F:\mathbb{B}^m\to \mathbb{B}^n$, $n=m+1+2s$ $($where $s=s(m)\in \Z_+$ depends only on $m)$,
such that $F$ does not extend continuously to $\overline{\mathbb{B}^m}$.
\end{result}

The above result presents a stark contrast to the case when $\dim_{\C}(D) = 
\dim_{\C}(\Omega)$ where, in many natural cases, \textbf{merely} the geometry of $\bdy{D}$
and $\bdy\Omega$ suffices for the continuous extension (or better) to $\overline{D}$ of a proper holomorphic
$F: D\to \Omega$. There is an extensive literature on this, but as the
$\dim_{\C}(D) = \dim_{\C}(\Omega)$ case isn't germane to this work, we refer readers
to the survey by Forstneri{\v c} \cite{forstneric:phms93}. It is  natural
to pose the following problem: \emph{seek interior conditions on $F: \B^m\to \B^n$,
$F$ proper holomorphic and $m<n$, that ensure that $F$ extends continuously to 
$\overline{\B^m}$.} This is reinforced by the research on proper holomorphic
maps $F: \B^m\to \B^n$, $m<n$, in which further information about $F$ is deduced, or all such
$F$, for specified pairs $(m,n)$, are classified; see \cite{huangJiyin:otgphmbb14}, for
instance, and see the references therein for a list of papers on the latter theme. All
results on this theme, the so-called ``rigidity properties'' of $F$, need to assume some
\emph{a priori} boundary regularity of $F$, which reinforces the utility of the problem
stated above in italics. It is from this perspective that Bharali--Masanta established the
following result:

\begin{result}[{\cite[Theorem~1.5]{bharali-masanta:scbKgpt26}}]
\label{r:BM_proper}
Let $D\varsubsetneq \C^m$ and $\Omega\varsubsetneq \C^n$ be bounded strongly pseudoconvex
domains with $m < n$. Let $F: D\to \Omega$ be a proper holomorphic map, and suppose there
exists some $p>m$ such that
\[
  \pd{F_{\mu}}{\partial z_{j}}{}\,\overline{\pd{F_{\nu}}{\partial z_{k}}{}} \in \leb{p}(D)
\]
for each $j, k: 1\leq j, k\leq m$ and each $\mu, \nu: 1\leq \mu, \nu\leq n$. Then $F$ extends as a continuous map $\widetilde{F}: (\overline{D}, \bdy{D})\to (\overline{\Omega}, \bdy{\Omega})$.
\end{result}

In fact, in \cite[Theorem~1.6]{bharali-masanta:scbKgpt26}, Bharali--Masanta consider
a larger class of domains than those in Result~\ref{r:BM_proper}, but the only 
$\smoo^2$-smoothly bounded domains that satisfy the hypothesis of
\cite[Theorem~1.6]{bharali-masanta:scbKgpt26} are the strongly pseudoconvex domains (this is
easy to show, but we shall 
not elaborate upon it).
In this work, we extend Result~\ref{r:BM_proper} to domains  of $F$ that are weakly pseudoconvex.

\begin{theorem}\label{th:cont_ext}
Let $D\varsubsetneq \C^m$, $m\geq 2$, be a  bounded domain that is either pseudoconvex with
real-analytic boundary or is a lineally convex domain with $\smoo^\infty$-smooth boundary of
finite type, let $\Omega\varsubsetneq \C^n$ be a bounded strongly pseudoconvex domain with
$\smoo^2$-smooth boundary, and suppose $m < n$. Let $F: D\to \Omega$ be a proper holomorphic map,
and suppose there exists some $p>m$ such that
\begin{equation}\label{eqn:F_condn}
  \pd{F_{\mu}}{\partial{z}_{j}}{}\,\overline{\pd{F_{\nu}}{\partial{z}_{k}}{}} \in \leb{p}(D)
\end{equation}
for each $j, k: 1\leq j, k\leq m$
and each $\mu, \nu: 1\leq \mu, \nu\leq n$. Then $F$ extends as a continuous map
$\widetilde{F}: (\overline{D}, \bdy{D})\to (\overline{\Omega}, \bdy{\Omega})$.
\end{theorem}

The connection between the above theorem and the results in Section~\ref{sec:intro} is the
use of an auxiliary complex Monge--Amp{\`e}re equation that helps in controlling the operator
norm of $F^\prime$. Since it is atypical for a pair of domains $(D, \Omega)$ with $\dim_{\C}(D)
\leq \dim_{\C}(\Omega)$ to admit any proper holomorphic map $F : D\to \Omega$, the question arises:
\emph{does there exist any pair $(D,\Omega)$ satisfying the conditions of
Theorem~\ref{th:cont_ext} that admits a proper holomorphic map $F : D\to \Omega$ that satisfies
\eqref{eqn:F_condn}?} (Such questions are often left unanswered in the literature on extension
of proper holomorphic maps.) For the hypothesis of Theorem~\ref{th:cont_ext}, this question of
abundance is an easy one. Consider:
\begin{align*}
    D &:= \{(z_1, z_2)\in \C^2: |z_1|^{2k_1} + |z_2|^{2k_2} < 1\},
    \quad k_1, k_2\in \Z_+\setminus\{1\}, \\
    \Omega &:= \B^{2+s}, \quad s\in \Z_+, \\
    F: D &\ni (z_1, z_2)\longmapsto (z_1^{k_1}, z_2^{k_2},
    \underbrace{0, 0,\dots, 0}_\text{$s$ terms}\,).
\end{align*}
Then $(D,\Omega,F)$ is a triple for which $D$ and $\Omega$ clearly satisfy the conditions
of Theorem~\ref{th:cont_ext}, $F: D\to \Omega$ is proper, and $F$ satisfies \eqref{eqn:F_condn}.
Many other examples can be given.
\smallskip

\section{Various connections with geometry}\label{sec:geom}
In this section, we elaborate upon the various aspects of geometry, associated with the Dirichlet
problem of our interest, alluded to in Sections~\ref{sec:intro} and~\ref{sec:appl}. But
first, let us explain some of the notation that appeared in those sections or will be needed
below.

\subsection{Frequently used notation}\label{ssec:notation}
We present a list of recurring notations (some of which were used without
comment in Sections~\ref{sec:intro} and~\ref{sec:appl}). But first, let us reiterate
the convention, stated in Section~\ref{sec:intro}, that if $S$ is a non-empty subset of $\C^n$,
then $\smoo(S)$ denotes the class of \emph{real-valued} continuous functions on $S$. In the list
that follows, $\Omega$ will denote a domain in $\Cn$. 
\begin{enumerate}[leftmargin=25pt]
  \item[$(1)$] For $v\in \Cn$, $\|v\|$ denotes the Euclidean norm of $v$.
  \vspace{0.66mm}
  
  \item[$(2)$] Given a non-empty set $S\subseteq \Cn$, $\smoo^{0,\alpha}(S)$ denotes
  the class of all real-valued functions on $S$ that satisfy a H{\"o}lder condition with H{\"o}lder
  exponent $\alpha$, $\alpha\in (0,1]$ (to clarify: a H{\"o}lder condition with H{\"o}lder exponent\,$=1$ implies a Lipschitz condition).
  \vspace{0.66mm}

  \item[$(3)$] If $\Omega\varsubsetneq \Cn$, then,
  given $k\in \Z_+$ and $\alpha\in (0,1]$, $\smoo^{k,\,\alpha}(\bdy\Omega)$
  denotes the class of all functions $g: U_{g}\to \R$, where $U_g$ is a neighbourhood of
  $\bdy\Omega$, such that $g\in \smoo^k(U_g)$ and all partial derivatives of $g$ of order
  $k$ belong to $\smoo^{0,\,\alpha}(U_g)$.
  \vspace{0.66mm}

  \item[$(4)$] $\smoo(\overline{\Omega})\cap {\sf psh}(\Omega)$ denotes the class of all 
  functions $u\in \smoo(\overline{\Omega})$ such that $u|_{\Omega}$ is plurisubharmonic.%
  \vspace{0.66mm}

  \item[$(5)$] If $\Omega\varsubsetneq \Cn$, then for any point $z\in \Omega$,
  $\delta_{\Omega}(z)$ denotes
  \[
    {\rm dist}_{Euc}(z, \bdy\Omega) := \inf\{\|z-\xi\|: \xi\in \bdy\Omega\}.
  \]

  \item[$(6)$] Given a point $z \in \Cn$ and $r>0$, $\mathbb{B}^n(z,r)$ denotes the open Euclidean
  ball in $\Cn$ with radius $r$ and centre $z$. For simplicity, we write $\mathbb{B}^n
  := \mathbb{B}^n(0,1)$ and $\D := \mathbb{B}^1(0,1)$.
  \vspace{0.66mm}

  \item[$(7)$] Given a point $x \in \R^N$ and $r>0$, $B^N(x,r)$ denotes the open Euclidean ball
  in $\R^N$ with radius $r$ and centre $x$.
  \vspace{0.66mm}

  \item[$(8)$] For a function $g: \Omega\to \R$ of class $\smoo^2$, $\cHess{g}$ denotes
  the complex Hessian matrix of $g$.
  \vspace{0.66mm}

  \item[$(9)$] If $D$ is a domain in $\R^N$, then ${\rm sh}(D)$ denotes the class of all
  subharmonic functions on $D$. Also, the class $\smoo(\overline{D})\cap {\rm sh}(D)$ has a
  meaning analogous to $\smoo(\overline{\Omega})\cap {\sf psh}(\Omega)$ above.
  \vspace{0.66mm}
  
  \item[$(10)$] $k_{\Omega}$ denotes the Kobayashi (pseudo)metric on $\Omega$.
  \smallskip
\end{enumerate}
A final clarification: if $\mathscr{O}$ is a non-empty open subset of $\Cn$, then 
$\leb{p}(\mathscr{O})$ will always be understood to denote the $\leb{p}$-class with respect
to the \textbf{Lebesgue measure} on $\mathscr{O}$.
\smallskip

\subsection{The geometry of $\bdy\Omega$}\label{ssec:discussion}
Let us elaborate upon the observations made right after Theorem~\ref{th:real-ana_H-reg} and
Theorem~\ref{th:abstract}. In doing so, we will briefly touch upon what is distinctive about the
methods used in some of our proofs. Note that the conditions (I) and (II${}^*$) discussed right
after Theorem~\ref{th:real-ana_H-reg} are a special case of the conditions $(1)$ and
$(2)$, respectively, in the statement of Theorem~\ref{th:abstract}. Hence, we
will focus on the latter conditions but, towards the end of this section, we shall make the
connection with Theorem~\ref{th:real-ana_H-reg} (and also with Theorem~\ref{th:lincvx_H-est}).
\smallskip

To make things precise, let us introduce the following Perron--Bremermann family on a
domain $\Omega\Subset \Cn$, $n\geq 2$, where
$\phi\in \smoo(\bdy\Omega; \R)$ and $f\in \smoo(\overline{\Omega}; [0,\infty))$:
\begin{align*}
  \widehat{\mathscr{B}}(\phi, f) &:= \{ v\in \smoo(\overline{\Omega})\cap {\rm psh}(\Omega):
  v|_{\bdy \Omega}= \phi \text{ and } (dd^c v)^n \geq f\V_n \}. 
\end{align*}
As a counterfactual, suppose we could assume that for each $\xi\in \bdy\Omega$ there exists a
function $\varphi_{\xi}\in \smoo(\overline\Omega)\cap {\sf psh}(\Omega)$ such that
\begin{enumerate}
  \item[$(1)$] $\varphi_{\xi}(z)\leq -\varkappa(\|z-\xi\|)$ for all $z\in \Omega$,
  \vspace{0.66mm}
  
  \item[$(2^*)$] $|\varphi_{\xi}(z) - \varphi_{\xi}(w)\| \leq \omega(\|z-w\|)$ for all $z,w\in \overline{\Omega}$,
  \smallskip
\end{enumerate}
where $\varkappa$ and $\omega$ are exactly as in the hypothesis of Theorem~\ref{th:abstract}.
(The condition (II) mentioned in Section~\ref{ssec:fin_type} is a special
case of the condition $(2^*)$.) If $\phi\in \smoo_{\eta}(\bdy\Omega; \R)$, then it is easy to
construct, adapting an argument in \cite[Section~6]{bedford-taylor:dpcmae76}, a uniformly
bounded family $\{h_{\xi}: \xi\in \bdy\Omega\}\subset \smoo(\overline{\Omega})\cap
{\rm psh}(\Omega)$ that admits a constant $C>0$ such that for every $\xi\in \bdy\Omega$:
\begin{enumerate}[leftmargin=25pt]
  \item[$(a)$] $h_{\xi}(z)\leq \phi(z)$ for all $z\in \bdy\Omega$,
  \item[$(b)$] $h_{\xi}(\xi)= \phi(\xi)$,
  \item[$(c)$] $|h_{\xi}(z) - h_{\xi}(w)|\leq C\,\eta\circ \sqrt{\varkappa^{-1}\circ\omega\,}
  (\|z-w\|)$ for all $z,w\in \overline{\Omega}$.
\end{enumerate}
The existence of the family $\{h_{\xi}: \xi\in \bdy\Omega\}$ is the crux of an argument implicit
in \cite{bedford-taylor:dpcmae76} that yields the following: 
\begin{itemize}
  \item a Perron-Bremermann-type family $\mathscr{B}(\phi, f)$,
  \emph{different} from $\widehat{\mathscr{B}}(\phi, f)$, that is non-empty.
  \item if $u:= \sup\mathscr{B}(\phi, f)$, then $u^* = u$, and $u$ is a solution of
  the Dirichlet problem $\eqtag{\smoo(\overline{\Omega})}{\smoo(\bdy\Omega)}$ for the
  above-mentioned data.
\end{itemize}
This, in brief, is the argument\,---\,hinted at in Section~\ref{ssec:fin_type}\,---\,that was
once \emph{expected} to prove Theorem~\ref{th:real-ana_H-reg}. We will not elaborate upon the family
$\sup\mathscr{B}(\phi, f)$ since, for reasons we will now discuss, it will not play a role in
this paper.
\smallskip

As discussed right after Theorem~\ref{th:real-ana_H-reg}, when exactly (II) holds
is in general unclear. In contrast, the domains featured in Section~\ref{ssec:fin_type}
are domains on which conditions (I) and (II${}^*$) hold true.
This is the motivation for the broad framework of
Theorem~\ref{th:abstract}\,---\,which forms the crucial first step in the proofs of the
theorems in Section~\ref{ssec:fin_type}\,---\,and the conditions
$(1)$ and $(2)$ in its hypothesis.
Under these conditions, the \emph{sketch
given above is a non-starter,} because the condition $(2)$ does not provide adequate
control on $\varphi_{\xi}$ for constructing a family $\{h_{\xi}: \xi\in
\bdy\Omega\}$ as described above that satisfies 
\textbf{condition~$\boldsymbol{(a)}$} for every $\xi\in \bdy\Omega$.
\smallskip

It is well understood that the crux of a pluripotential approach to proving a regularity
theorem for the Dirichlet problem
$\eqtag{\smoo(\overline{\Omega})}{\smoo(\bdy\Omega)}$
is to construct two
functions $V, \wt{V}\in {\rm psh}(\Omega)$ satisfying
\begin{equation}\label{eqn:pluri_squeeze}
  V\in \widehat{\mathscr{B}}(\phi, f) \quad\text{ and }
  \quad \wt{V}|_{\bdy\Omega} = -\phi,
\end{equation}
built from the family $\{\varphi_{\xi}: \xi\in \bdy\Omega\}$ and done in a manner that,
writing $u:= \sup\mathscr{\widehat{B}}(\phi, f)$,
one gets $|u^*(z)-u^*(\zt)|\leq \comega(\|z-\zt\|)$ for all $z\in \overline{\Omega}$ and for
all $\zt\in \bdy\Omega$, where $\comega$ is a concave modulus of continuity that \emph{can be
explicitly read off from the estimates on the elements of $\{\varphi_{\xi}: \xi\in \Omega\}$.}
(Evenutally, $u=u^*$ and is the solution sought.)
Even when  
$\bdy\Omega$ is strongly Levi pseudoconvex, this is not quite achievable for arbitrary boundary data
$\phi\in \smoo(\bdy\Omega; \R)$\,---\,hence the need for the auxiliary family
$\mathscr{B}(\phi, f)$. With the above-mentioned obstacles in mind, we point to the following features
that are distinctive about our proofs of Theorems~\ref{th:real-ana_H-reg},
\ref{th:lincvx_H-est}, and~\ref{th:abstract}:
\begin{enumerate}[leftmargin=25pt]
  \item We identify that, under the weak condition ($(1)$~\emph{AND}~$(2)$) in
  Theorem~\ref{th:abstract}, a version of the above
  construction is achievable for ``nice'' boundary data: i.e., $\phi\in \smoo^{1,1}(\bdy\Omega;
  \R)$.
  \vspace{0.66mm}
  
  \item At variance with what is stated in \eqref{eqn:pluri_squeeze}, the function $V$ may
  not belong to $\smoo(\overline{\Omega})$. This may seem to vitiate the argument in which
  the above-mentioned pair $(V,\wt{V})$ is needed. But we carry out a careful analysis, the
  need for which has not previously arisen in the literature, to establish that $V$ has
  the properties needed to play the role hinted at right after \eqref{eqn:pluri_squeeze}; see Remark~\ref{rem:distinctive}.
  \vspace{0.66mm}
  
  \item Theorems~\ref{th:real-ana_H-reg} and~\ref{th:lincvx_H-est} are proved in \textbf{two
  steps:} first applying Theorem~\ref{th:abstract} and then using its consequences together with
  Theorem~\ref{th:gen_cont-density} to handle non-$\smoo^{1,1}$ boundary data.
\end{enumerate}
\smallskip

Implicit in the last sentence is the fact that the domains in Theorems~\ref{th:real-ana_H-reg}
and~\ref{th:lincvx_H-est} admit families $\{\varphi_{\xi}: \xi\in \bdy\Omega\}\subset
{\rm psh}(\Omega)$ that satisfy the hypothesis of
Theorem~\ref{th:abstract}. We shall call each such $\varphi_{\xi}$ a \emph{good plurisubharmonic
peak function} (also see Definition~\ref{defn:psh_peak}). The existence of good plurisubharmonic
peak functions is proved in Section~\ref{sec:good_psh_peak}. The assertion in
Section~\ref{ssec:meta} that a family $\{\varphi_{\xi}: \xi\in \bdy\Omega\}\subset
{\rm psh}(\Omega)$ that satisfies the hypothesis of Theorem~\ref{th:abstract} encodes information
on the geometry of $\bdy\Omega$ will be immediately evident from the results in
Section~\ref{sec:good_psh_peak}.
\smallskip

\subsection{Connections with the Kobayashi metric}\label{ssec:kobayashi}
We elaborate upon the connection between the Dirichlet problem for the complex Monge--Amp{\`e}re
equation and the Kobayashi-metric estimates hinted at in Section~\ref{sec:appl}. A connection between these
two subjects could be intuited from works of the recent past. Compare, for instance, the hypothesis of
\cite[Theorem~1.2]{khanh:lbKmnpit16}\,---\,which is a simplification of a class of estimates by
Catlin in \cite{catlin:eimpddt89} and gives adequately good lower bounds for
$k_{\Omega}$\,---\,and that of \cite[Theorem~1.5]{haKhanh:brscMAepdit15}, under which a modulus of
continuity of the solution to the problem $\eqtag{\smoo(\overline{\Omega})}{\smoo(\bdy\Omega)}$
is deduced. To the best of our knowledge, such a connection was first made
by \cite[Theorem~4.2]{banikBharali:uvdmea25}. In \cite[Theorem~1.1]{bharali-masanta:scbKgpt26},
a Kobayashi-metric estimate is used to deduce the \emph{failure} of H{\"o}lder continuity of the
solutions to the Dirichlet problem for the complex Monge--Amp{\`e}re equation for certain classes
of smooth data on a family of domains having $\smoo^2$-smooth boundaries.%
\smallskip

The following is a general result that relies on the regularity theory for the Dirichlet problem to
estimate the Kobayashi metric and underlies the applications in Section~2.

\begin{proposition}\label{prpn:CMA_K-metric}
Let $\Omega$ be a bounded domain in $\Cn$, $n\geq 2$, and assume that $\Omega$ admits a
unique solution to the Dirichlet problem $\eqtag{\smoo(\overline{\Omega})}{\smoo^{1,1}(\bdy\Omega)}$
for all admissible data. Let $\comega$ be a concave modulus of continuity of the solution to the
following Dirichlet problem:
\begin{align*}
  (dd^c{u})^n &= 0, \text{ $u\in \smoo(\overline{\Omega})\cap {\sf psh}(\Omega)$}, \\
  u|_{\bdy\Omega} &= -2\|\bcdot\|^2. \notag
\end{align*}
Then there exists a constant $c > 0$ such that
\begin{equation} 
  k_{\Omega}(z; v) \geq 
  c\,\frac{\|v\|}
            {\comega(\delta_{\Omega}(z))^{1/2}}
            \quad \forall v\in T^{1,0}_z\Omega \text{ and } \forall z\in \Omega.
\end{equation}
\end{proposition}

\noindent{The above result is similar to Theorem~4.2 in our paper \cite{banikBharali:uvdmea25},
but uses a vocabulary more compatible with the theorems in this work. In order for our discussion
to be self-contained and since a simpler proof (using a more modern statement of
Richberg regularization) than that of \cite[Theorem~4.2]{banikBharali:uvdmea25} can be given, we
provide:}

\begin{proof}[The proof of Proposition~\ref{prpn:CMA_K-metric}]
Let $u$ denote the unique solution to the given Dirichlet problem, and
define
\[
  \varphi_1(z)\,:=\,u(z)+\|z\|^2 \quad \forall z\in \overline{\Omega}.
\]
By a version of Richberg's regularization theorem (see \cite[Theorem~1.1]{blocki:cmaohd96}, for
instance), there exists a function $\varphi_{2}\in \smoo^\infty(\Omega)\cap {\rm psh}(\Omega)$ 
such that
\begin{equation} \label{eqn:richberg-reg}
  0\leq \varphi_2(z)- \varphi_1(z)\leq \omega(\delta_{\Omega}(z)) \quad
  \forall z\in \Omega.
\end{equation}
Clearly, $\varphi_2$ extends continuously to $\overline\Omega$ (we shall refer to this extension
too as $\varphi_2$). Note that $\varphi_2|_{\bdy\Omega} = -\|\bcdot\|^2$. Write 
$U(z) := \varphi_2(z)+\|z\|^2$ for each $z\in \overline\Omega$. Since $\varphi_2$ is
plurisubharmonic on $\Omega$,
\begin{equation}\label{eqn:U_Levi}
  dd^c{U} \geq \omega_n \quad \text{ on } \Omega,
\end{equation}
where $\omega_n$ is the standard K{\"a}hler form.
\smallskip

Fix $z\in \Omega$. As $\bdy\Omega$ is compact, there exists a point $\xi_z\in \bdy\Omega$ such that
$\delta_{\Omega}(z) = \|z - \xi_z\|$. It follows from \eqref{eqn:richberg-reg} that
\begin{align}
  |U(z)|\,&\leq\,|\varphi_2(z) - \varphi_1(z)| + |\varphi_1(z) + \|z\|^2| \notag \\
  &\leq\,\comega(\delta_{\Omega}(z)) +
  |(\varphi_1(z) + \|z\|^2)- (\varphi_1(\xi_z) + \|\xi_z\|^2)|. 
  \label{eqn:aux}
\end{align}
By hypothesis and as $\|z-\xi_z\| = \delta_{\Omega}(z)$, we have
\[
  |(\varphi_1(z) + \|z\|^2)- (\varphi_1(\xi_z) + \|\xi_z\|^2)|
  \leq \comega(\delta_{\Omega}(z)) + 
  2\sup\{\|w\| : w\in \overline{\Omega}\}\,\delta_{\Omega}(z).
\]
Combining this estimate with \eqref{eqn:aux} and using the fact that
$\comega$ is concave, we see that there exists a constant $C>0$, which depends only on $\Omega$
and $\comega$, such that
\[
  |U(z)| \leq C\,\comega(\delta_{\Omega}(z)).
\]
As $\Omega$ was chosen arbitrarily, the above holds for every $z\in \Omega$.
\smallskip

As $\varphi_2|_{\bdy\Omega} = -\|\bcdot\|^2$, it follows that $U|_{\bdy\Omega} = 0$. Thus, by the
maximum principle, $U$ is a smooth negative plurisubharmonic function on $\Omega$. From the last
inequality and \eqref{eqn:U_Levi}, if follows by applying \cite[Proposition~6]{sibony:1981}
by Sibony that
\[
  k_{\Omega}(z; v) \geq 
  c\,\frac{\|v\|}
            {\comega(\delta_{\Omega}(z))^{1/2}}
            \quad \forall v\in T^{1,0}_z\Omega \text{ and } \forall z\in \Omega,
\]
for some constant $c>0$.
\end{proof}
\smallskip

\section{Classical analysis preliminaries}\label{sec:ana}
This section is devoted to a set of results in classical analysis that will be needed (sometimes
on more than one occasion) in proving the results stated in Sections~\ref{sec:intro}
and~\ref{sec:appl}. In what follows, we will freely make use of the notation introduced in
Section~\ref{ssec:notation} with no further comment.
\smallskip

We begin with three of the lemmas needed in the proof of Theorem~\ref{th:gen_Lp-density}.

\begin{lemma}\label{l:limsup}
Let $f,g:(0,\infty)\to \R$ be differentiable functions and suppose $g^\prime(x)\neq 0$ for
all $x\in (0,\infty)$. Assume that
\begin{equation}\label{eqn:zero}
    \lim_{x\to 0^+}f(x) = \lim_{x\to 0^+}g(x) = 0.
\end{equation}
If
\[
  \limsup_{x\to 0^+}\,(f^\prime\!/g^\prime)(x)
  = L,
\]
for some $L\in \R$, then
\[
  \limsup_{x\to 0^+}\,(f/g)(x)
  \leq L.
\]
\end{lemma}
\begin{proof}
Given an $\eps>0$, there exists $\delta(\eps)>0$ such that
\[
  L\leq \sup_{t\in (0,\delta(\eps))}(f^\prime\!/g^\prime)(t)
  < L+\eps.
\]
Fix $x\in (0,\delta(\eps))$. Now, if we pick any $y\in (0,x)$, then, by Cauchy's Mean Value
Theorem, there exists a point $c_y\in (y,x)$ such that, in view of the inequality above, we have
\[
  \frac{f(x)-f(y)}{g(x)-g(y)} = \frac{f^\prime}{g^\prime}(c_y) < L+\eps.
\]
In view of \eqref{eqn:zero}, taking $y\to 0^+$ in the inequality above gives us
\[
  \sup_{x\in (0,\delta(\eps))}(f/g)(x)
  \leq L+\eps.
\]
As $\eps>0$ was arbitrarily picked, the result follows.
\end{proof}

\begin{lemma}\label{l:power-like}
Let $\omega_1,\dots, \omega_M: [0,\infty)\to [0,\infty)$ be finitely many concave moduli of
continuity. Then, there exists a power-like modulus of continuity $\comega:[0,\infty)\to [0,\infty)$
such that $\comega\geq \max_{1\leq j\leq M}\omega_j$.
\end{lemma}
\begin{proof}
Let us write $\gamma := \max_{1\leq j\leq M}\omega_j$. Since each $\omega_j$ is concave on
$[0, \infty)$ and satisfies $\omega_j(0)=0$, it is subadditive. Consider $x,y\in [0,\infty)$.
There exists an integer $j(x,y)$ such that $1\leq j(x,y)\leq M$ and
$\gamma(x+y) = \omega_{j(x,y)}(x+y)$. Then, by subadditivity:
\begin{align*}
  \gamma(x+y) = \omega_{j(x,y)}(x+y) \leq \omega_{j(x,y)}(x) + \omega_{j(x,y)}(x)
  &\leq \max_{1\leq j\leq M}\omega_j(x) + \max_{1\leq j\leq M}\omega_j(y) \\
  &=\gamma(x)+\gamma(y). 
\end{align*}
As $x$ and $y$ were arbitrarily chosen, we conclude that $\gamma$ is subadditive. Then, for 
precisely the reason sketched in Remark~\ref{rem:concave_mod}, there exists a concave
modulus of continuity $\Gamma$ such that $\Gamma\geq \gamma$.%
\smallskip

It is a classical fact that the right-derivative of $\Gamma$, denoted by $\Gamma^\prime_+$, is
defined (as a $[0,+\infty]$-valued function) on $[0,\infty)$, is right-continuous on $(0,\infty)$,
is Borel measurable, is locally integrable at $0$, and satisfies
\[
  \Gamma(x) = \int_{0}^x\Gamma^\prime_+(t)\,dt
\]
for all $x\in [0,\infty)$; see, for instance, \cite[Chapter~1]{niculescuPersson:cfta-ca25}
(keeping in mind the fact that $\Gamma$ is concave if and only if $-\Gamma$ is convex).
Now, let $h: [0,\infty)\to [0,+\infty]$ be the function defined as follows:
\begin{itemize}
    \item $h(0):=+\infty$,
    \item $h|_{[2^{k}, 2^{k+1}]}$ is the function whose graph is the line-segment joining
    $(2^k, \Gamma^\prime_+(2^{k-1})+1)$ and $(2^{k+1}, \Gamma^\prime_+(2^k)+1)$, $k\in \Z$.
\end{itemize}
Since $\Gamma^\prime_+$ non-increasing (owing to the concavity of $\Gamma$), an elementary argument
shows that, by construction:
\begin{equation}\label{eqn:interim_props}
  h|_{(0,\infty)} > \Gamma^\prime_+|_{(0,\infty)} \quad\text{and}
  \quad h|_{(0,\infty)} \text{ is continuous.}    
\end{equation}
Furthermore,  
\[
  \int_{2^{-k}}^{2^{-k+1}}h(t)\,dt\,\leq\,2^{-k}(\Gamma^\prime_+(2^{-(k+1)})+1)\,\leq\,4
  \int_{2^{-(k+2)}}^{-(k+1)}(\Gamma^\prime_+(t)+1)\,dt, \quad k=1,2,3,\dots\,.
\]
Thus, $h$ is locally integrable at $0$. So, if we now define
\[
  \kappa(x) := \int_0^xh(t)\,dt \quad \forall x\in [0,\infty)
\]
(interpreting the integral on the right as a Lebesgue integral), then $\kappa(0)=0$ and
$\kappa$ is continuous. Moreover, by \eqref{eqn:interim_props}, $\kappa$ is strictly increasing,
$\kappa|_{(0,\infty)} > \Gamma|_{(0,\infty)}$, and $\kappa|_{(0,\infty)}$ is differentiable.
Finally, as $h$ is, by construction, non-decreasing, $\kappa$ is concave. Thus, $\kappa$ is 
a concave modulus of continuity that is differentiable on $(0,\infty)$.
\smallskip

Now, fix a constant $\eta\in (0,1)$. Define $\tau_{\eta}: [0,\infty)\to [0,\infty)$ by
\[
  \tau_{\eta}(x) := \begin{cases}
                        \eta^{-1}x^{\eta}, &\text{if $0\leq x\leq 1$}, \\
                        x+(\eta^{-1}-1), &\text{if $x\geq 1$.}
                    \end{cases}
\]
Let us define $\kappa_{\eta}:=\kappa\circ\tau_{\eta}$. It is elementary to check that:
\begin{enumerate}[leftmargin=25pt]
  \item[$(a)$] $\kappa_{\eta}$ is a continuous, strictly-increasing concave function.
  \item[$(b)$] $\kappa_{\eta}|_{(0,\infty)}$ is differentiable.
  \item[$(c)$] $\kappa_{\eta}(0)=0$ and $\kappa_{\eta}|_{(0,\infty)}>\kappa|_{(0,\infty)} 
  > \Gamma|_{(0,\infty)}\geq \gamma|_{(0,\infty)}$.
\end{enumerate}
For a constant $A>1$, whose value we shall specify presently, let 
$\kappa_{\eta,\,A} := \kappa_{\eta}(A\,\bcdot)$. We compute, to get
\begin{equation}\label{eqn:imp_ratio}
  \frac{\kappa^\prime_{\eta,\,A}(x)}{A\kappa^\prime_{\eta}(x)}
  = \frac{\kappa^\prime(\eta^{-1}A^{\eta}x^{\eta})}{\kappa^\prime(\eta^{-1}x^{\eta})A^{1-\eta}}
  \leq \frac{1}{A^{1-\eta}} \quad \forall x>0 \text{ sufficiently small.}
\end{equation}
The inequality follows from the fact that as $A>1$ and
$\kappa$ is concave, $\kappa^\prime(\eta^{-1}A^{\eta}x^{\eta})\leq \kappa^\prime(\eta^{-1}x^{\eta})$
whenever $x>0$. Now, \textbf{fix} an $r\in (0,1)$.
Choose $A$ so large that $A^{1-\eta}>1/r$. Then, by
\eqref{eqn:imp_ratio}, we have
\[
  \limsup_{x\to 0^+}\frac{\kappa^\prime_{\eta,\,A}(x)}{A\kappa^\prime_{\eta}(x)} < r.
\]
From the above inequality and Lemma~\ref{l:limsup}, taking $f=\kappa_{\eta,\,A}$ and $g:=\kappa_{\eta}$
therein, we get
\[
  \limsup_{x\to 0^+}\frac{\kappa_{\eta}(Ax)}{A\kappa_{\eta}(x)} < r.
\]
As $r\in (0,1)$ was arbitrarily chosen,
combining the above inequality with the observations $(a)$--$(c)$ above, we see\,---\,setting 
$\comega:= \kappa_{\eta}$\,---\,that $\comega$ is a power-like modulus satisfying $\comega\geq \max_{1\leq j\leq M}\omega_j$.
\end{proof}

For the next lemma, we require some notation. Given a domain
$\Omega\varsubsetneq \C^n$ and a bounded function $f: \Omega\to \R$, define
\begin{align}
  \Omega_{\delta} &:= \{z\in \Omega : \delta_{\Omega}(z)>\delta\}, \text{ and} \notag \\
  f_{r}(z) &:= \sup_{w\in \overline{\B^n}(z,r)}f(w) \quad
  \forall z\in \overline{\Omega}_{\delta} \text{ and } \forall r\in (0,\delta] \label{eqn:max_f}  
\end{align}
for every $\delta>0$ sufficiently small that $\Omega_{\delta}\neq \emptyset$.

\begin{lemma}\label{l:mod}
Let $\Omega$ be a bounded domain in $\Cn$ and let $f\in \smoo(\overline{\Omega})$. Let
$\omega$ be a concave modulus of continuity. For simplicity of notation, write
$\left(f|_{\Omega}\right)_{r} =: f_r$, $r>0$. Suppose there exist constants
$C_1, C_2, \delta_1, \delta_2>0$ and a constant $M>1$ such that $\Omega_{\delta_1}, \Omega_{M\delta_2}\neq \emptyset$
and such that:
\begin{enumerate}[leftmargin=25pt]
  \item[$(1)$] $|f(z)-f(w)|\leq C_1\omega(\delta)$ for every $z,w\in
  \Omega\setminus\Omega_{\delta}$ such that $\|z-w\|\leq \delta$ and for every
  $\delta\in (0, \delta_1]$.
  \item[$(2)$] $\sup_{\Omega_{M\delta}}(f_{\delta}-f) \leq C_2\omega(\delta)$
  for every $\delta\in (0,\delta_2]$. 
\end{enumerate}
Then, there exists a constant $C_3>0$ such that
$|f(z)-f(w)|\leq  C_3\omega(\|z-w\|)$ for all $z,w\in \overline{\Omega}$.
\end{lemma}
\begin{proof}
Since $\omega$ is concave on $[0, \infty)$ and satisfies $\omega(0)=0$, it is subadditive. In
particular, $\omega(Mx)\leq \leif{M}\omega(x)$ for all $x>0$. This is a fact that we will make use
of multiple times without further comment.
\smallskip

First fix $\delta\in (0,\delta_2]$. Then, by Condition~$(2)$ above:
\begin{align}
  |f(w)-f(z)|\leq f_{\delta}(z)-f(z)\leq C_2\omega(\delta) \quad \forall z\in \Omega_{M\delta},
  \; \ \forall w:\ &\|w-z\|\leq \delta \notag \\
  &\text{and } \forall \delta\in (0,\delta_2]. \label{eqn:core}
\end{align}
Write $\delta_0 := \min\{\delta_1,\delta_2\}$. We first examine the situation when
$z,w\in \Omega$ and $0<\|z-w\|\leq \delta_0/M$. \textbf{Fix} such a pair $z,w\in \Omega$ and
write $\delta := \|z-w\|$. We must consider three cases:

\medskip
\noindent{\textbf{Case 1.} $z,w\in \Omega\setminus \Omega_{M\delta}$.}
\smallskip

\noindent{As $\|z-w\|=\delta<M\delta$ and $M\delta\leq \delta_0\leq \delta_1$, all the constraints
stated in $(1)$ are satisfied by replacing $\delta$ by $M\delta$ therein, which gives us
\begin{equation}\label{eqn:small_1st}
  |f(z)-f(w)| \leq C_1\omega(M\delta) = C_1\omega(M\|z-w\|)\leq \leif{M}C_1\omega(\|z-w\|).
\end{equation}}

\medskip
\noindent{\textbf{Case 2.} $z, w\in \Omega_{M\delta}$.}
\smallskip

\noindent{As $\delta\leq \delta_0/M\leq \delta_2$, it is immediate from \eqref{eqn:core} that
\begin{equation}\label{eqn:small_2nd}
  |f(z)-f(w)| \leq C_2\omega(\delta) = C_2\omega(\|z-w\|).
\end{equation}}

\medskip
\noindent{\textbf{Case 3.} $z\in \Omega_{M\delta}$ and $w\in \Omega\setminus \Omega_{M\delta}$.}
\smallskip

\noindent{By definition of $\Omega_{M\delta}$, the ball $\B^n(z,M\delta)\varsubsetneq \Omega$.
Also, clearly, $w\in \B^n(z,M\delta)$. Denoting by $[z,w]$ the line segment joining $z$ and $w$, we
have $[z,w]\subset \B^n(z,M\delta)$. As $w\notin \Omega_{M\delta}$, there exists a point
$p\in [z,w]\cap \bdy\Omega_{M\delta}$ (which could be $w$ itself).
As $\|z-p\|\leq \delta\leq \delta_2$ and $\|p-w\|\leq \delta\leq \delta_1/M$, the pair $\{p,w\}$
satisfies the constraints stated in $(1)$ with $M\delta$ replacing $\delta$ while we can apply
\eqref{eqn:core} by taking $(z,w) = (z,p)$; this gives:
\begin{align}
  |f(z)-f(w)|\leq |f(z)-f(p)|+|f(p)-f(w)| &\leq C_2\omega(\delta) + C_1\omega(M\delta) \notag \\
  &\leq (C_2+\leif{M}C_1)\omega(\|z-w\|). \label{eqn:small_3rd}
\end{align}}

We must also examine the situation when $z,w\in \Omega$ and $\|z-w\|>\delta_0/M$. It is easy
to see in this case, since $\omega$ is a strictly increasing function, that
\[
 |f(z)-f(w)|\leq \frac{2\sup_{\overline{\Omega}}|f|}{\omega(\delta_0/M)}\,\omega(\|z-w\|).
\]
From this inequality and from \eqref{eqn:small_1st}--\eqref{eqn:small_3rd}, the desired estimate
follows when $z,w\in \Omega$. Owing to the continuity of $f$ on $\overline{\Omega}$
and of $\omega$, this estimate extends
to $\overline{\Omega}\times \overline{\Omega}$.
\end{proof}

The following is a classical and standard result whose proof relies on Jensen's inequality. Since
we will make use of it on multiple occasions, we record it here.

\begin{lemma}\label{l:concave_psh}
Let $\Omega$ be a domain in $\Cn$ and let $u$ be a negative plurisubharmonic function defined on
$\Omega$. Let $\kappa: [0,\infty)\to [0,\infty)$ be an increasing concave function. Then,
$-\kappa(-u)$ is a plurisubharmonic function.
\end{lemma}

The next result is also a classical result on concave functions. Its statement presumes the fact
that, given any concave function $\kappa$ defined on an interval $I\subseteq \R$, $\kappa$ has a
finite right derivative\,---\,denoted by $\kappa^\prime_+$\,---\,at each interior point of $I$.

\begin{lemma}\label{l:concave_approx}
Let $\kappa: [0,\infty)\to \R$ be an increasing concave function.  
Let $I\varsubsetneq
(0,\infty)$ be a compact interval. There exists a sequence $\{\kappa_{\nu}\}_{\nu\geq 1}$ of
smooth increasing concave functions defined on $I$ such that:
\begin{enumerate}[leftmargin=25pt]
  \item[$(a)$] $\kappa_{\nu}\lrarw \kappa$ uniformly on $I$.
  \item[$(b)$] $\kappa'_{\nu}\lrarw \kappa^\prime_+$ pointwise on $I$.
  \item[$(c)$] There exists a constant $M_I>0$ such that
  $\sup_{x\in I}\kappa_{\nu}'(x)\leq M_I$ for all $\nu\in \Z_+$.
\end{enumerate} 
\end{lemma}

The proof of the above lemma is an easy exercise\,---\,which we will skip\,---\,that relies on
the results in \cite[Chapter~1]{niculescuPersson:cfta-ca25} and the fact that a function
$\kappa: I\to \R$, $I$ an interval, is concave if and only if $-\kappa$ is convex.

\begin{result}[Choquet's Lemma; see~{\cite[Lemma~2.3.4]{klimek:pp91}}, for instance]
\label{r:Choquet-lemma}
Let $X$ be a separable metric space and let $\{u_{\alpha}\}_{\alpha \in A}$ be a
family of real-valued functions on $X$. Suppose that this family is locally
bounded from above. Then there exists a countable subset $B$ of $A$ such that
$$
  \Big(\sup_{\alpha \in A} u_{\alpha}\Big)^* = \Big(\sup_{\beta \in B} u_{\beta}\Big)^*.
$$
Moreover, if the functions $u_{\alpha}$ are lower-semicontinuous, then $B$ can be
chosen so that
$$
  \sup_{\alpha \in A} u_{\alpha} = \sup_{\beta \in B} u_{\beta}.
$$
\end{result}

The next result will also be needed in proving Theorem~\ref{th:gen_Lp-density}. We require some
notation. Given a domain $\Omega\varsubsetneq \C^n$, $\Omega_{\delta}$, for $\delta>0$, was
defined just before Lemma~\ref{l:mod}. Given a function $f\in \leb{1}_{{\rm loc}}(\Omega)$,
define
\[
  \wt{f}_r(z) := \frac{1}{\sigma_{2n-1}r^{2n-1}}\int_{\bdy\B^n(z,r)}f(\zt)\,d\sigma(\zt)
  \quad \forall z\in \overline{\Omega}_{\delta} \text{ and } \forall r\in (0,\delta] \label{eqn:avg_f}  
\]
for every $\delta>0$ sufficiently small that $\Omega_{\delta}\neq \emptyset$. Here
$\sigma$ denotes the standard surface measure and, given $N\in \Z_+\setminus \{1\}$,
$\sigma_{N-1}$ is the surface area of the unit Euclidean ball in $\R^N$. With the above
notation, we present an identity that we will make use of on multiple occasions.

\begin{lemma}\label{l:P-J}
Let $\Omega$ be a domain in $\Cn$ and let $u$
be a subharmonic function on $\Omega$, $u\not\equiv -\infty$.
Let $\delta>0$ be so small that $\Omega_{\delta}\neq \emptyset$. Let $\open$ be a non-empty
open set in $\Omega_{\delta}$. Then, there exists a constant $C_n>0$ that depends only on
$n$ such that
\[
  \int_{\open}\big(\wt{u}_{\delta/2}(z)-u(z)\big)\,dV(z)
  = C_n\int_{0}^{\delta/2}t^{1-2n}\int_{\B^n(0,t)}\int_{\open+w}d(\laplc{u})\,dV(w)\,dt,
\]
where $\laplc{u}$ denotes the Riesz measure associated with $u$.
\end{lemma}
\begin{proof}
Fix a point $z\in \open$. By the Poisson--Jensen identity, we get
\[
  \wt{u}_{\delta/2}(z)-u(z) = \frac{1}{\sigma_{2n-1}}\int_{0}^{\delta/2}t^{1-2n}\laplc{u}
  (\B^n(z,t))\,dt.
\]
Here, the integral of the Green's function for $\B^n(z,\delta/2)$ in the Poisson--Jensen identity
simplifies to the above expression owing to our evaluation of $u$ at the centre of $\B^n(z,
\delta/2)$. This relationship to the Green's function, in fact, yields the following: if we fix
an $r>0$ with the property that $\B^n(z,r)\Subset \Omega$ for every $z\in \open$, then
\begin{equation}\label{eqn:mble}
  (0,r]\times \open\ni (t,z)\longmapsto \laplc{u}(\B^n(z,t)) \text{ is a
  $\mathscr{B}([0,r))\otimes\mathscr{B}(\open)$-measurable function}
\end{equation}
(where, given a non-empty Borel subset $S$ of some Euclidean space, $\mathscr{B}(S)$ denotes the
Borel $\sigma$-algebra on $S$). By a similar reasoning
\begin{equation}\label{eqn:mble_alt}
   \B^n(0,r)\ni w\longmapsto \laplc{u}(\open+w) \text{ is a Borel measurable function.}
\end{equation}
Therefore, expressing $1/\sigma_{2n-1}$ as $C_n$, we have
\begin{align}
  \int_{\open}\big(\wt{u}_{\delta/2}(z)-u(z)\big)\,dV(z)
  &= C_n\int_{\open}\int_{0}^{\delta/2}t^{1-2n}\laplc{u}(\B^n(z,t))\,dt\,dV(z) \notag \\
  &= C_n\int_{0}^{\delta/2}t^{1-2n}\int_{\open}\laplc{u}(\B^n(z,t))\,dV(z)\,dt.
  \label{eqn:P-J}
\end{align}
The second equality follows, in view of \eqref{eqn:mble}, by Tonelli's theorem. Now, 
\eqref{eqn:P-J} gives us
\begin{align}
  \int_{\open}\big(\wt{u}_{\delta/2}(z)-u(z)\big)\,dV(z)
  &= C_n\int_{0}^{\delta/2}t^{1-2n}\int_{\open}\int_{\Omega}
        \mathbbm{1}_{\B^n(z,t)}(w)\,d(\laplc{u})(w)\,dV(z)\,dt \notag \\
  &= C_n\int_{0}^{\delta/2}t^{1-2n}\int_{\Omega}\int_{\open} 
        \mathbbm{1}_{\B^n(w,t)}(z)\,dV(z)\,d(\laplc{u})(w)\,dt \notag \\
  &= C_n\int_{0}^{\delta/2}t^{1-2n}\int_{\Omega}
        {\boldsymbol{\sf m}}(\open\cap \B^n(w,t))\,d(\laplc{u})(w)\,dt, 
  \label{eqn:P-J_twisted}
\end{align}
where $\boldsymbol{\sf m}$ denotes the Lebesgue measure. The second equality above
follows from Tonelli's theorem, which is applicable here as $\laplc{u}$ is
a $\sigma$-finite Borel measure. 
\smallskip

Note that, by \eqref{eqn:mble_alt}, the integral on the left-hand side below is defined
for every $t\in (0,\delta/2)$. We compute:
\begin{align*}
  \int_{\B^n(0,t)}\int_{\open+w}d(\laplc{u})\,dV(w)
  &= \int_{\B^n(0,t)}\int_{\Omega}\mathbbm{1}_{\open+w}(\zt)\,d(\laplc{u})(\zt)\,dV(w) \\
  &= \int_{\Omega}\int_{\B^n(0,t)}\mathbbm{1}_{\open}(\zt-w)\,dV(w)\,d(\laplc{u})(\zt) \\
  &= \int_{\Omega}{\boldsymbol{\sf m}}(\open\cap \B^n(\zt,t))\,d(\laplc{u})(\zt).
\end{align*}
Comparing the above equality with \eqref{eqn:P-J_twisted}, the result follows.
\end{proof}

\section{Results on the $\big(dd^c(\bcdot)\big)^n$ operator}\label{sec:CMA_op}
This section is devoted to an overview of the $\big(dd^c(\bcdot)\big)^n$ operator and to
results in pluripotential theory relating to the behaviour of the $\big(dd^c(\bcdot)\big)^n$
operator that we will need in our proofs.
\smallskip

\subsection{Properties of the $\boldsymbol{\big(dd^c(\bcdot)\big)^n}$ operator}\label{ssec:CMA_op}
We begin with the bare esentials for the complex Monge--Amp{\`e}re operator
$\big(dd^c(\bcdot)\big)^n$ introduced in Section~\ref{sec:intro}. Let $\Omega \Subset \Cn$ be
a domain.
Let $\mathcal{M}_{n}(\Omega)$ denote the class of $(n,n)$-currents on $\Omega$
of order $0$, equipped with the topology of ${\rm weak}^*$ convergence. Since currents
constitute the topological dual of the class of test forms of specified (bi)degree, the
topology on them is the ${\rm weak}^*$ topology. However, \emph{in the
context that we are interested in}, some of the literature on the subject features the
term ``weak topology'' for the above topology, which is terminology
borrowed from probability theory. This context is as follows: positive
currents in $\mathcal{M}_{n}(\Omega)$ are identified with $(n,n)$-differential forms with
measure coefficients.
\smallskip

An elementary computation, for any $\smoo^2$-smooth function $u$ on $\Omega$, yields the
following identity:
\begin{equation} \label{eqn:An}
  (dd^c{u})^n\,
  :=\,\underbrace{dd^c{u}\wedge\dots \wedge dd^c{u}}_{n \ \text{factors}}
  = A_n (\det\cHess{u}) \V_n, \quad \text{where } A_n:= {4^n}n\,!\, .
\end{equation}
If $u\in \smoo^2(\Omega)\cap {\rm psh}(\Omega)$, then $\det(\cHess{u}) \geq 0$. Thus, in
this case, $(dd^c{u})^n$ is a positive $(n,n)$-current in $\mathcal{M}_{n}(\Omega)$.
Bedford--Taylor \cite[Proposition~2.3]{bedford-taylor:dpcmae76} showed that there exists
a continuous operator
\[
  \big(dd^c(\bcdot)\big)^n: \smoo(\Omega)\cap {\rm psh}(\Omega)\to \mathcal{M}_{n}(\Omega)
\]
that extends $\big(dd^c(\bcdot)\big)^n|_{\smoo^2(\Omega)\cap {\rm psh}(\Omega)}$ (the latter
as defined by \eqref{eqn:An}). By the density of $\smoo^2(\Omega)\cap {\rm psh}(\Omega)$
in $\smoo(\Omega)\cap {\rm psh}(\Omega)$, we get that $(dd^c{u})^n$ is a positive
$(n,n)$-current for every $u \in \smoo(\Omega)\cap {\rm psh}(\Omega)$.
\smallskip

In fact, $(dd^c{u})^n$ can be defined for $u\in \leb{\infty}(\Omega)\cap {\rm psh}(\Omega)$.
We mention this\,---\,even though, in what follows, we will only be concerned with the 
class $\smoo(\overline{\Omega})\cap {\rm psh}(\Omega) \varsubsetneq 
\leb{\infty}(\Omega)\cap {\rm psh}(\Omega)$\,---\,because several results on the behaviour
of the operator $\big(dd^c(\bcdot)\big)^n$ that we will need are stated for the
class $\leb{\infty}(\Omega)\cap {\rm psh}(\Omega)$.
\smallskip

One such result is a type of comparison principle, which will be useful in several
of our proofs.

\begin{result}[see~{\cite[Corollary~3.30]{guedj-zeriahi:dcMAe17}}, for instance]
\label{r:comp-prin}
Let $\Omega$ be a bounded domain in $\Cn$. Let $u, v \in \leb{\infty}(\Omega) \cap \psh$
be such that $\liminf_{z \to \xi}(u(z) - v(z)) \geq 0$ for all $\xi \in \bdy \Omega$.
Suppose $(dd^cu)^n \leq (dd^cv)^n$. Then, $u \geq v$ on $\Omega$.
\end{result}

We will also need, in proving Theorem~\ref{th:gen_Lp-density}, a version of the comparison
principle for Riesz masses of subharmonic functions. A more general result than the one
below holds true; we will just state and prove what we need. We give a proof of it here
because we could not find a precise statement of the following result in the literature.
Our proof closely follows the strategy of the proof of \cite[Lemma~3.7.2]{klimek:pp91},
which is attributed to Cegrell.

\begin{proposition}\label{prpn:Riesz_comp}
Let $\Omega$ be a bounded non-empty open set in $\R^N$ and let 
$u, v\in \smoo(\overline{\Omega})\cap {\rm sh}(\Omega)$ such that $u|_{\bdy\Omega} = 
v|_{\bdy\Omega}$ and $u|_{\Omega}>v|_{\Omega}$. Then, with $\laplc{u}$ and $\laplc{v}$
denoting the Riesz measures associated with $u$ and $v$, respectively, we have
\[
  \int_{\Omega}d(\laplc{u}) \leq \int_{\OM}d(\laplc{v}). 
\]
\end{proposition}
\begin{proof}
For any $\eps>0$,
define $u_{\eps} := \max\{u-\eps, v\}$. By continuity, the compactness of
$\overline{\Omega}$, and the condition $u|_{\bdy\Omega} = v|_{\bdy\Omega}$, we can find
an integer $N\in \Z_+$ sufficiently large and
a sequence of \emph{non-empty} open subsets $\Omega_{(\nu)}\Subset \Omega$ such that
\[
  \Omega_{(\nu)} \Subset \Omega_{(\nu+1)}, \quad \nu = 1, 2, 3,\dots\,, 
\]
and such that
\begin{equation}\label{eqn:match}
  u_{1/(N+\nu)}(z) = v(z) \quad \forall z\in \Omega\setminus \Omega_{(\nu)}
  \quad \forall\nu\in \Z_+.
\end{equation}
Pick $\chi_{\nu}\in \smoo^{\infty}_{c}(\Omega)$ with the following properties:
\begin{itemize}
  \item $\left. \chi_{\nu}\right|_{\overline{\Omega_{(\nu)}}}=1$,
  \item $\chi_{\nu}$ takes values in $[0,1]$,
  \item ${\rm supp}(\chi_{\nu}) \subset \Omega_{(\nu+1)}$.
\end{itemize}
We have
\[
  \int_{\Omega}\chi_{j}\,d(\laplc{u_{1/(N+\nu)}})
  = \int_{\Omega}u_{1/(N+\nu)}(\laplc\chi_{j})\,dV
  = \int_{\Omega}v(\laplc\chi_{j})\,dV
  = \int_{\Omega}\chi_{j}\,d(\laplc{v}) \quad \forall j\geq \nu,
\]
and for each $\nu\in \Z_+$. The first and third equalities are the result of identifying the
Riesz measures associated with $u_{1/(N+\nu)}$ and $v$ with the distributions $\laplc{u_{1/(N+\nu)}}$
and $\laplc{v}$, respectively, while the second equality
is due to \eqref{eqn:match}. As $\chi_{j}\uparrow 1$ on $\Omega$, by the above
equalities and the Monotone Convergence Theorem, we have
\begin{equation}\label{eqn:equality_nu}
  \int_{\Omega}d(\laplc{u_{1/(N+\nu)}}) = \int_{\Omega}d(\laplc{v}) \quad \forall \nu\in \Z_+.   
\end{equation}
By the properties of ${\rm weak}^*$ convergence (see e.g., \cite[Proposition~3.3.1]{klimek:pp91})
and by the above-mentioned identification of Riesz measures associated with subharmonic functions
with their distributional Laplacians, we see that if we have a sequence 
$\{U_{\nu}\}_{\nu\geq 1}\subset \leb{\infty}_{{\rm loc}}(\Omega)\cap {\rm sh}(\Omega)$
and a function $U_{\infty}\in \leb{\infty}_{{\rm loc}}(\Omega)\cap {\rm sh}(\Omega)$ such
that $U_{\nu}\uparrow U_{\infty}$ pointwise, then 
$\laplc{U_{\nu}} \overset{{\rm weak}^*}{\longrightarrow} \laplc{U_{\infty}}$. Thus, for
$\{u_{1/(N+\nu)}\}_{\nu\geq 1}$, if we
consider any $g\in \smoo_{c}(\Omega; [0,\infty))$ with $\|g\|_{\infty} = 1$, then, by
the definition of ${\rm weak}^*$ convergence and \eqref{eqn:equality_nu}, we have
\begin{align*}
  \int_{\Omega}g\,d(\laplc{u})
  = \lim_{\nu\to \infty}\int_{\Omega}g\,d(\laplc{u_{1/(N+\nu)}})
  &\leq \limsup_{\nu\to \infty}\int_{\Omega}d(\laplc{u_{1/(N+\nu)}}) \\
  &= \int_{\Omega}d(\laplc{v}) && [\,\text{by \eqref{eqn:equality_nu}}\,].
\end{align*}
But since the above is true for any $g\in \smoo_{c}(\Omega; [0,\infty))$ with the
stated properties, the result follows.
\end{proof}

It will also be very helpful to use the fact that, in an appropriate sense, the operator
$\big(dd^c(\bcdot)\big)^n$ is continuous along monotone sequences of plurisubharmonic functions.
This is the consequence of the following

\begin{result}\label{r:quasi-cont}
Let $\{u_{k}^\nu\}_{\nu\geq 1}, \ 0 \leq k \leq n,$ be sequences in
$\leb{\infty}_{\rm loc}(\Omega) \cap \psh$.
\begin{enumerate}[leftmargin=25pt]
  \item[$(1)$] $($\cite[Theorem~3.23]{guedj-zeriahi:dcMAe17}$)$ Suppose there are functions $u_0, \cdots, u_k
  \in \leb{\infty}_{\rm loc}(\Omega) \cap \psh$ such that $u_{k}^\nu \uparrow u_k$ almost everywhere
  for each $k$. Then,
  \[
    u_{0}^\nu\bcdot dd^c u_{1}^\nu \wedge \cdots \wedge dd^c u_{k}^\nu \to u_0 \bcdot dd^cu_1 \wedge \cdots \wedge dd^cu_k \ \ \text{as } \nu \to \infty
  \]
  in the sense of currents.
  \item[$(2)$] 
  $($\emph{paraphrasing} \cite[Theorem~3.18]{guedj-zeriahi:dcMAe17}$)$ Suppose there are functions
  $u_0, \cdots, u_k\in \leb{\infty}_{\rm loc}(\Omega) \cap \psh$ such that $u_{k}^\nu \downarrow u_k$ almost everywhere for each $k$. Then,
  \[
    u_{0}^\nu\bcdot dd^c u_{1}^\nu \wedge \cdots \wedge dd^c u_{k}^\nu \to u_0 \bcdot dd^cu_1 \wedge \cdots \wedge dd^cu_k \ \ \text{as } \nu \to \infty
  \]
  in the sense of currents.
\end{enumerate}
\end{result}

One of the ways in which the continuity of the operator $\big(dd^c(\bcdot)\big)^n$
along monotone sequences of plurisubharmonic functions is useful is in establishing the following
result:

\begin{lemma}\label{l:CMA_dominates}
Let $\Omega$ be a bounded domain in $\Cn$ and let $u\in \leb{\infty}(\Omega)\cap \psh$. Let $f$ be a
bounded, non-negative continuous function defined on $\Omega$. Suppose there exists a constant $C>0$
such that
\begin{equation}\label{eqn:pos_cond}
  dd^cu \geq C\omega_n \geq f^{1/n}\omega_n  
\end{equation}
as positive $(1,1)$-currents, where $\omega_n$ is the standard K{\"a}hler form,
$(i/2)\sum_{j=1}^n dz_j\wedge d\zbar_j$, on $\Cn$. Then $(dd^cu)^n\geq 2^{-n}f\V_n$ (as positive
measures).
\end{lemma}

The above lemma is standard; we state it here merely because we did not find this particular
formulation stated as a lemma in the literature. A sketch of its proof is as follows. Consider
the standard regularization 
$\{\chi_{\eps}*u: \eps>0\}$ of $u$\,---\,where $\chi \in\smoo_{c}^\infty(\Cn)$ is a
non-negative polyradial cut-off function with $\|\chi\|_1=1$ (where $\chi_{\eps} :=
\eps^{-2n}\chi(\bcdot/\eps)$). As $\chi_{\eps}*u \downarrow u$ pointwise, fixing a domain
$\wt{\Omega}\Subset \Omega$ and applying Result~\ref{r:quasi-cont}-$(2)$ to $\widetilde{\Omega}$
with $k=1$, $u_0\equiv 1$, and $u^{\nu}_1 = (\chi_{1/\nu}*u)|_{\wt{\Omega}}$ gives
us\,---\,in view of \eqref{eqn:pos_cond}\,---\,the relation
\[
  dd^c(\chi_{1/\nu}*u) \geq 2^{-1}f^{1/n}\omega_n \; \;\text{on $\wt{\Omega}$ for all
  $\nu$ sufficiently large.}
\]
From this, a version of the desired relation\,---\,with $\wt{\Omega}$ in place of $\Omega$ and
$(\chi_{1/\nu}*u)|_{\wt{\Omega}}$ in place of $u$\,---\,is immediate since $\chi_{1/\nu}*u$ is
smooth. The relation $(dd^cu)^n\geq 2^{-n}f\V_n$ on $\Omega$ now follows from an appropriate
application of Result~\ref{r:quasi-cont}-$(2)$ and the fact that $\wt{\Omega}$ is arbitrary.
\smallskip

Next, we define a term that has been used informally in previous sections.

\begin{definition}\label{defn:psh_peak}
Let $\Omega\varsubsetneq \Cn$ be a proper domain in $\Cn$. Let $\xi\in \bdy\Omega$. A function
$\varphi: \overline{\Omega}\to \R$ is called a \emph{plurisubharmonic peak function at
$\xi$} if $\varphi\in \smoo(\overline{\Omega})\cap {\rm psh}(\Omega)$ and satisfies
\[
  \varphi(\xi) = 0 \quad\text{and}
  \quad \varphi|_{\overline{\Omega}\setminus \{\xi\}} < 0.
\]
\end{definition}

We conclude this section with a couple of results on the regularity of the solutions of 
some very specific Dirichlet problems.

\begin{proposition}\label{prpn:indep}
Let $\Omega$ be a bounded domain in $\Cn$, $n\geq 2$, and assume that $\Omega$ admits a
unique solution to the Dirichlet problem $\eqtag{\smoo(\overline{\Omega})}{\smoo^{1,1}
(\bdy\Omega)}$ for all admissible data. Let $\comega$ be a concave modulus of continuity of the
solution to the model complex Monge--Amper{\`e} equation ${\rm (M)}$ with $g=F_0$
for some $F_0\in \modl$. Then the solution to ${\rm (M)}$ belongs to
$\smoo_{\comega}(\overline{\Omega})$ for any $g\in \modl$. 
\end{proposition}
\begin{proof}
Let $\Psi$ denote the solution of ${\rm (M)}$ corresponding to $g=F_0\in \modl$. For each
$\xi\in \bdy\Omega$, define
\[
  \varphi_{\xi}(z) := 2(\Psi(z)+\|z\|^2) - \|z-\xi\|^2 \quad \forall z\in \overline{\Omega}.
\]
Since, by construction, $dd^c\varphi_{\xi}\geq \omega_n$, $\varphi_{\xi}\in
\smoo(\overline{\Omega})\cap \psh$. As $(\Psi+\|\bcdot\|^2)$ is plurisubharmonic and vanishes on
$\bdy\Omega$, it follows from the maximum principle that $(\Psi+\|\bcdot\|^2)\leq 0$.
Due to the concavity of $\comega$ and the fact that $\Omega$ is bounded,
there exists a constant $C>0$ such that
\[
  |\varphi_{\xi}(z)-\varphi_{\xi}(w)|\leq C\,\comega(\|z-w\|)
  \quad \forall z,w\in \overline{\Omega}
\]
for each $\xi\in \bdy\Omega$. As $(\Psi+\|\bcdot\|^2), \,\varphi_{\xi}\leq 0$
and $\varphi_{\xi}(\xi)=0$, it follows that
\begin{equation}\label{eqn:peak_nice}
  -C\,\comega(\|z-\xi\|)\leq \varphi_{\xi}(z)\leq -\|z-\xi\|^2 \quad
  \forall z\in \overline{\Omega} \text{ and } \forall \xi\in \bdy\Omega.
\end{equation}
Thus, $\Omega$ satisfies the conditions stated in Theorem~\ref{th:abstract} with
\[
  \omega = C\,\comega \quad\text{and} \quad \varkappa = (\bcdot)^2.
\]
Now consider any $g \in \modl$. As $g\in \smoo^\infty(\overline{\Omega})$, and either $g>0$ or
$g\equiv 0$, $g^{1/n}\in \smoo_{\comega}(\overline{\Omega}; [0,\infty))$. Now observe that, in
the notation of Theorem~\ref{th:abstract}, $2\in \mathscr{I}_{\Omega}$. From the above observations
and from Theorem~\ref{th:abstract}, and as $\smoo_{C\comega}(\overline{\Omega})
= \smoo_{\comega}(\overline{\Omega})$, it follows that the solution to the model equation
${\rm (M)}$ belongs to $\smoo_{\comega}(\overline{\Omega})$.
\end{proof}

The \emph{proof} of the above proposition lets us establish the following lemma. Its lax
hypothesis enables us to to use it in varied situations that will arise in this paper.

\begin{lemma}\label{l:psh_peak}
Let $\Omega$ be bounded domain in $\Cn$, $n\geq 2$, with the property that the Dirichlet problem
\begin{equation}\label{eqn:model}
  \left.
  \begin{array}{r l}
    (dd^c{U})^n &\mkern-9mu{= \V_n, \; 
    \text{ $U\in \smoo(\overline{\Omega})\cap {\sf psh}(\Omega)$},} \\
    U|_{\bdy\Omega} &\mkern-9mu{= -\|\bcdot\|^2,}
    \end{array} \right\} 
\end{equation}
has a unique solution. If $\Psi$ denotes this solution, then 
the function $\Psi+\|\bcdot\|^2\geq 0$ on $\overline{\Omega}$ and,
for each $\xi\in \bdy\Omega$,
the function $\varphi_{\xi}: \overline{\Omega}\to \R$ defined as
\[
  \varphi_{\xi}(z) = 2(\Psi+\|z\|^2)-\|z-\xi\|^2 \quad \forall z\in \overline{\Omega}
\]
is a plurisubharmonic peak function at $\xi$.
\end{lemma}
\begin{proof}
Fix a $\xi\in \bdy\Omega$.
From the \emph{proof} of Proposition~\ref{prpn:indep}, taking $F_0\equiv 1$, we see that
\begin{enumerate}[leftmargin=25pt]
  \item[$(a)$] $\Psi+\|\bcdot\|^2 \in \smoo(\overline{\Omega})\cap {\sf psh}(\Omega)$.
  \item[$(b)$] $\Psi+\|\bcdot\|^2\leq 0$ on $\overline{\Omega}$.
  \item[$(c)$] $dd^c(\Psi+\|\bcdot\|^2)\geq \omega_n$.
\end{enumerate}
From $(a)$ and $(c)$, it follows that $dd^c\varphi_{\xi}\geq \omega_n$, which implies
that $\varphi_{\xi}\in \smoo(\overline{\Omega})\cap {\sf psh}(\Omega)$. From $(b)$ and the
fact that $\Psi|_{\bdy\Omega} = -\|\bcdot\|^2$, it follows that
\[
  \varphi_{\xi}(\xi) = 0 \quad\text{and}
  \quad \varphi_{\xi}|_{\overline{\Omega}\setminus \{\xi\}} < 0.
\]
Thus $\varphi_{\xi}$ is a plurisuharmonic peak function at $\xi$.
\end{proof}
\smallskip

\subsection{$\boldsymbol{B}$-regular domains}\label{ssec:B-reg}
In this section, we present a brief discussion on the existence and
uniqueness of solutions to the Dirichlet problem for the complex Monge--Amp\`ere
equation. We will focus here on the Dirichlet problem
$\eqtag{\smoo(\overline{\Omega})}{\smoo(\bdy\Omega)}$ ($\Omega$ being a domain in
$\C^n, n \geq 2$). It suffices for the discussion to be centered on the Dirichlet problem
$\eqtag{\smoo(\overline{\Omega})}{\smoo^{1,1}(\bdy\Omega)}$, as suggested by
Meta-principle~\ref{meta:meta}, but existence and uniqueness
questions for the Dirichlet problem $\eqtag{\smoo(\overline{\Omega})}{\smoo(\bdy\Omega)}$
can be discussed with no additional effort. In this discussion,
we shall finally see the role of plurisubharmonic peak functions, which we have
mentioned in earlier sections.
\smallskip

In this regard, we discuss the notion of $B$-regular domains and state some
important properties of these domains that are relevant to this article.

\begin{definition}[Sibony, \cite{sibony:cdp87}]\label{defn:B-regular}
We say that a compact set $K\subset \C^n$ is \emph{$B$-regular} if for each function
$\phi \in \smoo(K; \R)$ there exists a sequence $\{u_\nu: \mathcal{N}_{\nu} \to \R\}_{\nu \geq 1}$, where each $\mathcal{N}_{\nu}$ is an open neighbourhood of $K$ and $u_{\nu}
\in \smoo(\mathcal{N}_{\nu}) \cap {\rm psh}(\mathcal{N}_{\nu}) $, such that $\phi$ is
the uniform limit of $\{u_{\nu}\}$ on $\bdy \Omega$. 
\end{definition}

The term ``$B$-regular'' also applies to a class of domains in $\Cn$ that is central to the
theory of complex Monge--Amp{\`e}re equations. A bounded domain $\Omega \varsubsetneq \Cn$ is
said to be \emph{$B$-regular} if it satisfies any of the equivalent conditions featured in
Result~\ref{r:B-reg_equiv-prop}. This term is applied to a family of domains (though they are 
non-compact) because for any bounded domain $\Omega$ that satisfies one of the conditions in
the following result, $\bdy\Omega$ is a $B$-regular set.
 
\begin{result}[paraphrasing of Sibony {\cite[Th{\'e}or{\`e}me~2.1]{sibony:cdp87}}, 
B{\l}ocki {\cite[Theorem~1.7]{blocki:cmaohd96}}]
\label{r:B-reg_equiv-prop}
Let $\Omega \varsubsetneq \Cn$ be a bounded domain. The following are equivalent:
\begin{itemize}
  \item[$(a)$] For each $\xi \in \bdy \Omega$, $\Omega$ admits a plurisubharmonic peak function
  at $\xi$.
  
  \item[$(b)$] $\Omega$ admits an exhaustion function $\psi \in \cont \cap \smoo^{\infty}(\Omega) \cap
  {\rm psh}(\Omega) $ with $\psi|_{\bdy \Omega}\equiv 0$ such that
  $$
    dd^c \psi \geq \omega_n,
  $$
  where $\omega_n$ is the standard K{\"a}hler form on $\C^n$.
  \item[$(c)$] For every function $\phi \in \smoo(\bdy\Omega; \R)$, there exists $v \in \cont \cap
  {\rm psh} (\Omega)$ such that $v|_{\bdy \Omega} = \phi$.
\end{itemize}
\end{result}

\begin{remark} Some remarks on Result~\ref{r:B-reg_equiv-prop} are in order. It follows from 
\cite[Th{\'e}or{\`e}me~2.1]{sibony:cdp87} that $B$-regularity of $\bdy\Omega$ is equivalent to each of
the conditions stated in Result~\ref{r:B-reg_equiv-prop} under the assumption that $\bdy \Omega$ is
$\smoo^1$-smooth.
The equivalence of the three conditions stated in Result~\ref{r:B-reg_equiv-prop} on
{\em general} bounded domains was established by B{\l}ocki; see
\cite[Theorem~1.7]{blocki:cmaohd96}. We attribute Result~\ref{r:B-reg_equiv-prop}
to Sibony as well as to B{\l}ocki because, in addition to the above connection with Sibony's work,
B{\l}ocki himself attributes \cite[Theorem~1.7]{blocki:cmaohd96} to Sibony.
\end{remark}

We now state an important result result due to B\l{}ocki \cite{blocki:cmaohd96}, which
guarantees the existence and uniqueness of solutions to the Dirichlet problem
$\eqtag{\smoo(\overline{\Omega})}{\smoo(\bdy\Omega)}$
when $\Omega \varsubsetneq \C^n$ is a $B$-regular domain. In this result, the family
$\widehat{\mathscr{B}}(\phi, f)$ is the Perron--Bremermann family on $\Omega$ that was
introduced in Section~\ref{ssec:discussion}.

\begin{result}[paraphrasing {\cite[Theorem~4.1]{blocki:cmaohd96}}] \label{r:B-reg_CMA-soln}
Let $\Omega \varsubsetneq \Cn$ be a $B$-regular domain. Let $\phi \in \smoo(\bdy \Omega; \R)$ and
$f \in \smoo(\overline{\Omega})$ with $ f \geq 0$. Then, there exists a unique solution
$u \in \smoo(\overline{\Omega}) \cap {\rm psh}(\Omega)$ to the Dirichlet problem
$\eqtag{\smoo(\overline{\Omega})}{\smoo(\bdy\Omega)}$,
where this solution is obtained as follows:
$$
  u(z) = \sup \{ v(z): v \in \widehat{\mathscr{B}} (\phi, f) \}.
$$
\end{result}
\smallskip

\section{Good plurisubharmonic peak functions}\label{sec:good_psh_peak}
This section focuses on the construction of the (families of) plurisubharmonic functions discussed
in Sections~\ref{sec:intro} and~\ref{ssec:discussion} for the domains featured in
Section~\ref{ssec:fin_type}. A significant part of this construction relies on a class of 
functions constructed by Forn{\ae}ss and his colleagues, whose results we supplement by working out
the estimates that we need.
\smallskip

In studying domains with real-analytic boundaries, we shall need the following result.

\begin{result}[Diederich--Forn{\ae}ss, special case of {\cite[Theorem~4]{diederichFornaess:pdrab78}}]
\label{r:no_germs}
Let $\Omega$ be a bounded domain in $\Cn$, $n\geq 2$, with real-analytic boundary. Then $\bdy\Omega$
does not contain any germs of complex-analytic subvarieties of positive dimension.
\end{result}

We begin by paraphrasing two of the results alluded to above.

\begin{result}[paraphrasing {\cite[Theorem~2 and Lemma~6]{diederichFornaess:phmpdrab79}} by
Diederich--Forn{\ae}ss]\label{r:real-ana}
Let $\Omega$ be a bounded pseudoconvex domain in $\Cn$, $n\geq 2$, with real-analytic boundary. Then,
for each point $\xi\in \bdy\Omega$, there exists a neighbourhood $V_{\xi}$ of $\xi$ and a real-analytic
function $\rho_{\xi}: V_{\xi}\times (\bdy\Omega\cap V_{\xi})\to \R$ such that:
\begin{itemize}
  \item $\rho_{\xi}(\zt,\zt)=0$ for every $\zt\in \bdy\Omega\cap V_{\xi}$;
  \item $d\rho_{\xi}(\bcdot, \zt)$ is non-vanishing on $V_{\xi}$ for every
  $\zt\in \bdy\Omega\cap V_{\xi}$;
  \item For each $\zt\in \bdy\Omega\cap V_{\xi}$, $\rho_{\xi}(z,\zt)<0$ for every
  $z\in (V_{\xi}\cap \overline{\Omega})\setminus \{\zt\}$.
\end{itemize}
Furthermore, for each $\xi\in \bdy\Omega$, there exist neighbourhoods $V'_{\xi}$ and $V''_{\xi}$ of $\xi$
such that $V'_{\xi}\Subset V''_{\xi}\Subset V_{\xi}$, a number $N=N(\xi)\in [2,+\infty)$,
constants $\wht{K}_{\xi} > K_{\xi} > 1$, and, for each $\zt\in \bdy\Omega\cap V'_{\xi}$, 
a function
\[
 \varphi_{\xi,\zt} \in \smoo^2(V''_{\xi})\cap {\sf psh}(V''_{\xi}) 
\]
that is strongly plurisubharmonic on
$V''_{\xi}\cap \rho_{\xi}(\bcdot, \zt)^{-1}((-\infty,0))$ such that  
\begin{enumerate}[leftmargin=25pt]
  \item[$(a)$] $-K_{\xi}|\rho_{\xi}(z,\zt)|^{1/2}\leq \varphi_{\xi,\zt}(z)\leq
  -K_{\xi}^{-1}|\rho_{\xi}(z,\zt)|^{1/2}$ for every $z\in
  V''_{\xi}\cap \rho_{\xi}(\bcdot, \zt)^{-1}((-\infty,0))$.
  \item[$(b)$] $-\wht{K}_{\xi}\|z-\zt\|^{1/2}\leq \varphi_{\xi,\zt}(z)\leq
  -\wht{K}_{\xi}^{-1}\|z-\zt\|^{N/2}$ for every $z\in
  V''_{\xi}\cap \overline{\Omega}$.
\end{enumerate}
\end{result}

\begin{remark}\label{rem:real-ana}
The above result is an almost literal paraphrasing of \cite[Theorem~2]{diederichFornaess:phmpdrab79}
and \cite[Lemma~6]{diederichFornaess:phmpdrab79} taking $\eta=1/2$ in
\cite[Lemma~6]{diederichFornaess:phmpdrab79}. In contrast with the above result, the statement of
\cite[Theorem~2]{diederichFornaess:phmpdrab79} requires the assumption that $\bdy\Omega$ contains
no germs of complex-analytic subvarieties of positive dimension. However, in view of Result~\ref{r:no_germs}, the latter assumption is redundant. As for the non-trivial half of $(b)$:
this follows from $(a)$, the {\L}ojasiewicz Inequality applied to $\rho_{\xi}$, and the fact that
$\rho_{\xi}^{-1}\{0\}\cap ((V_{\xi}\cap\overline{\Omega})\times (\bdy\Omega\cap V_{\xi}))
=\{(\zt,\zt): \zt\in \bdy\Omega\cap V_{\xi}\}$\,---\,as explained
in \cite[pp.~587-588]{diederichFornaess:phmpdrab79}.
\end{remark}

\begin{result}[paraphrasing {\cite[Theorem~2.2]{diederichFornaess:lcdft:hsf03}
by Diederich--Forn{\ae}ss}]\label{r:lincvx}
Let $\Omega$ be a bounded lineally convex domain in $\Cn$, $n\geq 2$, with $\smoo^\infty$-smooth
boundary of finite type. Fix a defining function $r: W\to \R$ for $\bdy\Omega$, where $W$ is a
neighbourhood of $\bdy\Omega$. Also fix $\eta_0 > 0$ such that the domain
$W_0:=\{z\in W: |r(z)|<\eta_0\}\Subset W$ and such that $r^{-1}\{\eta\}$ is a $\smoo^\infty$-smooth
submanifold of $\Cn$ that encloses a lineally convex domain of finite type whenever
$-\eta_0\leq \eta\leq \eta_0$. Then, for each point $\xi\in \bdy\Omega$, there exists a
neighbourhood $V_{\xi}$ of $\xi$, $V_{\xi}\Subset W_0$, constants $\wht{c}_{\xi} > 0$
and $d_{\xi}\in (0,1)$, an integer $m_{\xi} \in 2\Z_+$, a smooth function
$\dff_{\xi}: \Cn\times (\bdy\Omega\cap V_{\xi})\to \C$, and
a smooth function $h_{\xi}: \B^n(0,d_{\xi})\times (\bdy\Omega\cap V_{\xi})\to (0, +\infty)$ such
that:
\begin{itemize}
  \item $\dff_{\xi}(\zt,\zt) = 0$ for every $\zt\in \bdy\Omega\cap V_{\xi}$;
  \item $\dff_{\xi}(\bcdot,\zt)\in \C[z_1,\dots, z_n]$ for every $\zt\in \bdy\Omega\cap V_{\xi}$;
  \item $\deg\big(\dff_{\xi}(\bcdot,\zt)\big)\leq m_{\xi}$ for every $\zt\in \bdy\Omega\cap V_{\xi}$;
  \item There exists a constant $c_{\xi}>0$ such that $h_{\xi}(z)>c_{\xi}$
  on ${\sf dom}(h_{\xi})$.
\end{itemize}
The integer $m_{\xi}$ has the property that the D'Angelo $1$-type
$\tau_{1}(\zt)\leq m_{\xi}$ for every $\zt\in \bdy\Omega\cap V_{\xi}$. 
Furthermore, for each $\xi\in \bdy\Omega$, there exist a neighbourhood $U_{\xi}$ of $\xi$,
$U_{\xi}\Subset V_{\xi}$, and a constant $\wt{c}_{\xi}>0$ such that for each
$\zt\in \bdy\Omega\cap U_{\xi}$ we have:
\begin{equation}\label{eqn:lincvx_neg}
  \re\big(\dff_{\xi}(z,\zt)\big) \leq
  r(z)h_{\xi}(z-\zt,\zt) - \wht{c}_{\xi}\wt{c}_{\xi}\|
  {\rm proj}_{H_{\zt}(\bdy\Omega)}(z-\zt)\|^{m_{\xi}}
  \quad \forall z\in \B^n(\zt,d_{\xi}),
\end{equation}
where $H_{\zt}(\bdy\Omega) := T_{\zt}(\bdy\Omega)\cap iT_{\zt}(\bdy\Omega)$ and
${\rm proj}_{H_{\zt}(\bdy\Omega)}$ denotes the orthogonal projection (with respect to
the standard Hermitian inner product) onto $H_{\zt}(\bdy\Omega)$.
\end{result}

\begin{remark}
The above result, \emph{but for the second term on the right-hand side 
of \eqref{eqn:lincvx_neg}}, is
just \cite[Theorem~2.2]{diederichFornaess:lcdft:hsf03} paraphrased to encode the following:
\begin{enumerate}[leftmargin=25pt]
  \item Owing to the properties of $\Omega$\,---\,in contrast with
  \cite[Theorem~2.2]{diederichFornaess:lcdft:hsf03} wherein smoothness and lineal convexity of
  the hypersurface $\bdy\Omega$ is assumed only in a neighbourhood of a boundary point $\xi$
  (assumed to be $0\in \Cn$ in the latter theorem)\,---\,the region $W$ in the above result (which
  has the same role as the neighbourhood $W$ introduced in
  \cite[Section~2]{diederichFornaess:lcdft:hsf03}) can be taken to be a tubular neighbourhood of
  $\bdy\Omega$.
  \item Instead of stating the inequality \eqref{eqn:lincvx_neg} for points in 
  $2$-dimensional slices of $\Omega$, which are denoted by $A_{\zt,t}$ in the preamble to
  \cite[Theorem~2.2]{diederichFornaess:lcdft:hsf03}, we pick a point $z\in V_{\xi}$ ($V_{\xi}$ as in
  Result~\ref{r:lincvx}) and determine the slice $A_{\zt,t}$ containing $\zt$
  and the chosen $z$;
  deduce for points in this slice the main inequality given by
  \cite[Theorem~2.2]{diederichFornaess:lcdft:hsf03};  
  and re-express this inequality in terms of $z$ (also see \eqref{eqn:z} below).
  It is this procedure that yields
  the quantity $\|{\rm proj}_{H_{\zt}(\bdy\Omega)}(z-\zt)\|$ in the above result, which\,---\,as can
  be checked very easily\,---\,equals the quantity $|w_2|$ appearing in 
  \cite[Theorem~2.2]{diederichFornaess:lcdft:hsf03}.
  \item In this paper, we have no need to consider every value of the parameter $\eps$ appearing in
  \cite[Theorem~2.2]{diederichFornaess:lcdft:hsf03}; we only need to pick and \textbf{fix} an
  admissible $\eps>0$. Therefore, the term $\wht{c}\,\eps$ in the main inequality of
  Diederich--Forn{\ae}ss is denoted here as $\wht{c}_{\xi}$.
\end{enumerate}
Let us now explain the constant $\wt{c}_{\xi}$ in \eqref{eqn:lincvx_neg}, which helps in
replacing a rather involved expression in the inequality $(2.6)$ in 
\cite[Theorem~2.2]{diederichFornaess:lcdft:hsf03} by a simple term.
To this end, fix a neighbourhood $V''_{\xi}$ of $\xi$ such that
$U_{\xi}\Subset V''_{\xi}\Subset V_{\xi}$.
Now, fix $\zt\in \bdy\Omega\cap V''_{\xi}$, pick a point $z\in V_{\xi}$, and note that
\begin{align}
  z &= \zt + \langle z-\zt, -i\nrml_{\zt}\rangle(-i\nrml_{\zt}) 
  + {\rm proj}_{H_{\zt}(\bdy\Omega)}(z-\zt) \label{eqn:z} \\
  &=: \zt + \lambda_{z}(-i\nrml_{\zt}) + \|{\rm proj}_{H_{\zt}(\bdy\Omega)}(z-\zt)\|\Theta_{z}, \notag
\end{align}
where (following the choices in \cite[Section~2]{diederichFornaess:lcdft:hsf03})
$\nrml_{\zt}$ is the unit outward normal vector to $\bdy\Omega$ at $\zt$,  
$\Theta_{z}$ is a unit vector in $H_{\zt}(\bdy\Omega)$, and $\lambda_{z}\in \C$.
For each $j: 2\leq j\leq m_{\xi}$, consider the following polynomials in the indeterminates
$\Theta\in \Cn$, $\lambda\in \C$, and $\rho, \tau\in \R$:
\begin{align*}
  P_j(\Theta, \lambda, \rho, \tau) &:= \sum_{|\alpha|+|\beta|=j}\frac{1}{\alpha!\beta!}
  \pd{r}{\partial{z}^\alpha \partial{\zbar}^\beta}{j}(\zt)
  (-i\lambda\nrml_{\zt}+\rho\Theta)^\alpha
  (i\overline{\lambda\nrml}_{\zt}+\tau\overline{\Theta})^\beta, \\
  P_j(\Theta, \lambda, \rho) &:= P_j(\Theta, \lambda, \rho, \tau)\Big|_{\tau=\rho}\,,
\end{align*}
where $r$ and $m_{\xi}$ are as described in Result~\ref{r:lincvx}.
Let $\mathfrak{B}_{\xi}$ denote the unit spherical sub-bundle of the vector bundle
$H(\bdy\Omega)|_{\bdy\Omega\cap V''_{\xi}}$. Now, rewrite each 
$P_{j}(\Theta, \lambda, \rho)$ in the following form
\[
  P_j(\Theta, \lambda, \rho) = 
  \sum_{|\mu|+|\nu|=j}C^{j}_{\mu,\nu}(\Theta, \zt)(\rho, \lambda)^\mu
  (\tau, \overline{\lambda})^\nu\Big|_{\tau=\rho}\,, 
\]
where $\mu, \nu\in \N^2$, $(\rho, \lambda)^{\mu} := \rho^{\mu_1}\lambda^{\mu_2}$, and
$(\tau, \overline{\lambda})^\nu$ is defined analogously. Now consider the continuous function
\[
 F_{\xi}: \mathfrak{B}_{\xi}\ni \Theta\longmapsto 
 \sum_{j=2}^{m_{\xi}}\,\sum_{|\mu|+|\nu|=j}|C^{j}_{\mu,\nu}(\Theta, \pi(\Theta))|,
\]
where $\pi$ denotes the canonical projection of $\mathfrak{B}_{\xi}$ onto $\bdy\Omega\cap V''_{\xi}$.
Owing to the connection between $r$ and each of the $C^{j}_{\mu,\nu}$-s explained above, and the
connection between $m_{\xi}$ with the D'Angelo $1$-type of points in $\bdy\Omega\cap V_{\xi}$, a 
basic calculation implies that $F_{\xi}$ is non-vanishing. Thus, from the continuity of $F_{\xi}$ on
$\mathfrak{B}_{\xi}$ and the fact that $U_{\xi}\Subset V''_{\xi}$, it follows
that
\[
  \wt{c}_{\xi} := \inf\{F_{\xi}(\Theta): \Theta\in H(\bdy\Omega)|_{\bdy\Omega\cap U_{\xi}}\} > 0.
\]
Thus, appealing to
\begin{itemize}
    \item the observation~$(2)$ and the identity \eqref{eqn:z};
    \item the relationship between each of the quantities
    $\sum_{|\mu|+|\nu|=j}|C^{j}_{\mu,\nu}(\Theta, \pi(\Theta))|$ and the quantities
    $\|P^j_{\zt,t}\|$ occurring in the inequality $(2.6)$ in
    \cite[Theorem~2.2]{diederichFornaess:lcdft:hsf03}, which are explained in
    \cite[Remark~2.3]{diederichFornaess:lcdft:hsf03};
\end{itemize}
and from the fact that by taking $d_{\xi}\in (0,1)$ sufficiently small, 
\[
  \|{\rm proj}_{H_{\zt}(\bdy\Omega)}(z-\zt)\|^j\geq 
  \|{\rm proj}_{H_{\zt}(\bdy\Omega)}(z-\zt)\|^{m_{\xi}}
  \quad \forall z\in \B^{n}(\zt,d_{\xi}) \text{ and } \forall j: 2\leq j\leq m_{\xi};
\]
it follows that the right-hand side of \eqref{eqn:lincvx_neg} dominates the
right-hand side of the inequality $(2.6)$ in \cite[Theorem~2.2]{diederichFornaess:lcdft:hsf03}.
This completes the explanation for the simplified inequality \eqref{eqn:lincvx_neg} above.
\end{remark}

Lemma~\ref{l:real-ana_aux} below (resp., Lemma~\ref{l:lincvx_aux}) gives us an auxiliary family
of plurisubharmonic peak functions for bounded pseudoconvex domains with real-analytic boundaries
(resp., bounded lineally convex domains with $\smoo^\infty$-smooth boundaries of finite type)
with estimates that are slightly
less uniform than those mentioned in Sections~\ref{sec:intro}
and~\ref{ssec:discussion}. In both cases, these auxiliary families will eventually provide us with
the peak functions alluded to at the top of this section.%

\begin{lemma}\label{l:real-ana_aux}
Let $\Omega$ be a bounded pseudoconvex domain in $\Cn$, $n\geq 2$, with real-analytic boundary.
Given a point $\xi\in \bdy\Omega$, let $V'_{\xi}$, $V''_{\xi}$, $\varphi_{\xi,\zt}\in 
\smoo^2(V''_{\xi})\cap {\sf psh}(V''_{\xi})$ (for each $\zt\in \bdy\Omega\cap V'_{\xi}$),
$\wht{K}_{\xi}>0$, and $N=N(\xi)\in [2,+\infty)$ be as described by
Result~\ref{r:real-ana}. Then, there exists a constant $\wt{K}_{\xi} > \wht{K}_{\xi}$ and, for each
$\zt\in \bdy\Omega\cap V'_{\xi}$, there exists a function
$\wt{\varphi}_{\xi,\zt}\in \smoo(\overline{\Omega})\cap {\sf psh}(\Omega)$ such that
\[
  -\wt{K}_{\xi}\|z-\zt\|^{1/2}\leq \wt{\varphi}_{\xi,\zt}(z)\leq
  -\|z-\zt\|^{N(\xi)/2}
\]
for all $z\in \overline{\Omega}$.    
\end{lemma}
\begin{proof}
Fix a domain $G_{\xi}\varsubsetneq \Cn$ such that $V'_{\xi}\Subset G_{\xi}\Subset V''_{\xi}$.
In this proof, $\zt$ will be understood to belong to $\bdy{\Omega}\cap V'_{\xi}$. Also, any
inequality presented will clearly be true for every
$\zt\in \bdy{\Omega}\cap V'_{\xi}$. So, for brevity, we will not specify explicitly the
$\zt$-s involved, except in the last estimate in our proof. Similarly, we will write $N(\xi)$
simply as $N$. Now, Item~$(b)$ of Result~\ref{r:real-ana}
implies that
\begin{align*}
  |\varphi_{\xi,\zt}(z)|\geq \wht{K}^{-1}_{\xi}\|z-\zt\|^{N/2}
  &\geq \wht{K}^{-1}_{\xi}\big({\rm dist}(\zt, \bdy{G_{\xi}}\cap \overline{\Omega})\big)^{N/2} \\
  &\geq \wht{K}^{-1}_{\xi}\big({\rm dist}(\bdy{\Omega}\cap V'_{\xi}, \bdy{G_{\xi}}\cap
  \overline{\Omega})\big)^{N/2} =: \Delta_{\xi} > 0
\end{align*}
for all $z\in \bdy{G_{\xi}}\cap \overline{\Omega}$. Write 
  $\alpha_{\xi,\zt} := \sup\nolimits_{z\in \bdy{G_{\xi}}\cap \overline{\Omega}}\varphi_{\xi,\zt}(z)$.
Then, by the above estimate, we have
\begin{equation}\label{eqn:alpha_size}
  |\alpha_{\xi,\zt}| \geq \Delta_{\xi}.    
\end{equation}
Now, define $\wht{\varphi}_{\xi,\zt}: \overline{\Omega}\to (-\infty,0]$ as follows:
\[
  \wht{\varphi}_{\xi,\zt}(z) :=
  \begin{cases}
    \max\{\varphi_{\xi,\zt}(z), \alpha_{\xi,\zt}\}, &\text{if $z\in G_{\xi}\cap \overline{\Omega}$}, \\
    \alpha_{\xi,\zt}, &\text{if $z\in \overline{\Omega}\setminus G_{\xi}$}.
  \end{cases}                                    \
\]
It is easy to see that $\wht{\varphi}_{\xi,\zt}\in \smoo(\overline{\Omega})$. It follows,
therefore (see \cite[Corollary~2.9.15]{klimek:pp91}, for instance) that 
$\wht{\varphi}_{\xi,\zt}|_{\Omega}\in {\sf psh}(\Omega)$.
\smallskip

From Item~$(b)$ of Result~\ref{r:real-ana}, once more, we have
\begin{equation}\label{eqn:low-bound_near}
  -\wht{K}_{\xi}\|z-\xi\|^{1/2}\leq \varphi_{\xi,\zt}(z)\leq \wht{\varphi}_{\xi,\zt}(z)
  \quad \forall z\in G_{\xi}\cap \overline{\Omega}. 
\end{equation}
Note that whenever $\|z-\zt\|\leq (\Delta_{\xi}/\wht{K}_{\xi})^2$, we have
\[
  -\Delta_{\xi} \leq -\wht{K}_{\xi}\|z-\zt\|^{1/2}.
\]
Thus, in view of \eqref{eqn:alpha_size} and Result~\ref{r:real-ana}, and as $\alpha_{\xi,\zt}<0$,
we conclude:
\[
  \alpha_{\xi,\zt}\leq -\Delta_{\xi} \leq -\wht{K}_{\xi}\|z-\zt\|^{1/2}
  \leq \varphi_{\xi,\zt}(\zt) \quad \forall z\in 
  \B^n(\zt, (\Delta_{\xi}/\wht{K}_{\xi})^2)\cap V''_{\xi}\cap \overline{\Omega}. 
\]
It follows from this, the definition of $\wht{\varphi}_{\xi,zt}$, and Item~$(b)$ of Result~\ref{r:real-ana} that 
\begin{equation}\label{eqn:up-bound_near}
  \wht{\varphi}_{\xi,\zt}(z)\leq -\wht{K}_{\xi}^{-1}\|z-\zt\|^{N/2}
  \quad \forall z\in \B^n(\zt, (\Delta_{\xi}/\wht{K}_{\xi})^2)\cap V''_{\xi}\cap \overline{\Omega}.
\end{equation}
Since the estimates \eqref{eqn:low-bound_near} and \eqref{eqn:up-bound_near} hold
for every $\zt\in \bdy{\Omega}\cap V'_{\xi}$ but the diameters of the sets on which they hold
have a lower bound that is independent of $\zt$, it is elementary to see that there exists
a constant $\overline{K}_{\xi}\gg \wht{K}_{\xi}$ such that
\begin{align*}
  -\wht{K}_{\xi}\|z-\zt\|^{1/2}\leq \wht{\varphi}_{\xi,\zt}(z)\leq
  -\overline{K}_{\xi}^{\,-1}\|z-\zt\|^{N/2} \quad
  &\forall z\in \overline{\Omega}, \ \text{and} \\
  &\forall \zt\in \bdy{\Omega}\cap V'_{\xi}.
\end{align*}
If we define $\wt{\varphi}_{\xi,\zt} := \overline{K}_{\xi}\,\wht{\varphi}_{\xi,\zt}$ and 
$\wt{K}_{\xi} := \overline{K}_{\xi}\,\wht{K}_{\xi}$, the result follows.
\end{proof}

\begin{lemma}\label{l:lincvx_aux}
Let $\Omega$ be a bounded lineally convex domain in $\Cn$, $n\geq 2$, with $\smoo^\infty$-smooth
boundary of finite type. Let $M\in \Z_+$ be such that the D'Angelo $1$-type 
$\tau_1(p)\leq M$ for all $p\in \bdy\Omega$. Fix a number $\eta\in (0,1)$.
Given a point $\xi\in \bdy\Omega$, let $d_{\xi} >0$, $V_{\xi}$, $U_{\xi}$, $\dff_{\xi}$,
$h_{\xi}\in \smoo^\infty(\B^n(0,d_{\xi})\times (\bdy\Omega\cap V_{\xi}))$, and the
constants $\wht{c}_{\xi}, \wt{c}_{\xi}>0$
be as described by Result~\ref{r:lincvx}. Then, there exists a constant $\wt{K}_{\xi}>0$ and a 
neighbourhood $V'_{\xi}$ of $\xi$, $V'_{\xi}\Subset U_{\xi}$, such that for each
$\zt\in \bdy\Omega\cap V'_{\xi}$, there exists a function
$\wt{\varphi}_{\xi,\zt}\in \smoo(\overline{\Omega})\cap {\sf psh}(\Omega)$\,---\,both $\wt{K}_{\xi}$ and
$\wt{\varphi}_{\xi,\zt}$ depending on $\eta$\,---\,such that, 
\[
  -\wt{K}_{\xi}\|z-\zt\|^\eta\leq \wt{\varphi}_{\xi,\zt}(z)\leq
  -\|z-\zt\|^{M\eta}
\]
for all $z\in \overline{\Omega}$.      
\end{lemma}

\begin{remark}
We could have stated Lemma~\ref{l:lincvx_aux} with the parameter $\eta=1/2$ as in the statement of
Lemma~\ref{l:real-ana_aux} (as Remark~\ref{rem:real-ana} points out). Readers will see
that considering all $\eta\in (0,1)$ in the above lemma does not result in a stronger conclusion
in Theorem~\ref{th:lincvx_H-est}. However, in our opinion, considering all $\eta\in (0,1)$ better
motivates the need for the inequality \eqref{eqn:dff_ineq} in the proof below than the bland
inequality that results if we take $\eta=1/2$ in $(*)$.
\end{remark}

\begin{proof}[The proof of Lemma~\ref{l:lincvx_aux}]
Fix $\xi\in \bdy\Omega$. We see from the construction of $\dff_{\xi}$ in the proof of
\cite[Theorem~2.2]{diederichFornaess:lcdft:hsf03} that
\begin{itemize}
 \item if $\bdy\Omega\cap U_{\xi}\ni \zt\longmapsto \boldsymbol{{\sf U}}_{\zt}$
  is the continuous $U(n)$-valued map occurring in the above-mentioned proof such that 
  $\boldsymbol{{\sf U}}_{\zt}$ maps $\nrml_{\zt}$ to the vector $(-i,0,\dots, 0)$, and
  \item if we denote $\big(\boldsymbol{{\sf U}}_{\zt}(\bcdot-\zt)\big)^{-1}$ by 
  $\boldsymbol{{\sf U}}^{\zt}$,
\end{itemize}
then there exists a universal constant $\kappa\neq 0$ such that
\begin{equation}\label{eqn:h_o_t}
  \dff_{\xi}(\boldsymbol{{\sf U}}^{\zt}(Z_1,\dots,Z_n), \zt)) = \kappa Z_1
  + \text{higher order terms} 
  \quad \forall \zt\in \bdy\Omega\cap U_{\xi}.
\end{equation}
Let us fix $\eta\in (0,1)$. Next, fix $b>0$ such that
\begin{itemize}
  \item[$(*)$] $\eta (\pi - \arctan(1/b)) < \pi/2$. 
\end{itemize}
Now, owing to \eqref{eqn:h_o_t}, there exists a 
constant $\sigma_{\xi}\in (0,d_{\xi})$ such that for every
$\zt\in \bdy\Omega\cap U_{\xi}$:
\begin{equation}\label{eqn:adjust}
  -10^{-1}|\kappa\langle z-\zt, -i\nrml_{\zt}\rangle|^{M}
  + \big(|\re(\dff_{\xi}(z,\zt))| + |\im(\dff_{\xi}(z,\zt))|\big) \geq 0
  \quad \forall z\in \B^n(\zt, \sigma_{\xi}).
\end{equation}
From \eqref{eqn:lincvx_neg} and \eqref{eqn:adjust}, we deduce:
\begin{align}
  \re\big(\dff_{\xi}(z,\zt)\big) &\leq
  - \wht{c}_{\xi}\wt{c}_{\xi}\|
  {\rm proj}_{H_{\zt}(\bdy\Omega)}(z-\zt)\|^{M} - 10^{-1}b|\kappa\langle z-\zt, -i\nrml_{\zt}\rangle|^M
  \notag \\
  &\qquad + b\big(|\re(\dff_{\xi}(z,\zt))| + |\im(\dff_{\xi}(z,\zt))|\big)
   \; \; \forall z\in \B^n(\zt,\sigma_{\xi})\cap \overline{\Omega}, \notag \\
  \Rightarrow \ (1+b)\re\big(\dff_{\xi}(z,\zt)\big) &\leq
  - \wht{c}_{\xi}\wt{c}_{\xi}\|
  {\rm proj}_{H_{\zt}(\bdy\Omega)}(z-\zt)\|^{M} - 10^{-1}b|\kappa\langle z-\zt, -i\nrml_{\zt}\rangle|^M
  \notag \\
  &\qquad + b|\im(\dff_{\xi}(z,\zt))|
   \; \; \forall z\in \B^n(\zt,\sigma_{\xi})\cap \overline{\Omega} \label{eqn:dff_ineq}
\end{align}
for every $\zt\in \bdy\Omega\cap U_{\xi}$. The first inequality relies on the fact
that $0<\sigma_{\xi}< d_{\xi} <1$ and $M\geq m_{\xi}$. Both inequalities also rely on the fact
that as $r$\,---\,appearing in
\eqref{eqn:lincvx_neg}\,---\,is a defining function, $r\leq 0$ on $\overline{\Omega}$ and, therefore,
$\re(\dff_{\xi}(\bcdot,\zt))\leq 0$ on $\B^n(\zt,\sigma_{\xi})\cap \overline{\Omega}$.
\smallskip

In what follows, $(\bcdot)^{\eta}$ will denote the principal holomorphic branch of the
$\eta^{{\rm th}}$ power: i.e., holomorphic on $\C\setminus (-\infty,0]$ and such that
$x^\eta>0$ whenever $x>0$. We now appeal to the following elementary
\medskip

\noindent{\textbf{Fact.} \emph{Let $b>0$ be a constant satisfying $(*)$. Let $A\geq 0$.
Then, for any $\beta\in (0, b]$,
there exists a constant $C>0$, which depends only on $\eta$ and $\beta$, such that
\[
  \re\big((x+iy)^\eta\big) \geq C A^{\eta}
\]
whenever $x\geq A-\beta |y|$.}}
\smallskip

\noindent{We now define the functions $\varphi_{\xi,\zt}: 
\B^n(\zt,\sigma_{\xi})\cap \overline{\Omega}\to \R$, $\zt\in \bdy\Omega\cap U_{\xi}$, by
\[
  \varphi_{\xi,\zt}(z) := -\re\big((-\dff_{\xi}(z,\zt))^\eta\big), 
  \quad z\in \B^n(\zt,\sigma_{\xi})\cap \overline{\Omega}.
\]
By \eqref{eqn:dff_ineq}, each $\varphi_{\xi,\zt}$ is well-defined and
$\varphi_{\xi,\zt}\in \smoo(\B^n(\zt,\sigma_{\xi})\cap \overline{\Omega})\cap
{\sf psh}(\B^n(\zt,\sigma_{\xi})\cap \Omega)$. Furthermore, from \eqref{eqn:dff_ineq} and the
above Fact (wherein we take $\beta = b/(1+b)$), it follows that
there exists a constant $C_{\xi}\in (0,1)$ such that
\begin{equation}\label{eqn:lincvx_up-bound_loc}
  \varphi_{\xi,\zt}(z) \leq -C_{\xi}\|z-\zt\|^{M\eta} 
  \quad \forall z\in \B^n(\zt,\sigma_{\xi})\cap \overline{\Omega},
\end{equation}
for every $\zt\in \bdy\Omega\cap U_{\xi}$.
Since, by construction, $\varphi_{\xi,\zt}$ is real-analytic on
$\B^n(\zt,\sigma_{\zt})\cap \Omega$, it follows from the uniform construction of 
the family $\{\dff_{\xi}(\bcdot, \zt): \zt\in \bdy\Omega\cap V_{\xi}\}$ and as $U_{\xi}\Subset
V_{\xi}$ that, decreasing the value of $C_{\xi}>0$, if needed, we also have
\begin{equation}\label{eqn:lincvx_lo-bound_loc}
  \varphi_{\xi,\zt}(z) \geq -C^{-1}_{\xi}\|z-\zt\|^{\eta} 
  \quad \forall z\in \B^n(\zt,\sigma_{\xi})\cap \overline{\Omega},
\end{equation}
for every $\zt\in \bdy\Omega\cap U_{\xi}$.}
\smallskip

Shrinking $U_{\xi}$ around $\xi$ if required, we may assume that
\[
  \wt{G}_{\xi} := \bigg(\bigcap_{\zt\in \bdy\Omega\cap U_{\xi}}\!\!\B^n(\zt,\sigma_{\xi})\bigg)^{\!\!\circ}
  \neq \emptyset.
\]
Fix a neighbourhood $V'_{\xi}$ of $\xi$ such that $V'_{\xi}\Subset U_{\xi}$ (where $U_{\xi}$ is
understood to have been shrunk, if required, as described above).
Clearly, ${\rm dist}(\bdy\Omega\cap V'_{\xi}, \bdy\wt{G}_{\xi}\cap \overline{\Omega}) > 0$.
Fix a domain $G_{\xi}\varsubsetneq \C^n$ such that $V'_{\xi}\Subset G_{\xi}\Subset \wt{G}_{\xi}$.
Define $\alpha_{\xi,\zt} := \sup\nolimits_{z\in \bdy{G_{\xi}}\cap \overline{\Omega}}
\varphi_{\xi,\zt}(z)$, and define $\wht{\varphi}_{\xi,\zt}: \overline{\Omega}\to (-\infty,0]$ as follows:
\[
  \wht{\varphi}_{\xi,\zt}(z) :=
  \begin{cases}
    \max\{\varphi_{\xi,\zt}(z), \alpha_{\xi,\zt}\}, &\text{if $z\in G_{\xi}\cap \overline{\Omega}$}, \\
    \alpha_{\xi,\zt}, &\text{if $z\in \overline{\Omega}\setminus G_{\xi}$},
  \end{cases}                                    \
\]
where $\zt\in \bdy\Omega\cap V'_{\xi}$. For the same reasons stated in the proof of
Lemma~\ref{l:real-ana_aux},
$\wht{\varphi}_{\zt,\xi}\in \smoo(\overline{\Omega})\cap {\sf psh}(\Omega)$.%
\smallskip

At this stage, we have the following:
\begin{itemize}
  \item By the construction of $\wt{G}_{\xi}$, $\varphi_{\xi,\zt}|_{\wt{G}_{\xi}\cap \Omega} \in
  {\sf psh}(\wt{G}_{\xi}\cap \Omega)$ for all relevant $\zt$.
  \item Owing to \eqref{eqn:lincvx_up-bound_loc} and \eqref{eqn:lincvx_lo-bound_loc},
  each $\varphi_{\xi,\zt}|_{\wt{G}_{\xi}\cap \overline{\Omega}}$ satisfies estimates
  analogous to those in Item~$(b)$ of the statement of Result~\ref{r:real-ana}.
  \item ${\rm dist}(\bdy\Omega\cap V'_{\xi}, \bdy\wt{G}_{\xi}\cap \overline{\Omega})$ is a
  positive quantity.
\end{itemize}
So, at this stage, the same argument as for the proof of
Lemma~\eqref{l:real-ana_aux}\,---\,with $(i)$~the
constant $C^{-1}_{\xi}$ in place of $\wht{K}_{\xi}$, $(ii)$~the domain
$\wt{G}_{\xi}$ in place of $V''_{\xi}$, and $(iii)$~the estimates \eqref{eqn:lincvx_up-bound_loc}
and \eqref{eqn:lincvx_lo-bound_loc} in place of Item~$(b)$ of Result~\ref{r:real-ana}\,---\,yields
plurisubharmonic functions $\wt{\varphi}_{\xi,\zt}$, which are suitable normalizations
of $\wht{\varphi}_{\xi,\zt}$, that satisfy the estimates claimed (for each $\zt\in
\bdy\Omega\cap V'_{\xi}$).
\end{proof}

The following is a general proposition that, when paired with a lemma like Lemma~\ref{l:real-ana_aux}
or Lemma~\ref{l:lincvx_aux}, provides\,---\,for the domain $\Omega$ featured therein\,---\,a family
of plurisubharmonic peak functions on $\Omega$, having ``good'' estimates of the form mentioned
in Section~\ref{ssec:fin_type}. Specifically, this proposition, together with
Lemma~\ref{l:real-ana_aux} (resp., Lemma~\ref{l:lincvx_aux}) and Theorem~\ref{th:abstract}, will
be decisive in proving Theorem~\ref{th:real-ana_H-reg} (resp., Theorem~\ref{th:lincvx_H-est}).

\begin{proposition}\label{prpn:good_psh}
Let $\Omega$ be a bounded domain in $\Cn$, $n\geq 2$, with the property that there exists a 
constant $\eta\in (0,1]$ and, for each point
$\xi\in \bdy\Omega$, there exist:
\begin{itemize}
  \item constants $\wt{K}_{\xi}>0$ and $N(\xi)>1$;
  \item a neighbourhood $V'_{\xi}$ of $\xi$; and
  \item for each $\zt\in \bdy\Omega\cap V'_{\xi}$, there exists a function
  $\wt{\varphi}_{\xi,\zt}: \overline{\Omega}\to (-\infty,0]$, 
  $\wt{\varphi}_{\xi,\zt}\in \smoo(\overline{\Omega})\cap {\sf psh}(\Omega)$,
such that
\begin{equation}\label{eqn:good-est_loc}
  -\wt{K}_{\xi}\|z-\zt\|^{\eta}\leq \wt{\varphi}_{\xi,\zt} (z) \leq -\|z-\zt\|^{N(\xi)}
  \quad \forall z\in \overline{\Omega},
\end{equation}
for every $\zt\in \bdy\Omega\cap V'_{\xi}$.
\end{itemize}
Then, there exist constants $K>0$ and 
$N>1$ and, for each $\xi\in \bdy\Omega$, there exists a function
$\varphi_{\xi}: \overline{\Omega}\to (-\infty,0]$, $\varphi_{\xi}\in \smoo(\overline{\Omega})\cap
{\sf psh}(\Omega)$, such that
\begin{equation} \label{eqn:good-est_global}
  -K\|z-\xi\|^{\eta}\leq \varphi_{\xi}(z)\leq -\|z-\xi\|^N \quad
  \forall z\in \overline{\Omega}, 
\end{equation}
for every $\xi\in \bdy\Omega$. 
\end{proposition}
\begin{proof}
Our goal is to choose a {\bf single} candidate $\varphi_{\xi} \in \smoo(\overline{\Omega})\cap
{\sf psh}(\Omega)$ from the family $\{\wt{\varphi}_{\xi,\zt}: \zt\in \bdy\Omega\cap V'_{\xi}\}$,
for each $\xi \in \bdy \Omega$, and to find constants $K, N$\,---\,independent of
$\xi$\,---\,such that \eqref{eqn:good-est_global} holds. We have to consider two cases:
\medskip

\noindent{\textbf{Case 1.} ${\rm diam}(\overline{\Omega})\leq 1$.}
\smallskip

\noindent{In this case, consider the open cover $\{V'_{\xi}: \xi \in \bdy \Omega \}$
of $\bdy \Omega$, where $V'_{\xi}$-s
are as given in the hypothesis. Since $\Omega$ is bounded, there exists a finite subcover, say
$\{V'_{\xi(1)},\dots, V'_{\xi(m)}\}$, where $\xi(1),\dots, \xi(m) \in \bdy \Omega $,
such that $\bdy \Omega \subset \cup_{j=1}^m V'_{\xi(j)}$. Now, fix $\xi \in \bdy \Omega$, let
$$
  j^\xi:= \min\big\{ j\in \Z_+: 1\leq j\leq m \text{ and } \xi \in V'_{\xi(j)} \big\},
$$
and define 
$$
  \varphi_{\xi}: = \wt{\varphi}_{\xi(j^\xi),\,\xi} \in \smoo(\overline{\Omega})\cap
{\sf psh}(\Omega) .
$$
Note that $\varphi_{\xi}$ is well defined because $\xi \in \bdy \Omega \cap V'_{\xi(j^\xi)}$.}
\smallskip

Clearly, $\varphi_{\xi}: \overline{\Omega}\to (-\infty,0]$, and in view of
\eqref{eqn:good-est_loc},
\begin{equation}\label{eqn:phi-xi_est}
  - \wt{K}_{\xi(j^\xi)} \|z- \xi\|^{\eta} \leq  \varphi_{\xi}(z)=
  \wt{\varphi}_{\xi(j^\xi),\, \xi} (z) \leq - \|z- \xi\|^{N(\xi(j(^\xi))} \quad
  \forall z \in \overline{\Omega}.
\end{equation}
Define $K:= \max\{\wt{K}_{\xi(1)},\dots, \wt{K}_{\xi(m)}\}$ and \textbf{fix}
any $N\geq \max\{N(\xi(1)),\dots, N(\xi(m))\}$. As $j^\xi \in \{1, \cdots, m\}$, from
\eqref{eqn:phi-xi_est} and the fact that $\|z-\xi\|\leq 1$ for all $z\in \overline{\Omega}$,
we get
$$
  -K\|z-\xi\|^{\eta}\leq \varphi_{\xi}(z)\leq -\|z-\xi\|^N \quad
  \forall z\in \overline{\Omega}.
$$
As $\xi \in \bdy \Omega$ was chosen arbitrarily, the above establishes the result when
${\rm diam}(\overline{\Omega})\leq 1$.
\medskip

\noindent{\textbf{Case 2.} ${\rm diam}(\overline{\Omega})> 1$.}
\smallskip

\noindent{In this case, there exists a constant $\lambda>1$ such that if
${\sf Dil}_{\lambda}: \Cn\ni z\longmapsto \lambda^{-1}z$ denotes the dilation by a factor of
$\lambda^{-1}$, then $D := {\sf Dil}_{\lambda}(\Omega)$ is a bounded domain with
${\rm diam}(D)<1$. For each $\xi\in \bdy{D}$, note that $\lambda{\xi}\in \bdy{\Omega}$. For
each $\zt\in \bdy{D}\cap {\sf Dil}_{\lambda}(V'_{\lambda\xi})$, let us define
\begin{equation}\label{eqn:aux_varphi}
  \wt{\varPhi}_{\xi,\zt}(w) := \lambda^{-N(\lambda\xi)}\wt{\varphi}_{\lambda\xi,\lambda\zt}(\lambda{w})
  \quad \forall w\in \overline{D}.
\end{equation}
By hypothesis, we have
\begin{align*}
  -\big(\wt{K}_{\lambda\xi}\lambda^{\eta-N(\lambda\xi)}\big)\|w-\zt\|^\eta\,\leq
  \,\lambda^{-N(\lambda\xi)}\wt{\varphi}_{\lambda\xi,\lambda\zt}(\lambda{w})
  \,=\,\wt{\varPhi}_{\xi,\zt}(w)\,\leq\,-\|w-\zt\|^{N(\lambda\xi)}
\end{align*}
for all $w\in \overline{D}$ and $\xi\in \bdy{D}$, and for each
$\zt\in \bdy{D}\cap {\sf Dil}_{\lambda}(V'_{\lambda\xi})$. As $\wt{\varPhi}_{\xi,\zt}\in
\smoo(\overline{D})\cap {\sf psh}(D)$, the auxiliary domain
$D$ satisfies the condition \eqref{eqn:good-est_loc} with
\begin{itemize}
  \item $\wt{\varPhi}_{\xi,\zt}$ in place of $\wt{\varphi}_{\xi,\zt}$;
  \item the constants $\big(\wt{K}_{\lambda\xi}\lambda^{\eta-N(\lambda\xi)}\big)$ and
  $N(\lambda\xi)$ in place of $\wt{K}_{\xi}$ and $N(\xi)$, respectively,
\end{itemize}
and where $\zt$ varies through $\bdy{D}\cap {\sf Dil}_{\lambda}(V'_{\lambda\xi})$. 
As ${\rm diam}(D)<1$, applying the argument presented in Case~1 with the above replacements gives
us constants $\wht{K}>0$ and $\wht{N}>1$, and\,---\,for each $\xi\in \bdy{D}$\,---\,a function
$\varPhi_{\xi}\in \smoo(\overline{D})\cap {\sf psh}(D)$, such that
\[
  -\wht{K}\|w-\xi\|^{\eta}\leq \varPhi_{\xi}(w)\leq -\|w-\xi\|^N \quad
  \forall w\in \overline{D}.
\]
Furthermore, the relation \eqref{eqn:aux_varphi} suggests the following definition
\[
  \varphi_{\xi}(z) := \lambda^N\varPhi_{(1/\lambda)\xi}(\lambda^{-1}z) \quad 
  \forall z\in \overline{\Omega},
\]
where $\xi\in \bdy\Omega$. These are functions in $\smoo(\overline{\Omega})\cap {\sf psh}(\Omega)$
which, in view of the previous pair of inequalties, satisfy
\[
  -\big(\wht{K}\lambda^{N-\eta}\big)\|z-\xi\|^{\eta}\,\leq\,\lambda^N
  \varPhi_{(1/\lambda)\xi}(\lambda^{-1}z)\,=\,\varphi_{\xi}(z)\,
  \leq\,-\|z-\xi\|^N \quad
  \forall w\in \overline{\Omega}.
\]
This establishes the result when ${\rm diam}(\overline{\Omega}) > 1$ as well.}
\end{proof}

\section{The proof of Theorem~\ref{th:abstract}}\label{sec:abs_proof}
This section is dedicated to the proof of Theorem~\ref{th:abstract}. We start by noting
that, in view of the conditions~(1) and~(2) in the statement of Theorem~\ref{th:abstract},
$\Omega$ is $B$-regular and, thus, admits a unique solution
$u\in \smoo(\overline{\Omega}) \cap {\sf psh}(\Omega)$
to the Dirichlet problem stated in Theorem~\ref{th:abstract}\,---\,see the discussion
in Section~\ref{ssec:B-reg}.
\smallskip

Our presentation of the proof of Theorem~\ref{th:abstract} highlights certain key components of
this proof and is done in a way that:
\begin{itemize}
  \item reveals how one discovers a candidate for a modulus of continuity of the solution $u$;
  \item presents a general method for establishing that the above-mentioned candidate is indeed
  a modulus of continuity of $u$ on the situation when the datum $f\in
  \smoo(\overline{\Omega})$.
\end{itemize}
With this in mind, we divide this section\,---\,and our proof\,---\,into three subsections
(to reiterate: \emph{in what follows, $u$ will denote the unique solution to the
above-mentioned problem}). These subsections reveal a certain algorithm to deduce a modulus
of continuity of $u$. This algorithm will also apply to the proof of
Theorem~\ref{th:gen_cont-density}.
\smallskip

\subsection{Auxiliary functions for estimating $\boldsymbol{u}$}
Our symbols will be those used in Theorem~\ref{th:abstract}.
Also, in accord with our notation in Section~\ref{sec:intro}, if $g$ is a function defined on
$\overline{\Omega}$ and $g|_{\Omega}$ is plurisubharmonic on $\Omega$, we shall simply
denote the latter fact as $g\in {\sf psh}(\Omega)$.
\textbf{Fix} $t\in \mathscr{I}_{\Omega}$. Let $c_{t}>0$ be so small that
\begin{equation}\label{eqn:downscale}
  \|z-\xi\|^{t} - c_{t}\|z-\xi\|^2 > 0 \quad \forall z\in \Omega \text{ and }
  \forall \xi\in \bdy\Omega.
\end{equation}
For each $\xi\in \bdy\Omega$, define
\[
  \Theta_{\xi,t}(z) := -\big(\varkappa^{-1}(-\varphi_{\xi}(z))\big)^{t} + c_{t}\|z-\xi\|^2
\]
for all $z\in \overline{\Omega}$. As $t\in \mathscr{I}_{\Omega}$, $(\varkappa^{-1})^{t}$ is
a concave function on $[0, +\infty)$, 
$\Theta_{\xi,t}\in \smoo(\overline{\Omega}) \cap {\sf psh}(\Omega)$ due to Lemma~\ref{l:concave_psh}
While the objects introduced in this section depend on $t$, for simplicity of notation, we shall drop
the subscript $t$. Thus,
\[
  c := c_{t}, \qquad \Theta_{\xi} := \Theta_{\xi,t}. 
\]
By \eqref{eqn:downscale} and the condition~(1) in Theorem~\ref{th:abstract}, for a fixed $\xi\in \bdy\Omega$,
\begin{align}
  \big(\varkappa^{-1}(-\varphi_{\xi}(z))\big)^{t} &\geq \|z-\xi\|^{t} \notag \\
  \Rightarrow \Theta_{\xi}(z) &< -\|z-\xi\|^{t} + c\|z-\xi\|^2 < 0
  \quad \forall z\in \Omega \label{eqn:neg}
\end{align}
Let $\varPhi$ denote some extension of $\phi$ of class $\smoo^{1,1}(\overline{\Omega})$. Let us write
\[
  v_K := K\sup_{\xi\in \bdy\Omega}\Theta_{\xi} + \varPhi, \qquad
  \wt{v}_K := K\sup_{\xi\in \bdy\Omega}\Theta_{\xi} - \varPhi.
\]
As $\Phi\in \smoo^{1,1}(\overline{\Omega})$, it follows from Rademacher's theorem that each
second-order partial derivative is defined at a.e. $z\in \overline{\Omega}$ and determines a function
of class $\leb{\infty}$. Thus, owing to the presence of the term $c\|\bcdot - \xi\|^2$,
there exists a constant $K^\bullet = K^\bullet(t) > 0$
(and independent of $\xi$)
sufficiently large that $(K^\bullet\Theta_{\xi} + \varPhi), (K^\bullet\Theta_{\xi} - \varPhi)\in
{\sf psh}(\Omega)$ and such that $\big(dd^c (K^\bullet{\Theta}_{\xi})\big)^n \geq f \V_n$ for
each $\xi\in \bdy\Omega$.
Then (note that the family $\{\Theta_{\xi} : \xi\in \bdy\Omega\}$ is
uniformly bounded above on $\overline{\Omega}$), $(v_{K^\bullet})^*, (\wt{v}_{K^\bullet})^*\in
{\sf psh}(\Omega)$ (here, given a function $g$, the symbol
$g^*$ denotes the upper-semicontinuous regularization of $g$). Let us now write
\begin{equation}\label{eqn:abbrev}
  v^* := (v_{K^\bullet})^*, \qquad \wt{v}^* := (\wt{v}_{K^\bullet})^*.
\end{equation}
Before proceeding further, we need to establish the following:

\begin{proposition}\label{prpn:ineq-comp-princ}
The function $v^* \leq u$ on $\Omega$.
\end{proposition}
\begin{proof}
To clarify: $v:= v_{K^\bullet} = \sup_{\xi \in \bdy \Omega}(K^\bullet \Theta_{\xi} + \varPhi)$. Write
$\widehat{\Theta}_{\xi}:= K^\bullet \Theta_{\xi} + \varPhi $ for
$\xi \in \bdy \Omega$ so that $v=\sup_{\xi \in \bdy \Omega}
\widehat{\Theta}_{\xi}$. As discussed above, $v^*:=(v_{K^\bullet})^* \in \psh$.
It is easy to see that $v^* \in \leb{\infty}(\Omega)$. We shall
appeal to Result~\ref{r:comp-prin} to prove the desired inequality.
\smallskip

Recall that $u|_{\bdy \Omega} = \phi = \varPhi|_{\bdy \Omega}$. So, by the definition of
$v$,
and by \eqref{eqn:neg}, we get
\begin{equation} \label{eqn:comp-bdy-value}
  \liminf_{\Omega\ni z \to \xi}(u(z) - v^*(z)) \geq 0 \quad \forall \xi \in \bdy \Omega. 
\end{equation}
Also recall that $K^\bullet >0$ has been chosen to be
so large that
\begin{equation} \label{eqn:aux-density-ineq1}
  \big(dd^c \widehat{\Theta}_{\xi}\big)^n \geq f \V_n \quad \forall \xi \in \bdy \Omega.
\end{equation}
\noindent{\textbf{Claim.}} $(dd^c v^*)^n = \big(dd^c \big(\sup_{\xi \in \bdy \Omega}
\widehat{\Theta}_{\xi}\big)^* \big)^n \geq f \V_n $.
\smallskip

\noindent{\emph{Proof of claim:}} By Result~\ref{r:Choquet-lemma}, there is a
sequence $\{\xi_{\nu}\} \subset \bdy \Omega$ such that 
\[
  \big(\sup_{\xi \in \bdy \Omega} \widehat{\Theta}_{\xi} \big)^* =  \big(\sup_{\nu \in \Z_+}
  \widehat{\Theta}_{\xi_\nu} \big)^* = v^* \quad \text{and}
  \quad \sup_{\xi \in \bdy \Omega} \widehat{\Theta}_{\xi} = \sup_{\nu \in \Z_+} \widehat{\Theta}_{\xi_\nu} = v.
\]
For simplicity, write $\widehat{\Theta}_\nu:= \widehat{\Theta}_{\xi_\nu}$. Next, define
$$
  \widetilde{\Theta}_\nu:= \max_{k \leq \nu} \widehat{\Theta}_k.
$$
Clearly, for each $\nu \in \Z_+$, $\widetilde{\Theta}_\nu \in \smoo(\Omega) \cap \psh$. By a fundamental property \cite[Proposition~2.8]{bedford-taylor:dpcmae76} of the
$\big(dd^c(\bcdot)\big)^n$ operator on $\smoo(\Omega) \cap \psh$ , we have
\begin{equation}\label{eqn:aux-density-ineq2}
  \big(dd^c \widetilde{\Theta}_{\nu}\big)^n \geq \min_{k \leq \nu} \,
  (dd^c \widehat{\Theta}_k)^n \geq f \V _n \quad \forall \nu \in \Z_+,
\end{equation}
where the inequalities are in the sense of measures and
the last inequality is due to \eqref{eqn:aux-density-ineq1}. Clearly,
$\widetilde{\Theta}_\nu \uparrow v$ pointwise on $\Omega$ as $\nu \to \infty$.
Since $v$ is locally bounded above and each $\widehat{\Theta}_{\nu}\in \psh$, 
$v=v^*$ almost everywhere \cite[Theorem~2.6.3]{klimek:pp91}. Thus, by Result~\ref{r:quasi-cont},
$$
  \big(dd^c \widetilde{\Theta}_{\nu}\big)^n \lrarw (dd^c v^*)^n \text{  as } \nu \to \infty
$$
in the sense of distributions. Then, by \eqref{eqn:aux-density-ineq2} the claim follows.
\hfill $\btl$
\smallskip

Now, recall that $(dd^c u)^n = f \V_n$. So, in view of the above claim
$(dd^cv^*)^n \geq (dd^c u)^n$. Thus, owing to \eqref{eqn:comp-bdy-value},
Result~\ref{r:comp-prin} gives $v^* \leq u$ on $\Omega$. 
\end{proof}

\subsection{A candidate for a modulus of continuity of $\boldsymbol{u}$}
The result proved in this section will:
\begin{itemize}
  \item demonstrate why ${}^{t_0}{\Gamma}$, as defined in Theorem~\ref{th:abstract}, is expected to
  be a modulus of continuity of $u$, and
  \item take the reader to the threshold of proving Theorem~\ref{th:abstract}.
\end{itemize}
Once this result\,---\,i.e., Lemma~\ref{l:modulus} below\,---\,is proved, we will be in
a position to make a couple of comments that were alluded to in Section~\ref{ssec:discussion}.

\begin{lemma}\label{l:modulus}
Let $\Omega$ have the properties stated in Theorem~\ref{th:abstract} and let $\varkappa$,
$\omega$, and $t_0\in \mathscr{I}_{\Omega}$ be as described therein. Let $u$ be the unique solution to
the Dirichlet problem $\eqtag{\smoo(\overline{\Omega})}{\smoo^{1,1}(\bdy\Omega)}$.
Then, there exists
a constant $C = C(\phi)>0$ such that
\begin{equation}\label{eqn:threshold}
  |u(z)-u(\zt)|\leq C\big(\varkappa^{-1}\!\circ\omega(\|z-\zt\|)\big)^{t_0}
  \quad \forall z\in \overline{\Omega} \text{ and } \forall\zt\in \bdy\Omega.
\end{equation}
\end{lemma}
\begin{proof}
By Proposition~\ref{prpn:ineq-comp-princ}, $v^*\leq u$.
Since, by \eqref{eqn:neg}, $\wt{v}+\varPhi\leq 0$ in
$\Omega$,
\[
  0 \geq \limsup_{\Omega\ni z\to \xi}\,(\wt{v}+\varPhi)(z)
  = \limsup_{\Omega\ni z\to \xi}\wt{v}(z) + \phi(\xi)
  = \limsup_{\Omega\ni z\to \xi} (\wt{v}^*+u)(z) \quad \forall \xi\in \bdy\Omega.
\]
Thus, by the maximum principle,  $\wt{v}^* + u\leq 0$ on $\Omega$. The above discussion is summarized by
\begin{equation}\label{eqn:u_bounds}
  v^* \leq u \leq -\wt{v}^* \; \; \; \text{on $\Omega$.}    
\end{equation}
Now, fix $z\in \Omega$. Since $z$ is an interior point, we have:
\begin{align}
  \wt{v}^*(z) \geq \wt{v}(z)& \notag \\
  \Rightarrow -\wt{v}^*(z) \leq -\wt{v}(z)&
  = K^{\bullet}\inf_{\xi\in \bdy\Omega}\Big(\big(\varkappa^{-1}(-\varphi_{\xi}(z))\big)^{t_0} - c\|z-\xi\|^2\Big) + \varPhi(z) \notag \\
  &\leq K^{\bullet}\inf_{\xi\in \bdy\Omega}\Big(\big(\varkappa^{-1}\!\circ\omega(\|z-\xi\|)\big)^{t_0} - c\|z-\xi\|^2\Big) + \varPhi(z) \notag\\
  &\leq \varPhi(z) + K^{\bullet}\inf_{\xi\in \bdy\Omega}\big(\varkappa^{-1}\!\circ\omega(\|z-\xi\|)\big)^{t_0} \notag \\
  &= \varPhi(z) + K^{\bullet}\big(\varkappa^{-1}\!\circ\omega(\delta_{\Omega}(z))\big)^{t_0}. \label{eqn:up_bound}  
\end{align}
The second inequality in the chain of inequalities \eqref{eqn:up_bound} is a consequence of the condition~(2) in Theorem~\ref{th:abstract}. By the same argument, we also have:
\begin{equation}\label{eqn:down_bound}
  -v^*(z) \leq -\varPhi(z) + K^{\bullet}\big(\varkappa^{-1}\!\circ\omega(\delta_{\Omega}(z))\big)^{t_0} 
\end{equation}
\smallskip

Let us now estimate $|u(z)-u(\zt)|$, $z\in \Omega$ and $\zt\in \bdy\Omega$. We have two cases:

\medskip
\noindent{\textbf{Case 1.} $u(z)-u(\zt) \geq 0$.}
\smallskip

\noindent{In this situation
\begin{align*}
  |u(z)-u(\zt)| = u(z)-u(\zt) &\leq -\wt{v}^*(z) - \varPhi(\zt)
    && [\,\text{by \eqref{eqn:u_bounds}}\,] \\
  &\leq K^{\bullet}\big(\varkappa^{-1}\!\circ\omega(\delta_{\Omega}(z))\big)^{t_0}
    + |\varPhi(z)-\varPhi(\zt)|
    && [\,\text{by \eqref{eqn:up_bound}}\,] \\
  &\leq C\big(\varkappa^{-1}\!\circ\omega(\|z-\zt\|)\big)^{t_0}
\end{align*}
for some $C>0$.}

\medskip
\noindent{\textbf{Case 2.} $u(z)-u(\zt) < 0$.}
\smallskip

\noindent{In this situation
\begin{align*}
  |u(z)-u(\zt)| = u(\zt)-u(z) &\leq \varPhi(\zt)-v^*(z)
    && [\,\text{by \eqref{eqn:u_bounds}}\,] \\
  &\leq |\varPhi(z)-\varPhi(\zt)| + K^{\bullet}\big(\varkappa^{-1}\!\circ\omega(\delta_{\Omega}(z))\big)^{t_0}
    && [\,\text{by \eqref{eqn:down_bound}}\,] \\
  &\leq C\big(\varkappa^{-1}\!\circ\omega(\|z-\zt\|)\big)^{t_0}, 
\end{align*}
with $C>0$ being exactly as in Case~1.}
\smallskip

From these two cases, the desired estimate follows whenever $z\in \Omega$. The lemma now
follows from the continuity of $u$.
\end{proof}

\begin{remark}\label{rem:distinctive}
The two functions $v^*$ and $\wt{v}^*$ in ${\rm psh}(\Omega)$ are, under the
hypothesis of Theorem~\ref{th:abstract}, the analogues of the functions $V$ and $\wt{V}$,
respectively, mentioned in the discussion in Section~\ref{ssec:discussion}. It is unclear,
unlike in the approach in \cite{bedford-taylor:dpcmae76} (which is a non-starter
in the case of Theorem~\ref{th:abstract}), whether $v^*, \wt{v}^*\in 
\smoo(\overline{\Omega})$. What takes a toll on their regularity is that, for the purpose for
which the pair $(v^*, \wt{v}^*)$ is needed (which is the same as for $(V, \wt{V})$ in
Section~\ref{ssec:discussion}), the discussion prior to
Proposition~\ref{prpn:ineq-comp-princ} is the most direct prescription to obtain
$(v^*, \wt{v}^*)$ under the rather weak condition ($(1)$ ~\emph{AND}~$(2)$). This prescription
and Proposition~\ref{prpn:ineq-comp-princ} comprise the novel ``careful analysis'' hinted at by
Item~(A) in Section~\ref{ssec:discussion}.
\end{remark}

\subsection{Completing the proof}
We begin this section with a proposition that is more general than what the present
proof requires. The full generality of Proposition~\ref{prpn:final} will be needed in proving
Theorem~\ref{th:gen_cont-density}. However, we present it here because, as discussed above,
this proof is written to highlight a structure of argument common to various regularity
theorems on the Dirichlet problem involving $\smoo(\overline{\Omega})$-densities.

\begin{proposition}\label{prpn:final}
Let $\Omega$ be a $B$-regular domain and let $u$ be the unique solution to the Dirichlet problem
$\eqtag{\smoo(\overline{\Omega})}{\smoo(\bdy\Omega)}$. Let $\Gamma: ([0,\infty),0)\to 
([0,\infty),0)$ be a concave modulus of continuity. Assume that $f^{1/n}\in 
\smoo_{\Gamma}(\overline{\Omega}; [0,\infty))$. If, for some $C>0$,
\begin{equation}\label{eqn:threshold_alt}
  |u(z)-u(\zt)|\leq C\,\Gamma(\|z-\zt\|)
  \quad \forall z\in \overline{\Omega} \text{ and } \forall\zt\in \bdy\Omega.
\end{equation}
Then, $u\in \smoo_{\Gamma}
(\overline{\Omega})$. 
\end{proposition}

Versions of Proposition~\ref{prpn:final} under stronger assumptions are implicit in the literature
on \emph{H{\"o}lder}-continuous solutions to 
$\eqtag{\smoo(\overline{\Omega})}{\smoo(\bdy\Omega)}$. In the above generality, the
proposition, in essence, summarizes Steps~3 and~4 of the proof of \cite[Theorem~3.2]{banik:nscHcsCMe25}.
Since the latter proof is quite detailed, we shall mention just the modifications to the
above-mentioned Steps~3 and~4:
\begin{itemize}
  \item The auxiliary function $v_{\tau}$, defined by equation~(3.6) in \cite{banik:nscHcsCMe25},
  must be amended as follows: 
  \[
    v_{\tau}(z):= u(z + \tau) + C_f{\Gamma}(\|\tau\|)\|z\|^2 - C\,{\Gamma}(\|\tau\|) - 
    K'\,{\Gamma}(\|\tau\|) \quad
    \forall z \in \overline{\Omega - \tau},
  \]
  and for $\tau\in \Cn$, $\|\tau\|$ sufficiently small, where $C>0$ is as introduced prior to
  \eqref{eqn:threshold_alt}, and the
  constants $C_f$ and $K'$ are exactly as described in the above-mentioned Step~3.
  \item To determine $C_f$, the inequality~(3.9) in \cite{banik:nscHcsCMe25} must be
  rewritten as follows:
  \[
    |f^{1/n}(x) - f^{1/n}(y)| \leq c_f\,\Gamma(\|x-y\|)
    \quad \forall x, \, y \in \overline{\Omega},
  \]
  where $c_f>0$ is such that $c_f\,\Gamma$ is a modulus of continuity of $f^{1/n}$.
\end{itemize}
Essentially, the argument in Steps~3 and~4 of the proof of \cite[Theorem~3.2]{banik:nscHcsCMe25}
applies verbatim to Proposition~\ref{prpn:final} with $\Gamma$ in place of $\omega$, and with the
understanding that the modulus of continuity of $\phi$ does not appear explicitly in its proof
because its role lies in the determination of $\Gamma$ for which \eqref{eqn:threshold_alt} holds true.
\smallskip

To complete the proof, we recall that $\Omega$ is $B$-regular and that, by construction,
${}^{t_0}\Gamma$ is concave. The theorem now follows from Lemma~\ref{l:modulus}
and by taking $\Gamma = {}^{t_0}\Gamma$ in
Proposition~\ref{prpn:final}.
\medskip

\section{The proof of Theorem~\ref{th:gen_cont-density}}\label{sec:gen_cont_proof}
This section is dedicated to the proof of Theorem~\ref{th:gen_cont-density}. The present proof
(as in the case of the proof of Theorem~\ref{th:abstract}) will be divided into three subsections
for the reason stated in Section~\ref{sec:abs_proof}: namely, to emphasise that one may follow an
algorithm to discover a modulus of continuity of the unique solution to the Dirichlet problem
$\eqtag{\smoo(\overline{\Omega})}{\smoo(\bdy\Omega)}$ on $\Omega$. That there exists a unique
solution needs an explanation; this will be given in Section~\ref{ssec:aux_gen_cont}. For
immediate reference: \emph{$u$ will denote this unique solution.}
\smallskip

\subsection{Auxiliary functions for estimating $\boldsymbol{u}$}\label{ssec:aux_gen_cont}
Let $\Psi\in \smoo(\overline{\Omega})\cap \psh$ denote the unique solution, guaranteed by
hypothesis, to the following
Dirichlet problem for the complex Monge--Amp{\`e}re equation:
\[
  \begin{array}{r l}
    (dd^c{U})^n &\mkern-9mu{= \V_n, \; 
    \text{ $U\in \smoo(\overline{\Omega})\cap {\sf psh}(\Omega)$},} \\
    U|_{\bdy\Omega} &\mkern-9mu{= -\|\bcdot\|^2,}
    \end{array}
\]    
and let $\comega$ denote a \emph{concave} modulus of continuity of $\Psi$. This will serve as the
$\comega$ in the statement of Theorem~\ref{th:gen_cont-density}. See Remark~\ref{rem:concave_mod}
as to why a such a modulus of continuity exists. In view of Remark~\ref{rem:indep}
and Proposition~\ref{prpn:indep}, we have taken $F_0\equiv 1$ to obtain $\comega$. 
For each $\xi\in \bdy\Omega$, define
\[
  \varphi_{\xi}(z) := 2(\Psi(z)+\|z\|^2) - \|z-\xi\|^2 \quad \forall z\in \overline{\Omega}.
\]
By Lemma~\ref{l:psh_peak}, $\varphi_{\xi}$ is a plurisubharmonic peak function at $\xi$. In
particular, $\varphi_{\xi}\leq 0$.
Due to the concavity of $\comega$ and the fact that $\Omega$ is bounded,
there exists a constant $C>0$ such that
\begin{equation}\label{eqn:peak_mod}
  |\varphi_{\xi}(z)-\varphi_{\xi}(w)|\leq C\,\comega(\|z-w\|)
  \quad \forall z,w\in \overline{\Omega} \text{ and } \forall \xi\in \bdy\Omega.
\end{equation}
Define $\kappa := \eta\,\circ\sqrt{\bcdot}$. Let $C_1>0$ be such that
\[
  |\phi(z)-\phi(w)|\leq C_1\eta(\|z-w\|) \quad \forall z,w\in \bdy\Omega. 
\]
Now, for each $\xi\in \bdy\Omega$ and $M>C_1$, define
\[
  h_{\xi,M}(z) := \phi(\xi)-M\kappa(-\varphi_{\xi}(z)) \quad \forall z\in \overline{\Omega}.
\]
By Lemma~\ref{l:concave_psh} and as $\varphi_{\xi}\leq 0$, we have
$h_{\xi,M}\in \smoo(\overline{\Omega})\cap \psh$.
\smallskip

We now estimate:
\begin{align}
  \phi(z)-h_{\xi,M}(z)
  &\geq -C_1\eta(\|z-\xi\|) + M\kappa\big(\|z-\xi\|^2-2(\Psi(z)+\|z\|^2)\big) \notag \\
  &\geq -C_1\eta(\|z-\xi\|) + M\kappa(\|z-\xi\|^2) \notag \\
  &=(M-C_1)\,\eta(\|z-\xi|) \quad \forall z\in \bdy\Omega, \; 
  \forall \xi\in \bdy\Omega, \text{ and } \forall M>C_1. \notag \\
  \Rightarrow \left.h_{\xi,M}\right|_{\bdy\Omega} &\leq \phi \quad \forall \xi\in \bdy\Omega
  \text{ and } \forall M>C_1.
  \label{eqn:phi_dominates}
\end{align}
The second inequality is due to the fact that $\eta$ is strictly increasing and that
$-2(\Psi+\|\bcdot\|^2)\geq 0$. Now fix $\xi\in \bdy\Omega$ and $M>C_1$. Let
$z, w\in \overline\Omega$; we
label these two points such that
\[
  \varphi_{\xi}(w) \leq \varphi_{\xi}(z)\,(\,\leq 0\,).
\]
Then, we have
\begin{align*}
  |h_{\xi,M}(z)-h_{\xi,M}(w)| = M\big(\kappa(-\varphi_{\xi}(w)) - 
  \kappa(-\varphi_{\xi}(z))\big) 
  &\leq M\kappa(-\varphi_{\xi}(w)+\varphi_{\xi}(z)) \\
  &\leq M\kappa\big(C\,\comega(\|z-w\|)\big) \\
  &\leq M(C+1)\,\kappa\circ\comega(\|z-w\|).
\end{align*}
The first and the third inequalities are due to the subadditivity of $\kappa$; since
$\kappa$ is non-negative, concave, and $\kappa(0)=0$, it is subadditive. Since $z$ and $w$ in the
above estimate are arbitrary, we have:
\begin{equation}\label{eqn:h_xi_diff}
  |h_{\xi,M}(z)-h_{\xi,M}(w)|\leq M(C+1)\,\kappa\circ\comega(\|z-w\|)
  \quad \forall z,w\in \overline{\Omega}, \; \forall \xi\in \bdy\Omega,
  \text{ and } \forall M>C_1.
\end{equation}

Now define $v_M := \sup_{\xi\in \bdy\Omega}h_{\xi,M}$.
By \eqref{eqn:phi_dominates} and \eqref{eqn:h_xi_diff}, we easily deduce the following:
\begin{itemize}
  \item $v_M|_{\bdy\Omega} = \phi$, and
  \item $|v_M(z)-v_M(w)|\lesssim_{M} \kappa\circ\comega(\|z-w\|)$ for all $z,w\in \overline{\Omega}$,  
\end{itemize}
for each $M>C_1$. Clearly, the family $\{h_{\xi,M}: \xi\in \bdy\Omega\}$,
for any fixed $M>C_1$, is locally uniformly bounded above on
$\overline{\Omega}$. So, as $v_M$ is continuous on $\overline{\Omega}$, it follows that
$v_M\in \smoo(\overline{\Omega})\cap \psh$. 
\smallskip

Since, for each $\xi\in \bdy\Omega$, $\varphi_{\xi}$ is a plurisubharmonic peak function at $\xi$, by the discussion in Section~\ref{ssec:B-reg}, $\Omega$ is
$B$-regular. Thus, $\Omega$ admits a unique solution to the Dirichlet problem under consideration.
To reiterate: $u$ denotes this unique solution. Before proceeding further, we need to establish
the following:

\begin{proposition}\label{prpn:ineq-comp-princ_gen}
Let $\kappa$, $\varphi_{\xi}$, $v_M$, and $u$ be as discussed above. Then:
\begin{enumerate}[leftmargin=25pt]
  \item[$(a)$] Write $\hphi_{\xi} := -\kappa\circ(-\varphi_{\xi})$. There exists a constant
  $M^\bullet > C_1$ such that for each $\xi\in \bdy\Omega$ 
  $(dd^c M^{\bullet}\,\hphi_{\xi})^n\geq f\V_n$ (in the sense of measures).
  \item[$(b)$] $v_{M^\bullet}\leq u$.
\end{enumerate}
\end{proposition}
\begin{proof}
There is nothing to establish if $f\equiv 0$ in part~$(1)$. We will therefore assume
that $f\not\equiv 0$. Initially, fix a $\xi\in \bdy\Omega$.
Let $\{\Omega_{l}\}_{l\geq 1}$ be a nested sequence of domains such that
\[
  \Omega_{l}\Subset \Omega_{l+1}\Subset \Omega \; \; \forall l\in \Z_+
  \quad\text{and} \quad \bigcup\nolimits_{l=1}^\infty \Omega_{l} = \Omega.
\]
For each $l\in \Z_+$, let $I_{l}\varsubsetneq (0,\infty)$ be a compact interval such
that $-\varphi_{\xi}(\overline{\Omega}_{l})\varsubsetneq I_{l}^{\circ}$.
Let $\{\kappa_{l,\nu}\}_{\nu\geq 1}$ be a sequence of smooth increasing concave functions obtained
by applying Lemma~\ref{l:concave_approx} to $\kappa=\eta\circ \sqrt{\bcdot}$ and to
$I=I_l$. Write $\hphi_{\xi,l}^{\,(\nu)} := -\kappa_{l,\nu}\circ\big(-\varphi_{\xi}|
_{\Omega_l}\big)$. Note that $dd^c\varphi_{\xi} \geq \omega_n$ (recall that $\omega_n$ is the
standard K{\"a}hler form) in the sense of currents. So, $dd^c\hphi_{\xi,l}^{\,(\nu)}$ is
a positive $(1,1)$-current on $\Omega_l$ and a simple integration-by-parts argument
and the concavity of each $\kappa_{l,\nu}$ gives
\begin{equation}\label{eqn:hphi-xi-positivity_1}
  dd^c\,\hphi_{\xi,l}^{\,(\nu)} \geq 
  (\kappa_{l,\nu})^\prime_{+}\!\circ\big(-\varphi_{\xi}|_{\Omega_l}\big)\omega_n
\end{equation}
as positive $(1,1)$-currents on $\Omega_l$, for each $l\in \Z_+$.
\smallskip

Consider an $(n-1,n-1)$ test-form $\Theta$ on $\Omega$; there exists an $l^{\Theta} \in \Z_+$ such
that ${\rm supp}(\Theta)\varsubsetneq \Omega_l$ for every $l\geq l^{\Theta}$. Then, as
$\kappa_{l^{\Theta}\!,\,\nu}\lrarw \kappa|_{I^{\Theta}}$ uniformly, it follows that
\[
  \left\langle dd^c\,\hphi_{\xi,l^{\Theta}}^{\,(\nu)}, \Theta\right\rangle\lrarw \langle
  dd^c\,\hphi_{\xi}, \Theta\rangle
  \quad \text{as $\nu\to \infty$.}
\]
In view of assertions~$(b)$ and~$(c)$ of Lemma~\ref{l:concave_approx}, we have
\[
  \left\langle (\kappa_{l^{\Theta}\!,\,\nu})^\prime_{+}\!\circ\big(-\varphi_{\xi}|_{\Omega_l}\big)
  \omega_n, \Theta\right\rangle\lrarw \langle \kappa^\prime_{+}\!\circ
  (-\varphi_{\xi})\omega_n, \Theta\rangle \quad \text{as $\nu\to \infty$}
\]
by the Dominated Convergence Theorem. Here, the compactness of ${\rm supp}(\Theta)$ and part~$(c)$ of
Lemma~\ref{l:concave_approx} guarantee that the latter theorem is applicable.
In view of these two limits, and the fact that
\eqref{eqn:hphi-xi-positivity_1} holds true for any $l\in \Z_+$, we get
\begin{equation}\label{eqn:hphi-xi-positivity_2}
  dd^c\,\hphi_{\xi} \geq \kappa^\prime_{+}\!\circ(-\varphi_{\xi})\omega_n
\end{equation}
as positive $(1,1)$-currents on $\Omega$. The above is independent of $\xi\in \bdy\Omega$.
\smallskip

By the properties of $\kappa$, $\kappa^\prime_{+}$ is lower semicontinuous on $(0,\infty)$;
see \cite[Theorem~1.4.2]{niculescuPersson:cfta-ca25}. Thus, owing to the specific expressions
for $\varphi_{\xi}$, the fact that $\Omega$ is bounded, and that $\kappa$ is strictly
increasing, there exists a constant $c>0$ such that 
\begin{equation}\label{eqn:kappa-rd_lobnd}
  \kappa^\prime_{+}\!\circ\big(-\varphi_{\xi}(z)\big) \geq c 
  \quad \forall z\in \Omega \text{ and } \forall \xi\in \bdy\Omega.
\end{equation}
If we set 
\[
  M^\bullet := 2\max\left\{C_1+1, c^{-1}\sup\nolimits_{z\in \overline{\Omega}}f^{1/n}(z)\right\}
\]
then, by \eqref{eqn:hphi-xi-positivity_2}, \eqref{eqn:kappa-rd_lobnd}, and
Lemma~\ref{l:CMA_dominates}, part~$(a)$ follows.
\smallskip

From the assertion of part~$(a)$, we have $(dd^c h_{\xi,M^\bullet})^n \geq 
f\V_n$ for each
$\xi\in \bdy\Omega$. Then, in view of \eqref{eqn:phi_dominates}, the fact that
$u, h_{\xi,M^\bullet}\in \smoo(\overline{\Omega})$, and the Comparison
Principle\,---\,i.e., Result~\ref{r:comp-prin}\,---\,we have
\[
  h_{\xi,M^\bullet} \leq u \quad \text{on $\overline{\Omega}$}  
\]
for each $\xi\in \bdy\Omega$. Thus, $v_{M^\bullet}\leq u$.
\end{proof}

\begin{remark}
The above proposition is the analogue of Proposition~\ref{prpn:ineq-comp-princ}
situated within the proof of Theorem~\ref{th:abstract}. The analogue of the Claim established
as a part of proving the latter is part~$(a)$ of
Proposition~\ref{prpn:ineq-comp-princ_gen}. But the proofs of the Claim
alluded to and of part~$(a)$ are very different because the analogue of $v_{M^\bullet}$
in Proposition~\ref{prpn:ineq-comp-princ} involves an upper-semicontinuous regularization,
which $v_{M^\bullet}$ does not.
\end{remark}

With $M^\bullet$ as given by Proposition~\ref{prpn:ineq-comp-princ_gen}, let us,
for each $\xi\in \bdy\Omega$, define
\begin{align*}   
  \wt{h}_{\xi}(z) &:=  -\phi(\xi)-M^\bullet\kappa(-\varphi_{\xi}(z)) \quad \forall z\in \overline{\Omega}, \\
  \wt{v} &:= \sup_{\xi\in \bdy\Omega}\wt{h}_{\xi}.
\end{align*}
By the same arguments as in the first three paragraphs of this section, we easily deduce that
\begin{itemize}
  \item $\wt{v}|_{\bdy\Omega} = -\phi$, and
  \item $|\wt{v}(z)-\wt{v}(w)|\lesssim \kappa\circ\comega(\|z-w\|)$ for all $z,w\in \overline{\Omega}$.
\end{itemize} 
Thus, arguing exactly as earlier, we get that
$\wt{v}\in \smoo(\overline{\Omega})\cap \psh$.  
\smallskip

\subsection{A candidate for a modulus of continuity of $\boldsymbol{u}$}
The proof of Theorem~\ref{th:gen_cont-density} will be taken to its final step by
Lemma~\ref{l:modulus_gen} below. This result plays the same role as
Lemma~\ref{l:modulus} does in the proof of Theorem~\ref{th:abstract}: i.e., it
provides a candidate for modulus of continuity of $u$.

\begin{lemma}\label{l:modulus_gen}
Let $\Omega$ have the properties stated in Theorem~\ref{th:gen_cont-density} and let $\comega$
and $\eta$ be as described therein. Let $u$ be the unique solution to
the Dirichlet problem $\eqtag{\smoo(\overline{\Omega})}{\smoo(\bdy\Omega)}$.
Then, there exists a constant $C' = C'(\phi, f)>0$ such that
\begin{equation}\label{eqn:threshold_gen}
  |u(z)-u(\zt)|\leq C'\kappa\!\circ\comega(\|z-\zt\|)
  \quad \forall z\in \overline{\Omega} \text{ and } \forall\zt\in \bdy\Omega,
\end{equation}
where $\kappa := \eta\circ\sqrt{\bcdot}$.
\end{lemma}
\begin{proof}
For simplicity of notation, let us write $v:=v_{M^\bullet}$. 
By Proposition~\ref{prpn:ineq-comp-princ_gen}-$(b)$, $v\leq u$.
Since, $\wt{v}|_{\bdy\Omega} = -\phi$, the function $u+\wt{v}\in \smoo(\overline{\Omega})\cap
\psh$ and satisfies $(u+\wt{v})|_{\bdy\Omega} = 0$. In view of the maximum principle, we have
\begin{equation}\label{eqn:u_bounds_easy}
  v \leq u \leq -\wt{v} \; \; \; \text{on $\overline{\Omega}$.}    
\end{equation}

Let us now estimate $|u(z)-u(\zt)|$, $z\in \Omega$ and $\zt\in \bdy\Omega$.
As in the proof of Theorem~\ref{th:abstract}, we have two cases. Firstly, consider the case when
$u(z)-u(\zt) \geq 0$. Then
\begin{align*}
  |u(z)-u(\zt)| = u(z)-u(\zt) &\leq -\wt{v}(z) - \phi(\zt) && [\,\text{by
  \eqref{eqn:u_bounds_easy}}\,] \\
  &= -\phi(\zt) + \inf\nolimits_{\xi\in \bdy\Omega}\Big(\!-\wt{h}_{\xi}(z) \Big) \\
  &\leq \wt{h}_{\zt}(\zt) - \wt{h}_{\zt}(z) \\
  &\leq M^\bullet(C+1)\,\kappa\circ \comega(\|z-\zt\|),
\end{align*}
where the last inequality is due to the exact analogue of \eqref{eqn:h_xi_diff} for
$\wt{h}_{\zt}$.
Since the idea for handling the case when $u(z)-u(\zt) < 0$ is the same as in the
proof of Theorem~\ref{th:abstract}\,---\,i.e., to appeal to the inequality $u\geq v$\,---\,we
shall not elaborate any further. By an estimate analogous to the above, we again get
\[
  |u(z)-u(\zt)|\leq M^\bullet(C+1)\,\kappa\circ \comega(\|z-\zt\|).
\]
The result follows by taking $C' := M^\bullet(C+1)$.
\end{proof}

\subsection{Completing the proof}
This section is exactly analogous to the third section of the proof of Theorem~\ref{th:abstract}.
Once again, $\Omega$ is $B$-regular and $\kappa\circ\comega$ provided by 
Lemma~\ref{l:modulus_gen} is a concave modulus of continuity in the sense of
Definition~\ref{defn:concave_mod}. 
The theorem follows from
Lemma~\ref{l:modulus_gen} and by taking $\Gamma = \kappa\circ\comega$ in
Proposition~\ref{prpn:final}.
\medskip

\section{Local averages of subharmonic functions and moduli of continuity}
\label{sec:loc-avg_subh}
In this section, we provide the first stage of a discussion on the need to
consider a power-like modulus of continuity (see Definition~\ref{defn:concave_mod})
in formulating Theorem~\ref{th:gen_Lp-density}. The power-like property of such
a modulus of continuity enables us to establish a technical estimate\,---\,see
Proposition~\ref{prpn:max_u-control}\,---\,that plays a vital role in the proof
of Theorem~\ref{th:gen_Lp-density}. To be more
specific: to establish
Theorem~\ref{th:gen_Lp-density}, we need an estimate of the form seen in
Condition~$(2)$ of Lemma~\ref{l:mod} with $f$ being the solution of the 
Dirichlet problem $\eqtag{\leb{p}(\Omega)}{\smoo(\bdy\Omega)}$. However, standard techniques
only provide an estimate of the form given in \eqref{eqn:solid-avg-estm} below. The
results in this section enable us to bridge this gap.
\smallskip

A notable portion of the discussion in this section will rely on unpublished notes
by Zeriahi \cite{zeriahi:rmocsf20}. The phenomena studied in \cite{zeriahi:rmocsf20}
relate to subharmonic functions. In order to stay as close to the notation and the
spirit of Zeriahi's notes, the discussion in this section will focus on subharmonic
functions in contrast to Section~\ref{sec:ana}, where results that actually follow
from subharmonicity are formulated for plurisubharmonic functions in order to relate
better to the theorems in Section~\ref{sec:intro}. Thus, in this section, $\Omega$
will denote a proper domain in $\R^N, N \geq 2$.
\smallskip

We require some notation for the results below. Recall that if $a \in \R^N$ and $r>0$,
then $B^N(a,r)$ is as defined in Section~\ref{ssec:notation}. With $\Omega$ as above, 
$\Omega_{\delta}$ will have the same meaning as in Section~\ref{sec:ana} (except that,
here, $\Omega\varsubsetneq \R^N$). We shall assume that $\delta>0$ is sufficiently
small that $\Omega_{\delta}\neq \emptyset$. Given a
bounded function $f:\Omega \to \R$, define
\begin{align*}
  \osc_{r}f(x) :&= {\rm osc}_{\overline{B^N}(x,r)}f \\
  &=\sup \{|f(y_1)- f(y_2)|: y_1, y_2 \in {\overline{B^N}(x,r)} \} 
  \quad
  \forall x\in \overline{\Omega}_{\delta} \text{ and } \forall r\in (0,\delta].
\end{align*}
For any $r\in (0,\delta]$, $f_r$ has a definition analogous to that in
Section~\ref{sec:ana}.
Moreover, if $f$ is also Borel measurable, we define
\begin{align*}
  \Lambda_r f (x):= \frac{1}{r^N V_N} \int_{B^N(x,r)} u(y) dV(y), 
   \quad
  \forall x\in \overline{\Omega}_{\delta} \text{ and } \forall r\in (0,\delta].
\end{align*}
Here $dV$ denotes the standard Lebesgue measure on $\R^N$ and $V_N$ is the volume
of the unit Euclidean ball in $\R^N$.
\smallskip

Before proceeding further, we must point out that there is gap in one of the arguments
in the above-mentioned notes. Consequently, \cite[Lemma~3.3]{zeriahi:rmocsf20}, as
stated, is false, which the following example demonstrates.
For $\Omega$ and $u$ in \cite[Lemma~3.3]{zeriahi:rmocsf20}, take
$\Omega = B^2(0,1)$ and 
\[
  u(x,y) := \re\big(\sqrt{1- (x+iy)}\,\big), \quad (x,y)\in B^2(0,1),
\]
where $\sqrt{\bcdot}$ denotes the principal holomorphic branch of the square root.
For the modulus of continuity $\kappa$ in \cite[Lemma~3.3]{zeriahi:rmocsf20},
take $\kappa := (\bcdot)^{\alpha}$, where $\alpha\in (1/2, 1)$.
As $u$ is harmonic, it trivially satisfies the
condition (3.3) in \cite[Lemma~3.3]{zeriahi:rmocsf20}. Also, $\kappa$ satisfies the
condition imposed by \cite[Lemma~3.3]{zeriahi:rmocsf20}.
However, the conclusion
of \cite[Lemma~3.3]{zeriahi:rmocsf20} as  stated for $\Omega = B^2(0,1)$,
\begin{align*}
  \exists C>0, B>1 \ \; &\text{such that} \\
  &\osc_{\delta}u(x,y) \leq C\kappa(\delta) \quad \forall (x,y)\in B^2(0, 1-B\delta)
  \text{ for all sufficiently small $\delta>0$},
\end{align*}
is false because $\alpha>1/2$.
That said, the central thesis of \cite{zeriahi:rmocsf20} is unaffected. The conclusion of \cite[Lemma~3.3]{zeriahi:rmocsf20}\,---\,which, modulo
quantifiers, is the inequality (3.4) therein\,---\,can be recovered by adding the
condition \eqref{eqn:mod_partial}\,---\,see below\,---\,to the hypothesis. This is a
condition that holds true in most of the applications to which \cite{zeriahi:rmocsf20}
is relevant. The following result records what can be deduced from the argument for
\cite[Lemma~3.3]{zeriahi:rmocsf20} with absolutely no revisions.

\begin{result}[Zeriahi, \cite{zeriahi:rmocsf20}]\label{r:zeriahi-technical}
Let $\Omega$ be a domain in $\R^N$, $N \geq 2$, let $u: \Omega \to \R$ be a continuous
subharmonic function, and let $\omega$ be a concave modulus of
continuity that satisfies the following condition
\begin{equation}\label{eqn:mod-cont-growth-cond}
\exists A>0 \text{ such that } \limsup_{t \to 0^+} \frac{\omega(At)}{A \omega(t)} < \frac{1}{2N}.
\end{equation}
Let $\delta_0>0$ be so small that $\Omega_{\delta_0} \neq \emptyset$. Assume there exists
a $C_0 >0$ such that 
\begin{equation}\label{eqn:solid-avg-estm}
  \Lambda_{\delta/2}u(x) - u(x) \leq C_0 \omega(\delta)  \quad \forall
  x \in \Omega_{\delta} \text{ and } \forall \delta\in (0, \delta_0). 
\end{equation}
Then, the following assertions hold:
\begin{enumerate}
    \item[$(a)$] There exist constants $r^*>0$ and $A^*>2$ such that
    $$
        2N \sup_{0 < t \leq r^*} \frac{\omega((A^* + 1)t)}{A^* \omega(t)} < 1.
    $$

    \item[$(b)$] Fix $\delta^*>0$ so that $(2A^*+ 1)\delta^* < \delta_0$. Write
    $\delta_1:= \min \{ r^*, \delta^*\}$. Define the function $h:\{(t, x) \in
    (0, \delta_1) \times \Omega: x \in \Omega_{(2A^*+1)t} \} \to \R$ by
    $$
       h(t,x):= \frac{\osc_t u (x)}{\omega(t)}.
    $$
    Write $B:= A^* +1$. There exists a constant $C^*>0$ such that 
    \begin{equation}\label{eqn:tech_crucial}
        h(t,x) \leq h(B^kt, x) + C^* \quad \forall k \in \N \text{ such that }
        (B^kt, x) \in {\rm dom}(h).
    \end{equation}
\end{enumerate}
\end{result}

\begin{remark}
The condition \eqref{eqn:solid-avg-estm} identifies one of the various
local averages of $u$ studied in \cite{zeriahi:rmocsf20}. This condition, which
is slightly at variance with the conditions appearing in \cite{zeriahi:rmocsf20},
does not affect
the proof, which is on pages 10-12\,---\,up to the inequality~(3.9)\,---\,in
\cite{zeriahi:rmocsf20}. In fact, \eqref{eqn:tech_crucial} is a suitably modified version
of \cite[inequality~(3.9)]{zeriahi:rmocsf20}.
\end{remark}

Using Result~\ref{r:zeriahi-technical}, we will state and prove a proposition that
will lead us to the estimate needed for our goals related to Theorem~\ref{th:gen_Lp-density}.
We reiterate that the proof of the following result is inspired by the
{\em ideas} in \cite{zeriahi:rmocsf20}.

\begin{proposition} \label{prpn:oscilation-estm}
Let $\Omega$ be a bounded domain in $\R^N, N\geq 2$. Let $u \in \smoo(\overline{\Omega})
\cap {\rm psh}(\Omega)$. Let $\omega$ be
a concave modulus of continuity that satisfies the condition~\eqref{eqn:mod-cont-growth-cond}.
Assume that \eqref{eqn:solid-avg-estm} holds true, where $\delta_0, \delta_1$, and
$C_0$ are as
introduced in Result~\ref{r:zeriahi-technical}. Suppose, furthermore, that there
exists a constant $C_1>0$ such that
\begin{equation}\label{eqn:mod_partial}
  |u(x)- u(\xi)| \leq C_1 \omega(\|x - \xi\|)  \quad \forall x \in \overline{\Omega}
  \text{ and }  \forall \xi \in \bdy \Omega.
\end{equation}
Then, there exist constants $C_2>0$, $B, C_3>1$, and $\eps_0>0$ such that $B \eps_0 < \delta_1$
and such that 
$$
  \osc_{\delta} u(x) \leq C_2 \omega(\delta) \quad \forall x \in \Omega_{C_3 \delta}
  \text{ and } \forall \delta \in (0, \eps_0).
$$
\end{proposition}

\begin{remark}\label{rem:power-type}
A power-like modulus of continuity is an example of a concave modulus of continuity
that satisfies the (somewhat technical) condition \eqref{eqn:mod-cont-growth-cond}. 
\end{remark}
\begin{proof}
Let $\delta_1, A^*,B$, and $C^*$ be as given by Result~\ref{r:zeriahi-technical},
where $B=A^*+1 >1$. Define $C_3:= 2A^*+1.$
Let us fix $\eps_0>0$ such that $B \eps_0 < \delta_1$. Also recall the definition of the
function
    $$
      h:\{(t, x) \in (0, \delta_1) \times \Omega: x \in \Omega_{(2A^*+1)t} \} \to \R,
      \text{ where }  h(t,x):= \frac{\osc_t u (x)}{\omega(t)}.
    $$
As $u \in \smoo(\overline{\Omega}; \R)$, clearly
\begin{equation} \label{eqn:global-osc-bd}
  \osc_t u(x) \leq M \quad \forall x \in \overline{\Omega} \text{ and } \forall t>0,
\end{equation}
where $M:= \sup\{|u(x_1)- u(x_2)|: x_1, x_2 \in \overline{\Omega}\} \in (0, \infty)$.
\smallskip

Now let $\delta \in (0, \eps_0)$
and $x \in \Omega_{C_3 \delta}$ be fixed, but arbitrarily chosen.
We can write 
$$
  (0, \eps_0) = \bigsqcup_{k=1}^\infty[\eps_0B^{-k}, \eps_0B^{-k+1}).
$$
We now define
\begin{align*}
  k(\delta) &:= \text{the unique $k\in \Z_+$ such that $\delta\in [\eps_0B^{-k}, \eps_0B^{-k+1})$}, \\
  \ell(\delta, x) &:= \max\{l\in \N: B^l(2A^*+1)\delta < \delta_{\Omega}(x)\}.
\end{align*}
Our analysis is divided into two cases:

\medskip
\noindent{\textbf{Case 1.} $\ell(\delta, x)\geq k(\delta)$.}
\smallskip

\noindent{By the definitions of $k(\delta)$ and $\ell(\delta, x)$,
\begin{align*}
  \eps_0 \leq B^{k(\delta)} \delta < B \eps_0  < \delta_1, \quad \text{ and} \\
  \delta_{\Omega}(x) > (2 A^* + 1) B^{\ell(\delta,x)} \delta  \geq  (2 A^* + 1) B^{k(\delta)} \delta.
\end{align*}
Thus, $(B^{k(\delta)}\delta, x) \in {\rm dom}(h)$. Therefore, by Result~\ref{r:zeriahi-technical}
we get
\[
  h(\delta, x) \leq h(B^{k(\delta)}\delta, x) + C^* 
  =\frac{\osc_{B^{k(\delta)}\delta} u (x)}{\omega(B^{k(\delta)}\delta)} + C^* 
  \leq \frac{M}{\omega(\eps_0)} + C^*,
\]
where the last inequality follows from \eqref{eqn:global-osc-bd} and the monotonicity of
$\omega$.
}

\medskip
\noindent{\textbf{Case 2.} $\ell(\delta, x) < k(\delta)$.}
\smallskip

\noindent{Again, by the definitions of $k(\delta)$ and $\ell(\delta, x)$,
\begin{align*}
  B^{\ell(\delta,x)}\delta < B^{k(\delta)} \delta < B \eps_0 < \delta_1, \quad  \text{ and }\\ 
  \delta_{\Omega}(x) > (2 A^* + 1) B^{\ell(\delta,x)} \delta.
\end{align*}
As we have fixed $x$ and $\delta$, let us write $\ell:=\ell(\delta,x)$ for simplicity of
notation. We have $(B^{\ell}\delta, x) \in {\rm dom}(h)$. So, by Result~\ref{r:zeriahi-technical},
\begin{equation} \label{eqn:osc-aux-bd}
  h(\delta, x) \leq h(B^{\ell}\delta, x) + C^*
  =\frac{\osc_{B^{\ell}\delta} u(x)}{\omega(B^{\ell}\delta)} + C^* .
\end{equation}

In order to bound the right hand side of
\eqref{eqn:osc-aux-bd} from above, consider $y_1, y_2 \in \overline{B^N}(x,
B^{\ell} \delta) $.
Let $\xi_x \in \bdy \Omega$ be such that $\delta_{\Omega}(x)= \|x - \xi_x\|$.
By the maximality of $\ell= \ell(\delta, x)$ we have 
$$
  \delta_{\Omega}(x) \leq (2 A^* + 1) B^{\ell+1} \delta.
$$
Therefore,
\begin{align}\label{eqn:aux-dist}
  \|y_j - \xi_x\|  &\leq \|y_j - x\| + \|x- \xi_x\| \notag \\
  &\leq B^{\ell} \delta + (2A^*+1)B^{\ell+1}\delta = K B^\ell \delta \quad \text{for } j = 1,2,
\end{align}
where $K= 1 + (2A^*+1) B$.
Now, by \eqref{eqn:mod_partial}, we have
\begin{equation}\label{eqn:closure-bdy-bd}
  |u(y_j)- u(\xi_x)| \leq C_1 \omega(\|y_j - \xi_x\|)  \quad \text{for } j=1,2.
\end{equation}
As $\omega$ is increasing, from \eqref{eqn:aux-dist}, \eqref{eqn:closure-bdy-bd},
and from the above upper bound for $\delta_{\Omega}(x)$, we compute:
\begin{align*}
  |u(y_1)- u(y_2)| &\leq 2|u(x)- u(\xi_x)| + \sum_{j=1}^2|u(y_j)- u(\xi_x)| \\
  &\leq 2C_1 \omega((2 A^* + 1) B^{\ell+1} \delta) + 2C_1 \omega(KB^{\ell}\delta) \\
  &\leq K_1 \omega(B^{\ell}\delta), \quad \forall y_1, y_2 \in \overline{B^N}(x, B^{\ell}\delta),
\end{align*}
where $K_1>0$ is a constant (which does not depend on $\ell$) obtained by appealing to the
sub-additivity of $\omega$. As $y_1, y_2\in \overline{B^N}(x, B^{\ell}\delta)$ were
chosen arbitrarily, combining the last estimate with \eqref{eqn:osc-aux-bd} gives
$$
  h(\delta, x) \leq K_1 + C^*.
$$}

From Case~1 and Case~2, the desired estimate is established.
\end{proof}

\begin{proposition}[cf.~{\cite[Theorem~3.2]{zeriahi:rmocsf20}}]\label{prpn:max_u-control}
Let $\Omega$ be a bounded domain in $\R^N, N\geq 2$. Let $u \in \smoo(\overline{\Omega})\cap {\rm sh}(\Omega)$. Let $\omega$ be
a concave modulus of continuity that satisfies the condition~\eqref{eqn:mod-cont-growth-cond}.
Assume that \eqref{eqn:solid-avg-estm} holds true, where $ \delta_0, \delta_1$, and
$C_0$ are as
introduced in Result~\ref{r:zeriahi-technical}. Suppose, furthermore, that there
exists $C_1>0$ such that
$$
  |u(x)- u(\xi)| \leq C_1 \omega(\|x - \xi\|)  \quad \forall x \in \overline{\Omega} \text{ and }
  \forall \xi \in \bdy \Omega.
$$
Then, there exist constants $C_2>0$, $B, C_3>1$, and $\eps_0>0$ such that $B \eps_0 < \delta_1$
and such that 
$$
  u_{\delta} (x) - u(x) \leq C_2 \omega(\delta) \quad \forall x \in \Omega_{C_3 \delta}
  \text{ and } \forall \delta \in (0, \eps_0).
$$
\end{proposition}

\begin{proof}
It is easy to see from the definition of $u_{\delta}$ that
$$
  u_{\delta}(y) - u(y) \leq \osc_{\delta}u(y) \quad \forall y \in \Omega_{\delta}
  \text{ and } \forall \delta \in (0, \delta_0]. 
$$
The result now follows immediately from Proposition~\ref{prpn:oscilation-estm}.
\end{proof}
\smallskip

\section{The proof of Theorem~\ref{th:gen_Lp-density}}\label{sec:gen_Lp_proof}
This section is dedicated to the proof of Theorem~\ref{th:gen_Lp-density}. As with the proofs of
Theorems~\ref{th:abstract} and~\ref{th:gen_cont-density}, this section will have a tripartite
division into subsections, for same reasons as for the latter proofs. As in those cases, the
most prominent reason is to highlight the fact that one can, from relatively simple considerations,
arrive at a strong indication of a modulus of continuity of the unique solution to the
Dirichlet problem $\eqtag{\leb{p}(\Omega)}{\smoo(\bdy\Omega)}$, $p>1$, on $\Omega$. That there
exists a unique solution will be given in the first subsection. For immediate reference:
\emph{$u$ will denote this unique solution.} 
\smallskip

Before we present the proof, we state a result that is relevant to the proof below.

\begin{result}[Guedj--Ko{\l}odziej--Zeriahi,
{\cite[Theorem~1.1]{guedjKolodziejZeriahi:HcsMAe08}}]\label{r:stab_GKZ}
Let $D$ be a bounded domain in $\Cn$, $n\geq 2$, and let $f\geq 0$ be a function of
class $\leb{p}(D)$, $p>1$. Let $q$ denote the conjugate exponent of $p$. Let $\varphi,
\psi: \overline{D}\to \R$ be two bounded measurable functions that are plurisubharmonic
on $D$ such that $(dd^c\varphi)^n = f\V_n$ on $D$ and 
$\varphi|_{\bdy{D}}\geq \psi|_{\bdy{D}}$. Fix $r\geq 1$. Then, for each $\gamma\in (0, r/(nq+r))$,
there exists a constant $C=C(\gamma, \|f\|_{\leb{p}(D)}) >0$ such that
\[
  \sup\nolimits_{D}(\psi-\varphi) \leq C\|(\psi-\varphi)_{+}\|^{\gamma}_{\leb{r}(D)}.
\]
\end{result}

\subsection{Auxiliary functions for estimating $\boldsymbol{u}$}\label{ssec:aux_Lp}
Let $\Psi\in \smoo(\overline{\Omega})\cap \psh$ denote the unique solution, guaranteed by
hypothesis, to the following
Dirichlet problem for the complex Monge--Amp{\`e}re equation:
\[
  \begin{array}{r l}
    (dd^c{U})^n &\mkern-9mu{= \V_n, \; 
    \text{ $U\in \smoo(\overline{\Omega})\cap {\sf psh}(\Omega)$},} \\
    U|_{\bdy\Omega} &\mkern-9mu{= -\|\bcdot\|^2,}
    \end{array}
\]    
and let $\comega$ denote a \emph{concave} modulus of continuity of $\Psi$. See Remark~\ref{rem:concave_mod} as to why a such a modulus of continuity exists.
Write $\rho:= \Psi + \|\bcdot\|^2$. Clearly, $\rho\in \smoo(\overline{\Omega})\cap
{\sf psh}(\Omega)$ and, by construction, $dd^c\rho \geq \omega_n$ in the sense of currents. From
Lemma~\ref{l:psh_peak} and the maximum principle, it follows that $\Omega = \{z\in
\overline{\Omega} : \rho(z)<0\}$. Thus, in view of
\cite[Remark~3.2]{baraccoKhanhPintonZampieri:HrscMAeLpd16}, the Dirichlet problem under
consideration has a unique solution $u$.
\smallskip

To examine $u$ more closely, we need to introduce some auxiliary functions. To this end, if
$D\varsubsetneq \C^n$, $n\geq 2$, is a bounded domain, $\psi\in \smoo(\bdy{D};\R)$, and 
$g$ is a non-negative function of class $\leb{p}(D)$, then let
\[
  u(D,\psi,g) := \text{the unique solution to the Dirichlet problem
                    $\eqtag{\leb{p}(D)}{\smoo(\bdy{D})}$ with data $(\psi,g)$} 
\]
\textbf{if} the triple $(D,\psi,g)$ admits a unique solution. For the Dirichlet problem under
consideration, let $R>0$ be so large that $\Omega\Subset \B^n(0,R)$ and define
\[
  f_R(z) := \begin{cases}
                f(z), &\text{if $z\in \Omega$}, \\
                0, &\text{if $z\in \B^n(0,R)\setminus \Omega$.}
                \end{cases}
\]
Write $u_1 := u(\B^n(0,R),0,f_{R})|_{\overline{\Omega}}$.
That $u(\B^n(0,R),0,f_{R})$ exists follows from
\cite[Chapter~3]{kolodziej:cMAe98}. Let us now write
\begin{align*}
    \ssol := u_1 + u_2 + u_3 &:= u_1 + u(\Omega, -u_1|_{\bdy\Omega},0) + u(\Omega,\phi,0), \\
    v &:= u_1 + u_2.
\end{align*}
Recall that $q$ is the conjugate exponent of $p$. By 
\cite[Main Theorem]{guedjKolodziejZeriahi:HcsMAe08}, $u_1\in \smoo^{0,\,s}(\overline{\Omega})$
for each $s\in (0, 2/(nq+1))$, or, equivalently, $u_1\in \smoo^{0,\,2s}(\overline{\Omega})$
for each $s\in (0, 1/(nq+1))$. For the moment, \textbf{fix} $s\in (0, 1/(nq+1))$. The
existence (and uniqueness) of $u_2$ and $u_3$ can be inferred from the following statements
about their regularity:
\begin{itemize}
  \item In view of the fact that $u_1\in \smoo^{0,\,2s}(\overline{\Omega})$, it follows from
  Theorem~\ref{th:gen_cont-density} that $u_2\in \smoo_{\comega^{s}}(\overline{\Omega})$.
  \item By Theorem~\ref{th:gen_cont-density}, $u_3\in
  \smoo_{\eta\circ (\comega^{1/2})}(\overline{\Omega})$.
\end{itemize}
Here, $\comega$ is the concave modulus of continuity mentioned at the beginning of this
section. That it suffices to consider this modulus of continuity when applying
Theorem~\ref{th:gen_cont-density}\,---\,i.e., to take $F_0\equiv 1$ to obtain
$\comega$\,---\,is justified by Proposition~\ref{prpn:indep}.
\smallskip

By \cite[Proposition~2.8]{bedford-taylor:dpcmae76}, $(dd^{c}\ssol)^n\geq f\V_n = (dd^{c}u)^n$.
As $f\geq 0$, $(dd^{c}u)^n\geq (dd^{c}u_3)^n$. By construction, $\ssol|_{\bdy\Omega} = 
u_3|_{\bdy\Omega} = \phi$. Thus, by the Comparison Principle (i.e.,
Result~\ref{r:comp-prin}), we have
\begin{equation}\label{eqn:comparisons}
  \ssol \leq u\leq u_3 \quad \text{on $\Omega$}.
\end{equation}

\subsection{An indication of a modulus of continuity of $\boldsymbol{u}$}
\label{ssec:indication_Lp}
This section represents a transitional step in the proof of
Theorem~\ref{th:gen_Lp-density} in which one of the conditions, stated for the function $u$,
appearing in Lemma~\ref{l:mod} (which will be used to derive a modulus of continuity
of $u$) is established. The following result is a key step in achieving this:

\begin{lemma}\label{l:modulus_Lp}
Let $\Omega$ have the properties stated in Theorem~\ref{th:gen_Lp-density} and let $\comega$,
$\eta$, and $p$ be as described therein. Let $u$ be the unique solution to
the Dirichlet problem $\eqtag{\leb{p}(\Omega)}{\smoo(\bdy\Omega)}$, $p>1$. Fix
$s\in (0, 1/(nq+1))$. Let $\omega^{(s)}$ be as described in Theorem~\ref{th:gen_Lp-density}.
Then, there exists a constant $K_1 = K_1(\phi,s) > 0$ such that
\begin{equation}\label{eqn:threshold_Lp}
  |u(z)-u(\zt)|\leq K_1\omega^{(s)}(\|z-\zt\|)
  \quad \forall z\in \overline{\Omega} \text{ and } \forall\zt\in \bdy\Omega.
\end{equation}
\end{lemma}
\begin{proof}
Fix $s\in (0, 1/(nq+1))$. From the information about $u_j$ obtained in
Section~\ref{ssec:aux_Lp}, there exist constants $C_j$, $j=1,2,3$, such that
\begin{align*}
  |u_1(z)-u_1(w)| &\leq C_1\|z-w\|^{2s}, \\
  |u_2(z)-u_2(w)| &\leq C_2\big(\comega(\|z-w\|)\big)^{s}, \\
  |u_3(z)-u_3(w)| &\leq C_3\,\eta\big((\comega(\|z-w\|))^{1/2}\big) 
  \quad \forall z, w\in \overline{\Omega}.
\end{align*}
Then, writing $K_1 := 3\max\{C_1, C_2, C_3\}$, it follows from the above estimates and
the description of $\omega^{(s)}$ that
\begin{align}
  \|\ssol(z) - \ssol(w)\| &\leq K_1\omega^{(s)}(\|z-w\|), \label{eqn:lower_mod} \\
  \|u_3(z) - u_3(w)\| &\leq K_1\omega^{(s)}(\|z-w\|),
  \quad \forall z,w \in \overline{\Omega}.  \label{eqn:upper_mod}
\end{align}
The result can now be deduced from the inequalities in \eqref{eqn:comparisons}. This can be
argued as in the proofs of Lemma~\ref{l:modulus} and~\ref{l:modulus_gen}\,---\,namely,
by comparing $(u(z)-u(\zt))$ with $(u_3(z)-u_3(\zt))$ when $u(z)\geq u(\zt)$, comparing
$(u(\zt)-u(z))$ with $(\ssol(\zt)-\ssol(z))$ when $u(\zt)\geq u(z)$, and using the
estimates \eqref{eqn:upper_mod} or \eqref{eqn:lower_mod} as applicable. We skip
the easy intermediate steps. 
\end{proof}

The result that we need, which will be one of two conditions needed to obtain a modulus of
continuity of $u$, is as follows:

\begin{lemma}\label{l:mod-cont_condn-1}
Let $\Omega\varsubsetneq \Cn$ and the data for the Dirichlet problem
$\eqtag{\leb{p}(\Omega)}{\smoo(\bdy\Omega)}$ be as
described in Theorem~\ref{th:gen_Lp-density} and let $u$ be the unique solution to this
problem. Then, there exists a constant $\delta_1>0$ and, for $s\in (0, 1/(nq+1))$, there
exists a constant $K_2 = K_2(\phi,s) > 0$ such that $K_2\geq K_1$ (where $K_1>0$ is
as given by Lemma~\ref{l:modulus_Lp}) and such that
\[
  |u(z)-u(w)|\leq K_2\omega^{(s)}(\delta)
  \quad \forall z, w\in \Omega\setminus \Omega_{\delta} \text{ such that }
  \|z-w\|\leq \delta  
\]
for every $\delta\in (0,\delta_1]$.
\end{lemma}

The above lemma is an easy consequence of the inequality \eqref{eqn:threshold_Lp}, so we
shall skip its proof.
\smallskip

Finally, we present a result that will be important to the final step of our proof and which
is a consequence of Lemma~\ref{l:mod-cont_condn-1}.

\begin{lemma}\label{l:averages}
Let $\Omega\varsubsetneq \Cn$ and the data for the Dirichlet problem
$\eqtag{\leb{p}(\Omega)}{\smoo(\bdy\Omega)}$ be as
described in Theorem~\ref{th:gen_Lp-density} and let $u$ be the unique solution to this
problem. Fixing $s\in (0, 1/(nq+1))$,
let $K_2 > 0$ be as given by Lemma~\ref{l:mod-cont_condn-1}. Then, there exists a constant
$\delta^*_{1} > 0$ depending only on $\Omega$ and a constant
$K_3 > 0$, where $K_3 > K_2$, such that $\Omega_{\delta^*_{1}}\neq \emptyset$ and
\begin{align*}
    u_{\delta/2} &\leq u + K_3\omega^{(s)}(\delta) \quad \text{on $\bdy\Omega_{\delta}$}, \\
    v_{\delta/2} &\leq v + K_3\omega^{(s)}(\delta) \quad \text{on $\Omega_{\delta}$}, \\
    (u_3)_{\delta/2} &\leq u_3 + K_3\omega^{(s)}(\delta) \quad \text{on $\Omega_{\delta}$},
\end{align*}
for every $\delta\in (0,\delta^*_{1}]$.
\end{lemma}
\begin{proof}
Let $\delta^*_{1}>0$ be so small that $\Omega_{\delta^*_{1}}\neq \emptyset$ and
if $\delta_{\Omega}(z)\in (0,\delta^*_{1}]$ then
$\overline{\B^n}(z, \delta_{\Omega}(z)/2)\subset \Omega\setminus \Omega_{\delta_1/2}$, where
$\delta_1>0$ is as given by Lemma~\ref{l:mod-cont_condn-1}. Now, fix a $\delta\in 
(0,\delta^*_{1}]$ and pick a $z\in \bdy\Omega_{\delta}$. Then, clearly:
\[
  z\in \Omega\setminus \Omega_{2\delta} \quad\text{and}
  \quad \overline{\B^n}(z,\delta/2)\subset \Omega\setminus \Omega_{2\delta}.
\]
By our choice of $\delta^*_{1}$, $2\delta\leq \delta_1$. Thus, by 
Lemma~\ref{l:mod-cont_condn-1}
\begin{equation}\label{eqn:small_ball_est}
  |u(z)-u(w)|\leq K_2\omega^{(s)}(2\delta) \leq 2K_2\omega^{(s)}(\delta)
  \quad \forall w\in \overline{\B^n}(z,\delta/2).
\end{equation}
The second equality is due to the fact that as $\omega^{(s)}$ is concave on $[0, \infty)$ and
satisfies $\omega^{(s)}(0)=0$, it is subadditive.
As $\overline{\B^n}(z,\delta/2)$ is compact and $u$ is continuous, there exists
a point $w_z\in \overline{\B^n}(z,\delta/2)$ such that
\[
  u_{\delta/2}(z) := \!\!\sup_{w\in \overline{\B^n}(z,\delta/2)}u(w) = u(w_z).
\]
Then, combining the above with \eqref{eqn:small_ball_est}, and considering that
$z\in \bdy\Omega_{\delta}$ was chosen arbitrarily, we get
\[
  u_{\delta/2} \leq u + 2K_2\omega^{(s)}(\delta) \quad \text{on $\bdy\Omega_{\delta}$},
\]
and this holds true for any $\delta\in (0, \delta^*_{1}]$. Writing $K_3 := 2K_2$, the
first inequality follows.
\smallskip

The next two inequalities follow easily from the fact that as $K_3 > K_2\geq K_1$, 
$K_3\omega^{(s)}$ is a modulus of continuity of $v$ and $u_3$.
\end{proof}
\smallskip

\subsection{Completing the proof}
In view of Lemma~\ref{l:mod} and Lemma~\ref{l:mod-cont_condn-1}, it is natural to work towards
the following
\medskip

\noindent{\textbf{Goal.} \emph{With the data for the Dirichlet problem
$\eqtag{\leb{p}(\Omega)}{\smoo(\bdy\Omega)}$ as described in Theorem~\ref{th:gen_Lp-density},
and $u$ the unique solution to this problem, to show that there exists a constant $M>1$ and,
fixing $s\in (0, 1/(nq+1))$, a constant $C = C(s)>0$ such that
\[
  \sup\nolimits_{\Omega_{M\delta}}(u_{\delta}-u) \leq C\widehat{{\omega\,}} (\delta)
\]
where $\widehat{{\omega\,}}$ is, like $\omega^{(s)}$, a power-type modulus of continuity
and $\widehat{{\omega\,}} > \omega^{(s)}$
for all $\delta>0$ sufficiently small.}}
\smallskip

\begin{remark}
The need for a power-type modulus of continuity is a technical necessity that may not be
evident at this stage, but the discussion in Section~\ref{ssec:meta} is the reason for the
selection of $\omega^{(s)}$ in the upper bounds established in Section~\ref{ssec:indication_Lp}. 
\end{remark}

Pick $\delta\in (0, \delta^*_{1}]$, where $\delta^*_{1} >0$ is as given by
Lemma~\ref{l:averages}. Next, \textbf{fix} $s\in (0, 1/(nq+1))$ and $\eps\in (0,1)$. For
simplicity of notation, denote the constant $K_3$ given by Lemma~\ref{l:averages} by $K$,
and recall
\[
  \nu(p) := 1/(nq+1).
\]
Since $\wt{u}_{\delta/2}\leq u_{\delta/2}$ on
$\overline{\Omega_{\delta}}$, we can, due to the first estimate provided by
Lemma~\ref{l:averages}, appeal to Result~\ref{r:stab_GKZ} by taking $r=1$, $D = \Omega_{\delta}$,
$\varphi = u|_{\overline{\Omega_{\delta} }}$, and
$\psi = \wt{u}_{\delta/2}-K\omega^{(s)}(\delta)$, to get
\begin{align}
    \sup\nolimits_{\Omega_{\delta}}(\wt{u}_{\delta/2}-u) &\leq
    C\|(\wt{u}_{\delta/2}-K\omega^{(s)}(\delta)-u)_+\|^{(1-\eps)\nu(p)}_{\leb{1}(\Omega_{\delta})}
    + K\omega^{(s)}(\delta) \notag \\
    &\leq C\|\wt{u}_{\delta/2}-u\|^{(1-\eps)\nu(p)}_{\leb{1}(\Omega_{\delta})} + K\omega^{(s)}(\delta) \quad \forall \delta\in (0, \delta_1]
    \label{eqn:L1-bound_1}
\end{align}
for some $C>0$ (where $0<\eps <1$).
Given the above goal, \eqref{eqn:L1-bound_1} might provide the reader a
rationale for the main proposition of this section. However, to prove this
proposition\,---\,i.e., Proposition~\ref{prpn:L1-bound_2}\,---\,we need to introduce some
auxiliary objects. First, define
$\wt{U}^{\delta}: \Omega\to \R$ as
\[
  \wt{U}^{\delta}(z) := \begin{cases}
                            \max\{\wt{u}_{\delta/2}(z) - 6K\omega^{(s)}(\delta), u(z)\},
                            &\text{if $z\in \Omega_{\delta}$},\\
                            u(z), &\text{if $z\in \Omega\setminus \Omega_{\delta}$}.
                            \end{cases}
\]
As $\omega^{(s)}(\delta)>0$, by the first estimate provided by
Lemma~\ref{l:averages} we have 
$$
  \wt{u}_{\delta/2}-  6K\omega^{(s)}(\delta) \leq u_{\delta/2} - 6K\omega^{(s)}(\delta) \leq u
  \quad \text{on } \bdy \Omega_{\delta},
$$
where the first inequality follows from the definitions of $\wt{u}_{\delta/2}$ and $u_{\delta/2}$.
Thus, $\wt{U}^{\delta}\in {\sf psh}(\Omega)$\,---\,see
\cite[Corollary~2.9.15]{klimek:pp91}, for instance. Next, define
$h^{\delta} := 2v  + u_3 + 4K\omega^{(s)}(\delta): \Omega\to \R$.
Finally, for each $w\in \B^n(0,\delta/2)$, define
\[
  D_{w,\,\delta} := \{z\in \Omega: h^{\delta}(z+w) < u(z+w)\}.
\]

For simplicity of notation, let us leave implicit the dependence of $h^{\delta}$ and
$D_{w,\,\delta}$ on $\delta$ and write them as $h$ and $D_w$, respectively. We require the
following technical, but essentially easy, result:

\begin{lemma}\label{l:technical}
Let $s\in (0, 1/(nq+1))$ and $\delta\in (0,\delta^*_{1}]$ (where $\delta^*_{1} > 0$
is as given by Lemma~\ref{l:averages}) be fixed.
Let $\open(\delta) := \{z\in \Omega_{\delta}: u(z) < \wt{U}^{\delta}(z)\}$. Then:
\begin{enumerate}[leftmargin=25pt]
  \item[$(a)$] We have the inclusions
  \[
    \open(\delta)
    \subseteq \Omega_{\delta}\cap \{z\in \Omega: u(z) < u_{\delta/2}(z) - 6K\omega^{(s)}(\delta)\}
    \subseteq \Omega_{\delta}\cap \{z\in \Omega: v(z)  < -5K\omega^{(s)}(\delta)\}.
  \]
  \item[$(b)$] For each $w\in \B^n(0,\delta/2)$, we have $\open(\delta) \subseteq D_w\subseteq
  \Omega_{\delta}$.
\end{enumerate}
\end{lemma}
\begin{proof}
The proof of $(a)$ is a straightforward calculation relying on the definition of
$\wt{U}^{\delta}$, the last two estimates provided by Lemma~\ref{l:averages},
and on the inequalities in \eqref{eqn:comparisons}. We will
skip this part of the proof.
\smallskip

We now prove $(b)$. Fix $w \in \B^n(0, \delta/2)$.
We prove the two desired set-inclusions in the following two parts.
\medskip

\noindent{\textbf{Part 1.} \emph{Showing that $\open(\delta) \subseteq D_w$}}
\smallskip

\noindent{Let $z \in \open(\delta)$. Then $z \in \Omega_{\delta}$ and by $(a)$,
$v(z) < -5K \omega^{(s)}(\delta)$. We now have the following chain of inequalities:
\begin{align*}
  h(z+w) &= 2 v(z+w) + u_3(z+w) + 4K \omega^{(s)}(\delta) \\
         &= v(z+w) + \ssol(z+w) + 4K \omega^{(s)}(\delta) \\
         &\leq v(z+w) + u(z + w) + 4K \omega^{(s)}(\delta) \qquad &&[\,\text{by \eqref{eqn:comparisons}}\,] \\
         &\leq v(z) + K \omega^{(s)}(\delta) + u(z+w)+ 4K \omega^{(s)}(\delta) \qquad &&[\,\text{by Lemma~\ref{l:averages}}\,]\\
         &< u(z+w) \qquad &&[\,\text{since } v(z) < -5K \omega^{(s)}(\delta)\,].
\end{align*}
This proves that $z \in D_z$.
As $z\in \open(\delta)$ was arbitrarily chosen, $\open(\delta)\subseteq D_w$}.
\medskip\pagebreak

\noindent{\textbf{Part 2.} \emph{Showing that $D_w \subseteq \Omega_{\delta}$}}
\smallskip

\noindent{Let $z \in D_w$:
i.e., $z$ satisfies $2v(z+w) + u_3(z+w) + 4K\omega^{(s)}(\delta)=h(z+w)< u(z+w)$.
Since $(z+w)\in \Omega$ (recall that $w\in \B^n(0,\delta/2)$),
and $u \leq u_3$ (by \eqref{eqn:comparisons}), the previous inequality gives
\begin{equation}\label{eqn:v_aux-estm1}
  v(z+w) < -2K \omega^{(s)}(\delta).
\end{equation}
Recall from Section~\ref{ssec:aux_Lp} that $v= u_1 + u(\Omega, -u_1|_{\bdy\Omega},0)$.
In particular, $v|_{\bdy \Omega}=0$ and hence, by the maximum principle, $v \leq 0$ on $\Omega$. Let $\xi_z \in \bdy \Omega$ be
a point such that $\delta_{\Omega}(z)=\|z - \xi_z\|$.
As $v \in \smoo_{\omega^{(s)}}(\Omegabar)$, raising the value of $K>0$ if needed, we have
\begin{align}\label{eqn:v_aux-estm2}
  -v(z)=|v(z)| =|v(z) - v(\xi_z)|  &\leq K \omega^{(s)}(\delta_{\Omega}(z)), \quad \text{and} \notag \\
  v(z) - v(z+w) &\leq |v(z)- v(z + w)| \notag \\
                &\leq K  \omega^{(s)}(\|w\|) \leq K  \omega^{(s)}(\delta).
\end{align}
The last inequality holds because $w \in \B^n(0, \delta/2)$ and $\omega^{(s)}$ is an
increasing function. Thus,
\begin{align*}
  -K \omega^{(s)}(\delta_{\Omega}(z)) \leq v(z) &\leq v(z+w) + K  \omega^{(s)}(\delta)
                                                            \qquad &&[\,\text{by }\eqref{eqn:v_aux-estm2}\,] \\
                                                &< -K \omega^{(s)}(\delta) \qquad &&[\,\text{by } \eqref{eqn:v_aux-estm1}\,].
\end{align*}
The above chain of inequalities gives
\begin{align*}
  \omega^{(s)}(\delta_{\Omega}(z)) > \omega^{(s)}(\delta)
  \text{ which implies } \ \delta_{\Omega}(w) > \delta,
\end{align*}
as $\omega^{(s)}$ is increasing. Hence, $z \in \Omega_{\delta}$. As $z\in D_w$ was
arbitrarily chosen, $D_w\in \Omega_{\delta}$.}
\end{proof}

With these auxiliary results established, we can state and prove the main proposition of this
section. We must point out that the present strategy goes back to
\cite{guedjKolodziejZeriahi:HcsMAe08} by Guedj \emph{et al}. Use of the
Poisson--Jensen identity for the estimates needed in the proof below (where we \emph{do not}
assume the $\laplc{u}$ has finite mass) was, to the
best of our knowledge, first made in \cite{hongThuy:HcscMAenspd18} by
Hong--Thuy\,---\,although this approach requires \emph{considerable} adaptation under the present
assumptions.

\begin{proposition}\label{prpn:L1-bound_2}
Let $\Omega\varsubsetneq \Cn$ and the data for the Dirichlet problem
$\eqtag{\leb{p}(\Omega)}{\smoo(\bdy\Omega)}$ be as
described in Theorem~\ref{th:gen_Lp-density}, and let $u$ be the unique solution to this
problem. There exists a constant $\delta^* > 0$ such that $\Omega_{\delta^*}\neq \emptyset$
and such that, for each $s\in (1, 1/(nq+1))$, there exists a constant $C > 0$  such that
\[
  \|\wt{u}_{\delta/2}-u\|_{\leb{1}(\Omega_{\delta})} \leq C\omega^{(s)}(\delta).
\]
for every $\delta\in (0, \delta^*]$.
\end{proposition}
\begin{proof}
Take $\delta^* = \delta^*_{1}$, where $\delta^*_{1} > 0$ is as given by Lemma~\ref{l:averages}.
In the following proof, the quantity $C$ will denote a positive constant whose value may vary
from line to line but is independent of $z\in \Omega$ and of the
parameter $\delta\in (0, \delta^*]$.
By definition of $\wt{U}^{\delta}$,
\[
  \Omega_{\delta} = \open(\delta)\cup \{z\in \Omega_{\delta}:
  u(z) = \wt{U}^{\delta}(z)\}.
\]
Therefore
\begin{align}
      \|\wt{u}_{\delta/2}-u\|_{\leb{1}(\Omega_{\delta})}
  &= \int_{\open(\delta)}(\wt{u}_{\delta/2}(z)-u(z))\,dV(z)
        + \int_{\Omega_{\delta}\cap \{\wt{U}^{\delta}=U\}}(\wt{u}_{\delta/2}(z)-u(z))\,dV(z)
        \notag \\
  &\leq \int_{\open(\delta)}(\wt{u}_{\delta/2}(z)-u(z))\,dV(z)
        + 6K\omega^{(s)}(\delta){\rm Vol}(\Omega). \label{eqn:L1-bound_2}   
\end{align}
The inequality \eqref{eqn:L1-bound_2} follows from the definition of $\wt{U}^{\delta}$.
We see from \eqref{eqn:L1-bound_2} that it suffices to estimate the first integral on the
right-hand side of \eqref{eqn:L1-bound_2}. In what follows, we will freely make affine
(in particular, translational) changes of variable without any comment.
By Lemma~\ref{l:P-J}, we have (where $C_n$ is as explained in that lemma)
\begin{align}
  \int_{\open(\delta)}(\wt{u}_{\delta/2}(z)-u(z))\,dV(z)
  &= C_n\int_{0}^{\delta/2}t^{1-2n}\int_{\B^n(0,t)}\int_{\open(\delta)+w}d(\laplc{u})\,dV(w)\,dt
  \notag \\
  &= C_n\int_{0}^{\delta/2}t^{1-2n}\int_{\B^n(0,t)}\int_{\open(\delta)}
  d(\laplc{u(\bcdot+w)})\,dV(w)\,dt \notag \\
  &\leq C_n\int_{0}^{\delta/2}t^{1-2n}\int_{\B^n(0,t)}\int_{D_w}
  d(\laplc{u(\bcdot+w)})\,dV(w)\,dt. \label{eqn:L1-bound_3}
\end{align}
The inequality \eqref{eqn:L1-bound_3} is a consequence of the first set-inclusion in
part~(b) of Lemma~\ref{l:technical} since $w\in \B^n(0,t)$ and $t\in (0,\delta/2)$.
Fix a $w\in \B^n(0,t)$ for some $t\in (0,\delta/2)$. By the definition of $D_w$, we have
\begin{itemize}
  \item $u(\bcdot+w)|_{\bdy{D_w}} = h(\bcdot+w)|_{\bdy{D_w}}$, and
  \item $u(\bcdot+w) > h(\bcdot+w)$ on $D_w$.
\end{itemize}
By the Comparison Principle for Riesz masses\,---\,i.e.,
Proposition~\ref{prpn:Riesz_comp}\,---\,combined with \eqref{eqn:L1-bound_3}, we have the following chain of inequalities:
\begin{align}
  \int_{\open(\delta)}(\wt{u}_{\delta/2}(z)-u(z))\,dV(z)
  &\leq C_n\int_{0}^{\delta/2}t^{1-2n}\int_{\B^n(0,t)}\int_{D_w}
  d(\laplc{h(\bcdot+w)})\,dV(w)\,dt \notag \\
  &\leq C_n\int_{0}^{\delta/2}t^{1-2n}\int_{\B^n(0,t)}\int_{\Omega_{\delta}}
  d(\laplc{h(\bcdot+w)})\,dV(w)\,dt \notag \\
  &= C_n\int_{0}^{\delta/2}t^{1-2n}\int_{\B^n(0,t)}\int_{\Omega_{\delta}+w}
  d(\laplc{h})\,dV(w)\,dt \notag \\
  &= \int_{\Omega_{\delta}}(\wt{h}_{\delta/2}(z)-h(z))\,dV(z). \label{eqn:L1-bound_4}
\end{align}
The second inequality is a consequence of the second set-inclusion in part~$(b)$ of
Lemma~\ref{l:technical}. The second equality above follows from an application of Lemma~\ref{l:P-J}.
Now, in view of the
expression for $h$ and the last two estimates in Lemma~\ref{l:averages}, the estimate
\eqref{eqn:L1-bound_4} implies
\[
  \int_{\open(\delta)}(\wt{u}_{\delta/2}(z)-u(z))\,dV(z)
  \leq C\omega^{(s)}(\delta) 
\]
for every $\delta\in (0,\delta^*]$.
Combining the above with \eqref{eqn:L1-bound_2}, we have
\[
  \|\wt{u}_{\delta/2}-u\|_{\leb{1}(\Omega_{\delta})}\leq C\omega^{(s)}(\delta)
\]
for every $\delta\in (0,\delta^*]$ and $s\in (0,1/(nq+1))$.
\end{proof}

Having established this proposition, we are now in a position to complete the proof. As in the
proof of the above proposition, $C$ will denote a positive constant whose value may vary
from line to line but is independent of $z\in \Omega$ and of the parameter 
$\delta$. Since $(1-\eps)\nu(p) < 1$, by Proposition~\ref{prpn:L1-bound_2} and
\eqref{eqn:L1-bound_1} we get
\begin{equation}\label{eqn:L1-bound_5}
  \sup\nolimits_{\Omega_{\delta}}(\wt{u}_{\delta/2}-u) \leq 
  C(\omega^{(s)}(\delta))^{(1-\eps)\nu(p)} \quad \forall \delta \in 
  \big(0, \min\{\delta^*, (\omega^{(s)})^{-1}\{1\}\}\big)
\end{equation}
(where $\delta^*$ is as given by Proposition~\ref{prpn:L1-bound_2}). We now need to
bridge the gap between the above estimate and the goal stated at the beginning of this
section. This is where Section~\ref{sec:loc-avg_subh} is relevant. To this end,
let $\Lambda_{\delta}u$ be as introduced in Section~\ref{sec:loc-avg_subh}, viewing
$\C^n$ as $\R^{2n}$. Then, it follows from the subharmonicity of $u$ that 
\[
  \Lambda_{\delta/2}u \leq \wt{u}_{\delta/2} \quad \text{on $\Omega_{\delta}$}
\]
whenever $\delta>0$ is so small that $\Omega_{\delta}\neq \emptyset$. Thus, in view of
\eqref{eqn:L1-bound_5}, we have
\begin{equation}\label{eqn:L1-bound_6}
  \sup\nolimits_{\Omega_{\delta}}(\Lambda_{\delta/2}u-u) \leq 
  C(\omega^{(s)}(\delta))^{(1-\eps)\nu(p)} \quad \forall \delta \in 
  \big(0, \min\{\delta^*, (\omega^{(s)})^{-1}\{1\}\}\big).
\end{equation}
As $\omega^{(s)}$ is a power-like modulus of continuity, it is immediate that
$(\omega^{(s)}(\bcdot))^{(1-\eps)\nu(p)}$ is a power-like modulus of continuity, since
$(1-\eps)\nu(p) \in (0,1)$. Thus, by definition, there exists a constant
$A > 0$ such that
\begin{equation}\label{eqn:omega_nice}
  \limsup_{x\to 0^+}\frac{(\omega^{(s)}(Ax))^{(1-\eps)\nu(p)}}
  {A(\omega^{(s)}(x))^{(1-\eps)\nu(p)}} < \frac{1}{4n}.
\end{equation}
Since $\omega^{(s)} < (\omega^{(s)}(\bcdot))^{(1-\eps)\nu(p)}$ on
$\big(0, (\omega^{(s)})^{-1}\{1\}\}\big)$ and as $\Omega$ is bounded, if follows from
Lemma~\ref{l:modulus_Lp} and \eqref{eqn:omega_nice} that the hypothesis of
Proposition~\ref{prpn:max_u-control} is satisfied when $\omega = 
(\omega^{(s)}(\bcdot))^{(1-\eps)\nu(p)}$. In view of \eqref{eqn:L1-bound_6},
Proposition~\ref{prpn:max_u-control} gives us constants $\delta_2>0$ and $M>1$ (which is
the constant $C_3$ in the statement of this proposition) such that
\[
  \sup\nolimits_{\Omega_{M\delta}}(u_{\delta} - u) \leq 
  C(\omega^{(s)}(\delta))^{(1-\eps)\nu(p)}
\]
for every $\delta\in (0,\delta_2]$. From this, Lemma~\ref{l:mod-cont_condn-1} (with
$\omega^{(s)}$ replaced by $\omega^{(s)}(\delta))^{(1-\eps)\nu(p)}$ exactly as in the case of Lemma~\ref{l:modulus_Lp}, as discussed right after \eqref{eqn:omega_nice}),
and Lemma~\ref{l:mod}, the theorem follows.
\smallskip

\section{The proofs of Theorems~\ref{th:real-ana_H-reg} and~\ref{th:real-ana_H-reg-2}}
\label{sec:real-ana}
Note how the proofs in this section make use of the theorems in Section~\ref{ssec:meta}.

\begin{proof}[The proof of Theorem~\ref{th:real-ana_H-reg}]
It follows from Lemma~\ref{l:real-ana_aux} and
Proposition~\ref{prpn:good_psh} that there exist constants $K>1$ and $N\geq 2$, and for each $\xi\in
\bdy\Omega$, a function $\varphi_{\xi}\in \smoo(\overline{\Omega})\cap
{\sf psh}(\Omega)$, such that
\[
  -K\|z-\xi\|^{1/2}\leq \varphi_{\xi}(z)\leq -\|z-\xi\|^{N/2} \quad
  \forall z\in \overline{\Omega}. 
\]
Thus, $\Omega$ satisfies the conditions stated in
Theorem~\ref{th:abstract} with
\[
  \omega := K(\bcdot)^{1/2} \quad\text{and} \quad
  \varkappa := (\bcdot)^{N/2}.
\]
Therefore, as stated at the beginning of Section~\ref{ssec:meta} in 
$(\bullet)$ (and justified at the beginning of
Section~\ref{sec:abs_proof}), $\Omega$ admits a unique solution to the Dirichlet
problem $\eqtag{\smoo(\overline{\Omega})}{\smoo^{1,1}(\bdy\Omega)}$ for all admissible data.
Clearly, $1\in \mathscr{I}_{\Omega}$. So, if we consider the model Dirichlet problem
\eqref{eqn:model}, the data for this problem satisfy the conditions stated in
Theorem~\ref{th:abstract} with $t_0=1$. By this theorem\,---\,with $U$ denoting the unique
solution of \eqref{eqn:model}\,---\,$U\in \smoo^{0,\,1/N}(\overline{\Omega})$.
\smallskip

By the discussion in the last paragraph, $\Omega$ satisfies the condition stated in
Theorem~\ref{th:gen_cont-density} and, in the notation of Theorem~\ref{th:gen_cont-density},
$\comega$ is some scaling of the function $(\bcdot)^{1/N}$ (to deduce which, owing to
Proposition~\ref{prpn:indep}, it suffices to consider the Dirichlet problem \eqref{eqn:model}).
To check whether the data $(\phi,f)$ satisfy the conditions of
Theorem~\ref{th:gen_cont-density}, we need to consider two cases. 

\medskip
\noindent{\textbf{Case 1.} $\beta\geq \alpha/2N$.}
\smallskip

\noindent{As $\Omega$ is bounded, $f^{1/n}\in \smoo^{0,\,\alpha/2N}(\overline{\Omega}; [0,\infty))$.
We can take $\eta = (\bcdot)^{\alpha}$; we see that the data $(\phi,f)$ satisfy the conditions
of Theorem~\ref{th:gen_cont-density}.}

\medskip
\noindent{\textbf{Case 2.} $\beta < \alpha/2N$.}
\smallskip

\noindent{In this case, we have $0 < 2N\beta < \alpha\leq 1$. Thus, as $\bdy\Omega$ is bounded,
$\phi\in \smoo^{0,\,2N\beta}(\bdy\Omega)$. We can take $\eta = (\bcdot)^{2N\beta}$; we see that
the data $(\phi,f)$ satisfy the conditions of Theorem~\ref{th:gen_cont-density}.}
\smallskip

In either case, we may apply Theorem~\ref{th:gen_cont-density} (together with the statement
$(\bullet)$ at the beginning of Section~\ref{ssec:meta})
to deduce that the solution of the
given Dirichlet problem is H{\"o}lder continuous.
\end{proof}

Next, we give

\begin{proof}[The proof of Theorem~\ref{th:real-ana_H-reg-2}]
Since large parts of this proof involve arguments in common with the proof of
Theorem~\ref{th:real-ana_H-reg}, we shall be brief. Note, firstly, that the first paragraph
of the proof of Theorem~\ref{th:real-ana_H-reg} establishes that $\Omega$ satisfies the hypothesis
of Theorem~\ref{th:gen_Lp-density}. Therefore, as stated at the
beginning of Section~\ref{ssec:meta} in $(\bullet)$, the Dirichlet problem under consideration
has a unique solution.
\smallskip

Next, we need to determine $\comega$, where $\comega$ is as in the hypothesis of
Theorem~\ref{th:gen_Lp-density}. To do so, we consider the model Dirichlet problem
\eqref{eqn:model} (it suffices to consider this owing to Proposition~\ref{prpn:indep}).
Due to the relevance of Lemma~\ref{l:real-ana_aux} and Proposition~\ref{prpn:good_psh} in
determining a modulus of continuity of the solution to \eqref{eqn:model}, the argument in
the first two paragraphs of the proof of Theorem~\ref{th:real-ana_H-reg} shows that $\comega$
is some scaling of the function $(\bcdot)^{1/N}$, where $N$ is the constant introduced by
Proposition~\ref{prpn:good_psh}.
By Lemma~\ref{l:real-ana_aux}, $N\geq 2$.  
\smallskip

Recall that $\nu(p) = 1/(nq+1)$.
Let us fix an $s\in (0,\nu(p))$ and $\eps\in (0,1)$. Now, if $\omega$ is \emph{any}
concave modulus of continuity and
$C>0$ is some constant, then a function $g\in \smoo_{\omega}(\overline{\Omega})$ if and only
if $g\in \smoo_{C\omega}(\overline{\Omega})$. From this observation
and from the \emph{proof} of Theorem~\ref{th:gen_Lp-density}, it follows
that: 
\begin{itemize}
  \item[$(\blacktriangle)$] Given the data in Theorem~\ref{th:gen_Lp-density} and any three
  constants $C_1, C_2, C_3>0$, any power-like modulus of continuity that dominates
  \[
    \max\{C_1\eta\circ (\comega^{1/2}),\,C_2\,\comega^{s},\,C_3(\bcdot)^{2s}\}
  \]
  is a modulus of continuity of the unique solution to the Dirichlet problem considered in
  Theorem~\ref{th:gen_Lp-density}.
\end{itemize}
In the present case, $\eta$ is some scaling of the function $(\bcdot)^\alpha$. Recall that 
$N\geq 2$ and $0<s<1/2$. Then, in view of $(\blacktriangle)$ and the fact that for any $\tau\in (0,1)$, the
function $(\bcdot)^{\tau}$ is a power-like modulus of continuity, Theorem~\ref{th:gen_Lp-density}
implies that the solution to the Dirichlet problem under consideration is in
$\smoo^{0,\,t}(\overline{\Omega})$, where
\[
   t = \min\{\alpha\nu(p)\,(1-\eps)/2N,\,s\nu(p)\,(1-\eps)/N\}
\]
(for any $s\in (0,\nu(p))$ and $\eps\in (0,1)$). Hence, the solution is H{\"o}lder
continuous.
\end{proof}

\section{The proofs of Theorems~\ref{th:lincvx_H-est} and~\ref{th:lincvx_H-est-2}}
\label{sec:lincvx}
As in Section~\ref{sec:real-ana}, the proofs in this section make use of the theorems in Section~\ref{ssec:meta}.

\begin{proof}[The proof of Theorem~\ref{th:lincvx_H-est}]
If $M=2$, then $\Omega$ is strongly pseudoconvex, in which case the result is well-known.
Thus, in what follows, we will assume that $M>2$. By hypothesis, $\Omega$ is weakly
pseudoconvex; thus, by definition $\tau_1(p)\in 2\Z_+$ for every $p\in \bdy\Omega$. Therefore
$M\geq 4$. It follows from the definitions that:
\begin{itemize}
  \item[$(\blacklozenge)$] For any $\lambda>1$, if ${\sf Dil}_{\lambda}: \Cn\ni z\longmapsto
  \lambda^{-1}z$ and $D_{\lambda} := {\sf Dil}_{\lambda}(\Omega)$, then the D'Angelo $1$-type
  of each point in $\bdy{D_{\lambda}}$ is no greater than $M$.
\end{itemize}
Fix an $\eta\in [1/2,1)$. It follows from Lemma~\ref{l:lincvx_aux} and
Proposition~\ref{prpn:good_psh} that there exists a constant $K>1$ and, for each $\xi\in
\bdy\Omega$, a function $\varphi_{\xi}\in \smoo(\overline{\Omega})\cap
{\sf psh}(\Omega)$, such that
\begin{equation} \label{eqn:good-est_appl}
  -K\|z-\xi\|^{\eta}\leq \varphi_{\xi}(z)\leq -\|z-\xi\|^{M\eta} \quad
  \forall z\in \overline{\Omega}. 
\end{equation}
The explicit value of the exponent in the second inequality above follows from $(\blacklozenge)$,
the sentence immediately following \eqref{eqn:phi-xi_est}, and the calculations under
\emph{Case~2} in the proof of Proposition~\ref{prpn:good_psh}.%
\smallskip

Owing to \eqref{eqn:good-est_appl}, $\Omega$ satisfies the conditions stated in
Theorem~\ref{th:abstract} with
\[
  \omega = K(\bcdot)^{\eta} \quad\text{and} \quad
  \varkappa = (\bcdot)^{M\eta}.
\]
Therefore, as stated at the beginning of Section~\ref{ssec:meta} in $(\bullet)$ 
(and justified at the beginning of Section~\ref{sec:abs_proof}),
$\Omega$ admits a unique solution to the Dirichlet
problem $\eqtag{\smoo(\overline{\Omega})}{\smoo^{1,1}(\bdy\Omega)}$ for all admissible data.
Observe that $2\in \mathscr{I}_{\Omega}$; this is due to the fact that as $\eta\in [1/2, 1)$
and $M\geq 4$, $(\varkappa^{-1})^2$ is concave. Now, consider the model Dirichlet problem
\eqref{eqn:model}. The data for this problem satisfy the conditions stated in
Theorem~\ref{th:abstract} with $t_0=2$. From this discussion, we have the following:   
\begin{itemize}
  \item $\Omega$ satisfies the condition stated in Theorem~\ref{th:gen_cont-density}; and
  \item By Theorem~\ref{th:abstract}\,---\,since $(\varkappa^{-1}\circ \omega)^2 =
  K^{2/(M\eta)}(\bcdot)^{2/M}$\,---\,the unique solution
  of the model Dirichlet problem \eqref{eqn:model} is of class
  $\smoo^{0,2/M}(\overline{\Omega})$.
\end{itemize}
Thus $\comega$, in the notation of Theorem~\ref{th:gen_cont-density},
is some scaling of the function $(\bcdot)^{2/M}$. Now
consider the given data $(\phi,f)$. These data satisfy the conditions of
Theorem~\ref{th:gen_cont-density} since we can take $\eta = (\bcdot)^{\alpha}$. Our result now
follows by appealing to Theorem~\ref{th:gen_cont-density} (together with the statement $(\bullet)$
at the beginning of Section~\ref{ssec:meta}).
\end{proof}

We are now in a position to give

\begin{proof}[The proof of Theorem~\ref{th:lincvx_H-est-2}]
If $M=2$, then $\Omega$ is strongly pseudoconvex. In this case\,---\,keeping in mind
that the boundary datum is H{\"o}lder continuous and, so, not necessarily in 
$\smoo^{1,1}(\bdy\Omega)$, which was the case addressed by the early works on the
Dirichlet problem $\eqtag{\leb{p}(\Omega)}{\smoo(\bdy\Omega)}$\,---\,the result is
implied by Baracco \emph{et al.} \cite[Theorem~1.2]{baraccoKhanhPintonZampieri:HrscMAeLpd16}.
Thus, in what follows, we will assume that $M>2$. Then, exactly as discussed in the proof of
Theorem~\ref{th:lincvx_H-est}, $M\geq 4$.
\smallskip

Given the commonality of the geometric conditions on $\Omega$ in Theorems~\ref{th:lincvx_H-est}
and~\ref{th:lincvx_H-est-2}, a part of the proof of Theorem~\ref{th:lincvx_H-est} establishes that
$\Omega$ satisfies the hypothesis of Theorem~\ref{th:gen_Lp-density}. So, as stated at the
beginning of Section~\ref{ssec:meta} in $(\bullet)$, the Dirichlet problem under consideration
has a unique solution.
As in the proof of Theorem~\ref{th:lincvx_H-est}, we now need to determine $\comega$,
where $\comega$ is as in the hypothesis of Theorem~\ref{th:gen_Lp-density}. The argument in
the second paragraph of the proof of Theorem~\ref{th:lincvx_H-est} shows that $\comega$
is some scaling of the function $(\bcdot)^{2/M}$ (recall the $M\geq 4$).
\smallskip

Let us fix an $s\in (0, \nu(p))$ and $\eps\in (0,1)$. The observation $(\blacktriangle)$
recorded in the proof of Theorem~\ref{th:real-ana_H-reg-2} is applicable. As in that proof,
$\eta$ is some scaling of the function $(\bcdot)^\alpha$.
Now, in view of the observation made within the proof of Theorem~\ref{th:real-ana_H-reg-2}
about power-like moduli of continuity, we infer that the solution to the Dirichlet problem under
consideration is in
$\smoo^{0,\,t}(\overline{\Omega})$, where
\[
   t = \min\{\alpha\nu(p)\,(1-\eps)/M,\,2s\nu(p)\,(1-\eps)/M\}
\]
(recall that $M\geq 4 > 1$). As this holds for any $\eps\in (0,1)$, the result follows.
\end{proof}
\smallskip

\section{The proof of Theorem~\ref{th:lincvx_visi}}
A few preliminaries will be needed in order to prove Theorem~\ref{th:lincvx_visi}. We begin
with a definition.

\begin{definition}\label{defn:int_cone_condn}
Let $\Omega\varsubsetneq \Cn$ be a proper domain. We say that $\Omega$ satisfies an \emph{interior-cone
condition with aperture $\theta$} if there exist constants  $r_0 > 0$, $\theta\in (0, \pi)$,
and a compact subset $K\subset \Omega$ such that, for each $z\in \Omega\setminus K$, there exist a
point $\xi_z\in \bdy{\Omega}$ and a unit vector $v_z$ such that
\begin{itemize}
 \item $z$ lies on the axis of the cone $\xi_z+\Gamma(\theta, v_z)$, and
 \item $(\xi_z+\Gamma(\theta, v_z))\cap \mathbb{B}^n(\xi_z, r_0) \subset \Omega$.
\end{itemize}
\end{definition}

We clarify that $\Gamma(\theta, v)$, for $v$ a unit vector in $\Cn$ and
$\theta\in (0, \pi)$, denotes the open
right-circular cone in $\Cn$ defined as
\[
 \Gamma(\theta,v) := \{z\in \Cn : \re[\,\langle z, v\rangle\,] > \cos(\theta/2)\|z\|\},
\]
where $\langle\bcdot\,,\,\bcdot\rangle$ is the usual Hermitian inner product on $\Cn$.
The following result provides a connection between the above condition and Kobayashi geometry.

\begin{result}[paraphrasing {\cite[Lemma~2.3]{bharali-zimmer:gdwnva17}}]
\label{r:int_cone}
Let $\Omega$ be a bounded domain in $\Cn$ that satisfies an interior-cone condition with aperture
$\theta$. Then, there exists a constant $\alpha>1$ and, for each $z_0\in \Omega$, a constant $C>0$ such that
\[
  K_{\Omega}(z_0, z)\leq C + \alpha \log \frac{1}{\delta_\Omega(z)}
\]
for every $z \in \Omega$.
\end{result}

\begin{remark}\label{rem:Goldi_cond-2}
The above result is a paraphrasing of \cite[Lemma~2.3]{bharali-zimmer:gdwnva17}; it differs
slightly from the latter lemma in two ways. Firstly, the conclusion of
\cite[Lemma~2.3]{bharali-zimmer:gdwnva17} is stated in terms of a class of domains called
\emph{Goldilocks domains}. (We will not define this class of domains since we will need to refer
to them just once in this paper.) Secondly, Result~\ref{r:int_cone} asserts that the constant
$\alpha$ is a uniform constant. This is evident from the \emph{proof} of
\cite[Lemma~2.3]{bharali-zimmer:gdwnva17}.    
\end{remark}

\begin{definition}[Bharali--Zimmer, \cite{bharali-zimmer:gdwnva17}] 
\label{defn:M}
Let $\Omega \varsubsetneq \Cn$ be a Kobayashi hyperbolic domain. The function
$(0,\infty)\ni r\longmapsto  M_{\Omega}(r) $ is defined as
\[
  M_{\Omega}(r) := \sup \bigg\{ \frac{1}{k_{\Omega}(z;v)}: z\in \Omega, \ 
  \delta_{\Omega}(z)\leq r, \text{ and } \|v\|=1 \bigg\}.
\]
\end{definition}

We are now in a position to give

\begin{proof}[The proof of Theorem~\ref{th:lincvx_visi}]
The result is well-known if $\bdy\Omega$ is strongly Levi pseudoconvex. Thus, we may assume
that $\bdy\Omega$ has weakly pseudoconvex points.
Since $\bdy\Omega$ is $\smoo^\infty$-smooth, it follows that $\Omega$ satisfies an
interior-cone condition with aperture $\theta$ for some $\theta\in (0,\pi)$\,---\,see
\cite[Lemma~2.4]{banikBharali:uvdmea25}, for instance. [The latter result is stated for
unbounded domains and yields the weaker conclusion that $\Omega$ satisfies a \emph{local}
interior-cone condition. But when $\Omega$ is bounded, a local interior-cone condition
immediately implies the (global) interior-cone condition of our interest.] By
Result~\ref{r:int_cone}, there exists an $\alpha>1$ and, for each $z_0\in \Omega$, a 
constant $C>0$ such that
\begin{equation}\label{eqn:Goldi_cond-2}
  K_{\Omega}(z_0, z)\leq C + \alpha \log \frac{1}{\delta_\Omega(z)} \quad \forall
  z\in \Omega.
\end{equation}
It follows from the \emph{proof} of Theorem~\ref{th:lincvx_H-est} that $\Omega$
satisfies the hypothesis of Proposition~\ref{prpn:CMA_K-metric} and that we can take
$\comega = C(\bcdot)^{2/M}$ for some $C>0$, where $M\in \Z_+$ is such that $\tau_1(p)\leq M$ for
all $p\in \bdy\Omega$. Thus, by Proposition~\ref{prpn:CMA_K-metric}, that there exists a 
constant $c>0$ such that
\[
  k_{\Omega}(z;v)\geq  c\,\frac{\|v\|}{\big(\delta_{\Omega}(z)\big)^{1/M}} \quad
  \forall v\in T^{1,0}_z\Omega \text{ and } \forall z\in \Omega,
\]
where $M\in \Z_+$ is such that $\tau_1(p)\leq M$ for all $p\in \bdy\Omega$. Clearly, $M_{\Omega}\leq (1/c)(\bcdot)^{1/M}$. Thus,
\begin{equation}\label{eqn:Goldi_cond-1}
  \int_{0}^\eps\frac{M_{\Omega}(r)}{r}\,dr < \infty    
\end{equation}
for some (hence any) $\eps>0$.
The conditions \eqref{eqn:Goldi_cond-2} and \eqref{eqn:Goldi_cond-1} imply, in view of
\cite[Theorem~1.4]{bharali-zimmer:gdwnva17}, that $\bdy\Omega$ is visible with
respect to $K_{\Omega}$ (The domains addressed by \cite[Theorem~1.4]{bharali-zimmer:gdwnva17},
termed therein as Goldilocks domains, are bounded domains characterized by the conditions
\eqref{eqn:Goldi_cond-2} and \eqref{eqn:Goldi_cond-1}; also see Remark~\ref{rem:Goldi_cond-2}.)   
\end{proof}

\begin{remark}\label{rem:Bh-Zi-Cat}
It may occur to an expert that Theorem~\ref{th:lincvx_visi} should follow from \cite[Lemma~2.6]
{bharali-zimmer:gdwnva17} by Bharali--Zimmer. The authors do not claim this
standalone lemma anymore. Its proof relied on a result of Cho \cite[Theorem~1]{cho:lbKmnftCn92}
by which \eqref{eqn:Goldi_cond-2} was established. Now, \cite[Theorem~1]{cho:lbKmnftCn92}
relies on the difficult half of the paper \cite{catlin:sed-BarNppd87} by Catlin. In recent
years, an understanding has developed that
simplification of Catlin's techniques is desirable\,---\,see \cite{zaitsev:tmgrD-No24}. Since
October~2026, the second author has been in communication with colleagues
claiming to resolve the issues in \cite{cho:lbKmnftCn92} in various ways. A claim
has been made that, after some corrections, complete AI-generated details of
\cite[Sections~4--9]{catlin:sed-BarNppd87} are available. However: $(i)$~these details
are in the form of a Lean formalization that is not public; and $(ii)$~it is not clear how,
after the stated corrections, the proof in \cite{cho:lbKmnftCn92}
is affected. In a \emph{separate} approach to \cite{cho:lbKmnftCn92}, the
structure sheaf $\hol_{\Cn}$ is conflated with the sheaf $V\otimes\hol_{\Cn}$, where $V$ is an
abstract complex vector space of high dimension.
\end{remark}
\smallskip

\section{The proof of Theorem~\ref{th:cont_ext}}
This section is devoted to our second application. In proving this
result, we will need a lemma whose statement will seem somewhat technical but is easy. While all
the functions in it are of class $\smoo^2$, we prefer the notation in the lemma below over
Hessians and determinants because our notation is \emph{compatible with the use that we will
make of the following lemma} (see Remark~\ref{rem:CMA_needed}). 

\begin{lemma}\label{l:L^r}
Let $D$ be a bounded domain in $\C^m$, $\Omega$ a bounded domain in $\Cn$, $m<n$, and let
$F: D\to \Omega$ be a proper holomorphic map. Let $\psi\in \smoo^2(\Omega)\cap {\sf psh}(\Omega)$
and assume $\psi$ is such that, writing
\[
  dd^c\psi = (i/2)\sum\nolimits_{\mu,\nu=1}^n b_{\mu\overline{\nu}}\,dw_{\mu}\wedge d\wbar_{\nu},
\]
$b_{\mu\overline{\nu}}$ is a bounded function for each $\mu,\nu: 1\leq \mu,\nu\leq n$. Then:
\begin{itemize}[leftmargin=25pt]
  \item[$(1)$] We have the formula
  \[
    dd^c(\psi\circ F) = (i/2)\sum\nolimits_{j,k=1}^m
    \left(\sum\nolimits_{\mu,\nu=1}^n (b_{\mu\overline{\nu}}\circ F)\,
    \pd{F_{\mu}}{\partial{z}_j}{}\,\overline{\pd{F_{\nu}}{\partial{z}_k}{}}\,\right)
    dz_j\wedge d\zbar_{k}.
  \]
  \item[$(2)$] Suppose $F$ satisfies the condition \eqref{eqn:F_condn} in
  Theorem~\ref{th:cont_ext}. Write
  $(dd^c(\psi\circ F))^m =: \widetilde{f}d\V_m$; then $\widetilde{f}\geq 0$ on $D$
  and is of class $\leb{p/m}(D)$, where $p$ as stated in Theorem~\ref{th:cont_ext}.
\end{itemize}
\end{lemma}
\begin{proof}
Since $\psi\circ F\in \smoo^2(D)$, the formula given by part~$(1)$ is the outcome of an elementary
calculation.
\smallskip

Let us initially write
\[
  dd^c(\psi\circ F) = (i/2)\sum\nolimits_{j,k=1}^m a_{j\overline{k}}\,dz_j\wedge d\zbar_{k}.
\]
Since, by hypothesis, each $b_{\mu\overline{\nu}}$ is bounded, from the formula given by
part~$(1)$ and our condition on $F$, it follows that 
\[
  a_{j\overline{k}}\in \leb{p}(D)
\]
for each $j,k: 1\leq j,k\leq m$. By definition, there exists a constant $C_m\neq 0$ so that
$\widetilde{f}$ is given by
\[
  \widetilde{f} = C_m\!\!\sum_{\sigma\in S_m}{\rm sign}(\sigma)\prod_{j=1}^m a_{j\,\overline{\sigma(j)}}\,,
\]
where $S_m$ denotes the group of permutations of $m$ objects. By the formula given by 
part~$(1)$, $\widetilde{f}$ is a homogeneous polynomial of degree $m$ whose indeterminates are
$\big(\spd{z_j}{}\!F_{\mu}\,\overline{\spd{z_k}{}\!F_{\nu}}\big)$, $1\leq j,
k\leq m$, $1\leq \mu, \nu\leq n$, and whose coefficients are bounded functions. Thus, from the
last three assertions and by H{\"o}lder's inequality, it follows that
$\wt{f}\in \leb{p/m}(D)$. Finally, since $\psi\circ F\in \smoo^2(D)\cap {\sf psh}(D)$, 
$(dd^c(\psi\circ F))^m$ is a positive $(m,m)$-current and, therefore, $\wt{f}\geq 0$ on $D.$
\end{proof}

\begin{remark}
$F$ being proper plays no role in Lemma~\ref{l:L^r}. This is in contrast to
\cite[Proposition~3.3]{bharali-masanta:scbKgpt26} (which is situated in the work that
motivates Theorem~\ref{th:cont_ext}), in which $\psi$ is not necessarily of class
$\smoo^2(\Omega)$.
\end{remark}

Having established the above lemma, we are in a position to give

\begin{proof}[The proof of Theorem~\ref{th:cont_ext}]
In what follows, $C>0$ (resp., $c>0$)
will denote a large constant (resp., a small constant) whose whose value may vary from line to
line but is independent of $z\in D$, $w\in \Omega$, and $v$ in either
$T^{1,0}_{z}D$ or $T^{1,0}_{w}\Omega$. We will present the proof in two steps.
\medskip

\noindent{\bf Step 1.} {\em An estimate of the norm of the total derivative $F'$.}
\smallskip

\noindent{Since $\Omega$ is strongly pseudoconvex, we have the following well-known
estimate for the Kobayashi metric on $\Omega$: there}
exists a constant $c>0$ such that
\begin{equation}\label{eqn:Kobm-lw-bd_omega}
  k_{\Omega}(w; v) \geq 
  c\,\frac{\|v\|}
            {(\delta_{\Omega}(w))^{1/2}}
            \quad \forall
            v\in T^{1,0}_w\Omega \text{ and } \forall w\in \Omega.
\end{equation}
Let $z \in D$. By the
contraction of the Kobayashi metric under the inclusion map $\B^m(z, \delta_D(z))
\hookrightarrow D$ we get
\begin{equation}\label{eqn:Kobm-up-bd_D}
  k_D(z; v) \leq \frac{\|v\|}{\delta_D(z)} \quad \forall
  v\in T^{1,0}_z{D} \text{ and } \forall z\in D.
\end{equation}
So, \eqref{eqn:Kobm-lw-bd_omega}, \eqref{eqn:Kobm-up-bd_D}, and the contraction
of the Kobayashi metric under $F:D \to \Omega$ imply
\begin{align}
  \frac{c \|F'(z)v\|}{\big(\delta_{\Omega}(F(z))\big)^{1/2}}\,&\leq\,k_{\Omega}(F(z); F'(z)v)
  \leq k_D (z;v) \leq \frac{\|v\|}{\delta_D(z)}, \notag \\
  \text{which implies }
  \|F'(z)v\|\,&\leq\,c^{-1}\frac{\|v\|}{\delta_D(z)}\big(\delta_{\Omega}(F(z))\big)^{1/2} \quad
  \forall 
  v\in T^{1,0}_z{D} \text{ and } \forall z\in D. \label{eqn:DF-bound_prelim}
\end{align}

What follows is strongly influenced by the proof of
\cite[Theorem~1.6]{bharali-masanta:scbKgpt26}. 
As $\Omega$ is a bounded strongly pseudoconvex domain (with $\smoo^2$-smooth boundary), $\Omega$
admits a neighbourhood $U\Supset \Omega$ and a defining function $\psi: U\to \R$ such that
$\psi$ is strongly plurisubharmonic. That such a defining function always exists can be
established by adapting the proof of \cite[Lemma~3.1.4]{krantz:ftscv92} (which focuses on
the real Hessian) to the complex Hessian; also see \cite[Section~2]{charabati:hrscmae15}.
By the definition of a defining function, there
exists a constant $c>0$ such that 
\begin{equation}\label{eqn:Hopf-type_est}
  -c^{-1}\delta_{\Omega}(w)\leq \psi(w) \leq - c\delta_{\Omega}(w) \quad \forall w \in \Omega.
\end{equation}
Now define a function $\wt{\psi}: \overline{D} \to \R$ as follows: 
\begin{equation} \label{eqn:pullback-psh}
 \wt{\psi}(z):= \begin{cases}
                    \psi \circ F(z), &\text{if } z \in D, \\
                    0, &\text{if } z \in \bdy D.
                \end{cases}
\end{equation}
We claim that $\wt{\psi} \in \smoo(\overline{D}) \cap {\rm psh}(D)$. Clearly, $\wt{\psi}$
is a continuous plurisubharmonic function on $D$ as $\psi$ is so. Now, as $F: D \to \Omega$
is proper and $\Omega$ is bounded, the (global) cluster set 
\begin{align*}
  \big\{\xi \in \Cn: \exists \text{ sequence } \{z_\nu\} \text{ in } D
  \text{ such that } \lim_{\nu \to \infty}z_{\nu} \in \bdy D 
  \text{ and }
  \lim_{\nu \to \infty}F(z_{\nu})= \xi \big\} \subseteq \bdy \Omega.
\end{align*}
From this, the fact that $\psi \in \smoo(\overline{\Omega})$, and
$\psi|_{\bdy \Omega}=0$, the claim follows. (We refer the reader to Step~2 of the proof of
\cite[Theorem~1.6]{bharali-masanta:scbKgpt26}) for more details.) 
\smallskip

Write
\[
  \big(dd^{c}(\psi\circ F)\big)^m =: \wt{f}d\V_m
\]
(where $\wt{f}$ arises from an elementary calculation since $\psi\circ F\in \smoo^2(D)$). As
$\psi\in \smoo^2(U)$ and $U\Supset \Omega$, the hypothesis of Lemma~\ref{l:L^r} is satisfied. It
follows that $\wt{f}\geq 0$ on $D$ and is of class $\leb{p/m}(D)$ (note: $p/m>1$).
From the last two facts, it
follows that the following Dirichlet problem for the complex Monge--Amp{\`e}re equation
\begin{align*}
  (dd^c{u})^m &=\widetilde f\V_m, \; 
  \text{ $u\in \smoo(\overline{D})\cap {\sf psh}(D)$}, \notag \\
  u|_{\bdy D} &=0,
\end{align*}
has a unique solution and that this solution is H{\"o}lder-continuous: this follows from
Theorem~\ref{th:real-ana_H-reg-2} if $D$ is pseudoconvex and has real-analytic boundary, and
from Theorem~\ref{th:lincvx_H-est-2} if $D$ is lineally convex and has $\smoo^\infty$-smooth
boundary of finite type. By the discussion in the previous paragraph, it follows that
$\wt{\psi}$ is a solution to the above Dirichlet problem. By uniqueness, it follows that
there exists $\alpha\in (0,1)$ such that $\wt{\psi}\in \smoo^{0,\,\alpha}(\overline{D})$.
Thus, there exists a constant $C>0$ such that (owing to the fact that $\wt{\psi}|_{\bdy{D}}
= 0$)
\begin{align}
    -\psi(F(z)) = |\wt{\psi}(z)| &\leq C(\delta_{D}(z))^{\alpha}, \notag \\
    \text{which implies } \delta_{\Omega}(F(z)) &\leq C(\delta_{D}(z))^{\alpha}
    \quad \forall z\in D, \label{eqn:dist_comparsn}
\end{align}
where the last inequality follows from \eqref{eqn:Hopf-type_est} (and our notation for
parameter-independent constants). Finally, from \eqref{eqn:DF-bound_prelim} and
\eqref{eqn:dist_comparsn}, we have
\begin{equation}\label{eqn:DF-bound_nice}
  \|F'(z)v\|\,\leq\,C\frac{\|v\|}{(\delta_D(z))^{\beta}} \quad
  \forall
  v\in T^{1,0}_z{D} \text{ and } \forall z\in D, 
\end{equation}
where $\beta := 1-(\alpha/2)\in (0,1)$.

\begin{remark}\label{rem:CMA_needed}
Step~2 of this proof will reveal why the estimate \eqref{eqn:DF-bound_nice} is vital. The latter
is found by obtaining a modulus of continuity of $\wt{\psi}$. Obtaining this is vitiated by
the fact that there is no quantitative information, \emph{a priori}, about $F(z)$ as $z$
approaches $\bdy{D}$. Classical methods\,---\,as opposed to appealing to
Theorem~\ref{th:real-ana_H-reg-2} or Theorem~\ref{th:lincvx_H-est-2}\,---\,typically require more
restrictive conditions than \eqref{eqn:F_condn} to conclude that $\wt{\psi}$ is
H{\"o}lder-continuous.
\end{remark}

\medskip
\noindent{{\textbf{Step~2.}} \emph{A Hardy--Littlewood-type argument.}}
\smallskip

\noindent{As $\bdy{D}$ is $\smoo^\infty$-smooth, there exists a neighbourhood $W$ of $\bdy{D}$
and a constant $R>0$ such that:
\begin{itemize}
  \item For each $z\in W\cap D$, there exists a unique point $\pi(z)\in \bdy{D}$ such that
  $\|z-\pi(z)\| = \delta_{D}(z)$.
  \item For each $r\in (0,R)$, $S_r := \{z\in D: \delta_{D}(z) = r\} \subset W\cap D$ and
  there exists a homeomorphism $h_r: \bdy{D}\to S_r$ given by $h_r := (\pi|_{S_r})^{-1}$.
\end{itemize}
Observe that for $r\in (0,R)$,
\begin{equation}\label{eqn:h_r}
  h_r(\xi) = \xi + r\unv(\xi) \quad \forall \xi\in \bdy{D},
\end{equation}
where $\unv(\xi)$ denotes the unit inward normal vector to $\bdy{D}$ at $\xi$. Write
$F = (F_1,\dots, F_n)$. Fix $r\in (0,R)$. For any $\xi\in \bdy{D}$, $t\in (0,r)$, and 
$\nu=1,\dots, n$, we have, from the Fundamental Theorem of Calculus and the estimate
\eqref{eqn:DF-bound_nice}:
\begin{align}
  F_{\nu}(\xi+r\unv(\xi)) - F_{\nu}(\xi+t\unv(\xi))
   &= \int_t^r\bigg[\sum_{j=1}^m\spd{z_j}{}F_{\nu}
   (\xi+s\unv(\xi))\unv(\xi)_j\bigg]\,ds \label{eqn:FTC_F} \\
   \Rightarrow |F_{\nu}(\xi+r\unv(\xi)) - F_{\nu}(\xi+t\unv(\xi))|
   &\leq C\int_t^r\!\!s^{-\beta}\,ds, \label{eqn:H-L_small}
\end{align}
where, in the inequality above, we have used the fact that $\delta_{D}(\xi+s\unv(\xi))=s$.
As the function $(0,\infty)\ni s\longmapsto s^{-\beta}$ is integrable at $0$, it follows from the
above estimate, and in view of \eqref{eqn:h_r} and \eqref{eqn:FTC_F}, that the following limits
\[
  F_{\nu}(h_r(\xi)) - \lim_{t\to 0^+}\int_t^r\bigg[\sum_{j=1}^m\spd{z_j}{}F_{\nu}
                        (\xi+s\unv(\xi))\unv(\xi)_j\bigg]\,ds
                        =: F^{\bullet}_{\nu}(\xi)
\]
exist for every $\xi\in \bdy{D}$ and $\nu=1,\dots,n$, and are independent of $r\in (0,R)$.
\smallskip

Define $\wt{F}: \overline{D}\to \Cn$ by
\[
  \wt{F}(z) := \begin{cases}
                 F(z), &\text{if $z\in D$}, \\
                 (F^{\bullet}_1(z),\dots, F^{\bullet}_n(z)), &\text{if $z\in \bdy{D}$}.
                 \end{cases}
\]
Let us first establish that $\wt{F}|_{\bdy{D}}$ is continuous. To this end, fix an
$\eps>0$. As $(0,\infty)\ni s\longmapsto s^{-\beta}$ is integrable at $0$, owing to
the estimate \eqref{eqn:H-L_small}, in which the upper-bound is independent of
$\xi\in \bdy{D}$, we can find $r(\eps)>0$ so small that
\begin{equation}\label{eqn:H-L-trick_1}
   |F_{\nu}^{\bullet}(\xi)-F_{\nu}(h_{r(\eps)}(\xi))| \leq \eps/3
   \quad \forall \xi\in \bdy{D} \text{ and for each $\nu=1,\dots,n$}. 
\end{equation}
Furthermore, as $h_r$ is a homeomorphism and $F|_{S_r}$ is uniformly continuous for
every $r\in (0,R)$, there exists a $\delta = \delta(\eps)>0$ such that
\begin{align}
  |F_{\nu}(h_{r(\eps)}(\xi_1)) - F_{\nu}(h_{r(\eps)}(\xi_2))|<\eps/3
  \quad &\forall \xi_1, \xi_2\in \bdy{D} \text{ such that $\|\xi_1-\xi_2\|<\delta$}, \notag \\
  &\nu=1,\dots, n. \label{eqn:H-L-trick_2}
\end{align}
From \eqref{eqn:H-L-trick_1} and \eqref{eqn:H-L-trick_2}, the continuity of
$\wt{F}|_{\bdy{D}}$ is evident.}
\smallskip

To establish the continuity of $\wt{F}$, we employ another aspect of the 
Hardy--Littlewood trick. It suffices to show that for a fixed $\xi\in \bdy{D}$ and
any sequence $\{z_k\}_{k\geq 1} \subset \overline{D}\setminus \{\xi\}$, 
$\lim_{k\to \infty}\wt{F}(z_k) = F^{\bullet}(\xi)$. For $k$ sufficiently large that
$z_k\in W$, we consider the auxiliary sequence
\[
  Z_k := \begin{cases}
            z_k, &\text{if $z_k\in \bdy{D}$}, \\
            z_k, &\text{if $z_n \in \{\xi+t\unv(\xi): 0<t<R\}$}, \\
            \pi(z_k), &\text{otherwise}.          
  \end{cases}   
\]
It follows from the estimate \eqref{eqn:H-L_small}, by a similar argument as in the previous
paragraph, that
$\lim_{k\to \infty}\big(\wt{F}_{\nu}(Z_k) - \wt{F}_{\nu}(z_k)\big) = 0$ for each
$\nu=1,\dots,n$. Now, by the definition of $\wt{F}$ and the continuity of $F^{\bullet}$, it
is easy to see that $\lim_{k\to \infty}\wt{F}(Z_k) = F^{\bullet}(\xi)$. From the last two
assertions, in view of the discussion at the beginning of this paragraph, the result follows.
\end{proof}

\subsection*{Acknowledgements}
A. Banik is supported by a postdoctoral fellowship from Tata Institute
of Fundamental Research, Centre for Applicable Mathematics (TIFR--CAM).
She also thanks Sivaguru~R. and her colleagues at TIFR--CAM for their encouragement and for
providing a pleasant environment for research. G.~Bharali is supported by a DST--FIST grant
(grant no.~DST FIST-2021 [TPN-700661]).
\smallskip

\subsection*{Declaration of AI use}
We used the AI model GPT-5.6 Terra (in July 2026) to seek standard references in the classical
analysis literature to replace several approximation arguments needed in the proof of
Proposition~\ref{prpn:ineq-comp-princ_gen}. We used the free model of Google Gemini (version
as of November 2026) to check for any oversights, beyond the one discussed in
Section~\ref{sec:loc-avg_subh}, in the unpublished notes \cite{zeriahi:rmocsf20}. No further
use of AI was made for any other purposes for this article.

\end{document}